\documentclass[11pt,reqno]{amsart}

\usepackage[T1]{fontenc}
\usepackage{lmodern}
\usepackage{amsmath,amssymb,mathtools,mathrsfs}
\usepackage{bm}
\usepackage{enumitem}
\usepackage{xcolor}
\usepackage[colorlinks=true,linkcolor=blue,citecolor=blue,urlcolor=blue]{hyperref}
\usepackage[margin=1in]{geometry}
\usepackage[numbers,sort&compress]{natbib}

\hypersetup{
  pdftitle={Wong--Zakai approximations for the stochastic Landau--Lifshitz--Baryakhtar equations},
  pdfauthor={Sangram Satpathi and Utpal Manna},
  pdfsubject={Wong--Zakai approximations for stochastic Landau--Lifshitz--Baryakhtar equations}
}

\numberwithin{equation}{section}
\theoremstyle{definition}
\newtheorem{theorem}{Theorem}[section]
\newtheorem{proposition}[theorem]{Proposition}
\newtheorem{lemma}[theorem]{Lemma}

\newtheorem{definition}[theorem]{Definition}

\newtheorem{remark}[theorem]{Remark}

\newcommand{\ms}[1]{\mathscr{#1}}

\begin{document}

\title[Wong--Zakai approximation and support theorem for the stochastic LLBar equation]
{Wong--Zakai approximation and support theorem for the stochastic Landau--Lifshitz--Baryakhtar equation with spin torque}

\author[Utpal Manna]{Utpal Manna}
\address{School of Mathematics, Indian Institute of Science Education and Research Thiruvananthapuram, Vithura, Thiruvananthapuram 695551, India.}
\email{\textcolor[rgb]{0.00,0.00,0.84}{manna.utpal@iisertvm.ac.in}}

\author[Sangram Satpathi]{Sangram Satpathi}
\address{School of Mathematics, Indian Institute of Science Education and Research Thiruvananthapuram, Vithura, Thiruvananthapuram 695551, India.}
\email{\textcolor[rgb]{0.00,0.00,0.84}{sangramsatpathi20@iisertvm.ac.in}}
\thanks{Corresponding author: Sangram Satpathi (\textcolor[rgb]{0.00,0.00,0.84}{sangramsatpathi20@iisertvm.ac.in}).}

\begin{abstract}
The Landau--Lifshitz--Baryakhtar (LLBar) equation extends the Landau--Lifshitz--Gilbert and Landau--Lifshitz--Bloch equations. It allows the magnetisation length to vary, which is important at elevated temperatures, and incorporates a nonlocal damping term that influences short-wavelength spin waves. The equation is used to study heat-assisted magnetic recording, ultrafast magnetisation dynamics, and domain-wall motion. With the inclusion of spin-transfer torque, it also describes current-driven magnetisation dynamics, such as current-induced domain-wall motion. To account for thermal fluctuations in these systems, we consider a stochastic LLBar equation with spin-transfer torque on a bounded interval, driven by a real-valued Wiener process in the Stratonovich sense. A Doss--Sussmann-type transformation converts the stochastic equation into a fourth-order evolution equation with path-dependent coefficients. We establish the existence and uniqueness of weak solutions for every continuous driving path and prove their continuous dependence on the driving path. This yields a Wong--Zakai approximation. Furthermore, we identify the support of the law of the stochastic solution as the closure in \(C([0,T];\mathbb{H}^1)\cap L^2(0,T;\mathbb{H}^3)\) of the set of solutions to the corresponding deterministic controlled LLBar equation.
\end{abstract}

\subjclass[2020]{60H15, 35R60, 82D40}
\keywords{Stochastic Landau--Lifshitz--Baryakhtar equation, Wong--Zakai approximation, support theorem, Doss--Sussmann transformation, spin torque}
\maketitle

\section{Introduction}\label{sec:intro}

The study of ferromagnetism has attracted considerable attention because of its diverse practical applications, including magnetic data transfer, data storage, and racetrack memory, among others. The theory of ferromagnetism dates back to the work of Weiss~\cite{weiss}, who introduced the idea of spontaneous magnetisation. In 1935, Landau and Lifshitz~\cite{LandauLifshitz1935} proposed
an evolution equation for the magnetisation of a ferromagnet, which was later modified by
Gilbert~\cite{Gilbert1955}. The Landau--Lifshitz--Gilbert (LLG) equation is given by
\begin{equation*}
\partial_t\bm{\mathfrak u}=-\lambda_1\,\bm{\mathfrak u}\times\bm H_{\mathrm{eff}}
-\lambda_2\,\bm{\mathfrak u}\times\bigl(\bm{\mathfrak u}\times\bm H_{\mathrm{eff}}\bigr),
\end{equation*}
where \(\bm{\mathfrak u}(t,x)\in\mathbb R^3\) is the magnetisation, \(\bm H_{\mathrm{eff}}\) is the effective field, and \(\lambda_1,\lambda_2>0\) are the gyromagnetic and damping parameters, respectively. For temperatures lower than the Curie temperature, the magnitude of magnetisation in a ferromagnetic material remains constant. This can be seen from the LLG equation by taking the inner product of both sides with $\bm {\mathfrak u}$. The LLG equation has been studied extensively, with several works addressing the well-posedness and regularity properties of its solutions in both bounded and unbounded domains. We refer to \cite{BrzezniakLi2016, Li2013,BrzezniakGoldysJegaraj2013,BrzezniakGoldysJegaraj2017,brzzz,BrzezniakGokhaleManna2023} and the references therein for further details.

However, near or above the Curie temperature $T_c$, the magnitude of magnetisation is no longer constant. To describe the behaviour of ferromagnetic materials in this temperature range, Garanin~\cite{Garanin1991,Garanin1997} introduced the Landau--Lifshitz--Bloch (LLB) equation. Unlike the LLG equation, the LLB equation does not require the
magnitude of the magnetisation to remain constant in time. Both deterministic and stochastic versions of the LLB equation have been studied in several works; see, for example, \cite{Le2016,BrzezniakGoldysLe2020,Qiu2020,JiangJuWang2019,GokhaleManna2023,GokhaleManna2023a} and the references therein.
Although the LLG and LLB equations describe many aspects of magnetisation dynamics, they cannot explain some experimentally observed phenomena. These include nonlocal damping in magnetic metals and crystals~\cite{DvornikVansteenkiste2013,Weindler2014}, as well as the strong damping of short-wavelength spin waves. To address these limitations, Baryakhtar~\cite{Baryakhtar1998,BaryakhtarDanilevich2013,Baryakhtar1997} proposed the Landau--Lifshitz--Baryakhtar (LLBar) equation, which extends the LLG and LLB equations by including additional damping terms. The LLBar equation describes an averaged magnetisation trajectory. At high temperature, however,
the dispersion of individual trajectories becomes important. 
For an isotropic polycrystalline ferromagnetic material at elevated temperatures, the Landau--Lifshitz--Baryakhtar (LLBar) equation takes the following form~\cite{Wang2015}:
\begin{align}
\partial_t \bm{\mathfrak  u}
= -\lambda_1 \bm{\mathfrak  u}\times\bm H_{\mathrm{eff}}
+\lambda_r \bm H_{\mathrm{eff}}
-\lambda_e \Delta \bm H_{\mathrm{eff}},
\end{align}
where
\(
\bm H_{\mathrm{eff}}
= \Delta \bm{\mathfrak  u}+\frac{1}{2\chi}\bigl(1-|\bm{\mathfrak  u}|^2\bigr)\bm{\mathfrak  u}
\)
is the effective field. Here, $\lambda_1$, $\lambda_r$, and $\lambda_e$ are positive constants representing the gyromagnetic, relativistic damping, and exchange damping parameters, respectively, and $\chi>0$ is the magnetic susceptibility.

When the exchange interaction is dominant, the equation can be written as the following fourth-order system
\begin{align}
& \frac{\partial \bm{\mathfrak  u}}{\partial t}
-\beta_1\Delta\bm{\mathfrak  u}+\beta_2\Delta^2\bm{\mathfrak  u}
=\beta_3\bigl(1-|\bm{\mathfrak  u}|^2\bigr)\bm{\mathfrak  u}
-\beta_4\,\bm{\mathfrak  u}\times\Delta\bm{\mathfrak  u}
+\beta_5\,\Delta\bigl(|\bm{\mathfrak  u}|^2\bm{\mathfrak  u}\bigr)
&&\text{in }(0,T)\times{\ms D},
\label{eq:LLBar-PDE}\\
&\bm{\mathfrak  u}(0,\cdot)=\bm{\mathfrak  u}_0
&&\text{in }{\ms D},
\label{eq:LLBar-IC}\\
&\frac{\partial\bm{\mathfrak  u}}{\partial n}
=\frac{\partial(\Delta\bm{\mathfrak  u})}{\partial n}=0
&&\text{on }(0,T)\times\partial{\ms D}.
\label{eq:LLBar-BC}
\end{align}
Here, \(\ms{D}\subset\mathbb{R}^d\), with \(d=1,2,3\), and
\(\beta_1=\lambda_r-\frac{\lambda_e}{2\chi}\),
where \(\beta_2,\ldots,\beta_5\) are positive constants. Typically, \(\beta_1\) is positive since the ratio \(\lambda_e/(2\chi)\) is considerably smaller than \(\lambda_r\). However, in certain spintronic and magnonic applications, the contribution of \(\lambda_e\) may become significant when the magnon wavelength is comparable to the exchange length of the material~\cite{DvornikVansteenkiste2013}. For simplicity, we restrict our analysis to the one-dimensional setting \(d=1\) and assume that \(\beta_1>0\).

The LLBar equation has received considerable attention in recent years from a mathematical perspective. For the deterministic equation, several aspects, including global existence, well-posedness, and regularity of solutions, have been studied~\cite{SoenjayaTran2023,GoldysSoenjayaTran2026Attractor,AyouchMeskineTilioua2024}. Numerical methods for the equation have also been investigated~\cite{SoenjayaTran2026,GoldysSoenjayaTran2026Mixed}.
With the development of spintronics, the control of magnetisation through spin-polarised electric currents has become an important area of research. When such a current passes through a magnetic material, the transfer of spin angular momentum from conduction electrons to the local magnetisation produces an additional torque, known as spin-transfer torque. This mechanism plays an important role in current-induced magnetisation dynamics, including domain-wall motion and magnetisation switching. Mathematically, these effects are incorporated into Landau--Lifshitz type models through additional torque terms of the form $\nu\nabla\bm{\mathfrak u}$ and $\bm{\mathfrak u}\times(\nu\nabla\bm{\mathfrak u})$, where $\nu$ denotes the current density. Spin-transfer torque has also been incorporated into the LLBar equation (see~\cite{GoldysSoenjayaTran2026Attractor,golds}).

In practical spintronic devices, such as magnetic random-access memories (MRAMs) and spin-torque nano-oscillators (STNOs), electric currents provide an effective means of controlling magnetisation dynamics. When a spin-polarised electric current passes through a magnetic material, the conduction electrons transfer their spin angular momentum to the local magnetisation, producing an additional torque known as spin-transfer torque. This mechanism can destabilize magnetic equilibrium configurations and induce magnetisation switching, domain-wall motion, and sustained magnetisation oscillations~\cite{Baryakhtar2015,Acharjee2016}. In continuum models, these current-induced effects are commonly described through adiabatic and non-adiabatic spin-transfer torque contributions involving spatial derivatives of the magnetisation~\cite{GoldysJiaoLe2024,ZhangWang2025}. Furthermore, the interaction between spin-transfer torque and Joule heating plays an important role in current-induced magnetisation switching, particularly in nanoscale magnetic systems~\cite{Oniciuc2013}. Thermal fluctuations can also influence the stability of magnetic configurations and induce transitions between different equilibrium states~\cite{Brown1963,LiZhang2004}. Several stochastic approaches have been developed in the physics literature to incorporate thermal fluctuations into magnetisation dynamics, including the Landau--Lifshitz--Bloch equation~\cite{MenariniLomakin2020}. Thus, it is important to study the effects of both spin-transfer torque and thermal fluctuations on magnetisation dynamics. In this work, we study the stochastic LLBar equation with spin-transfer torque (see \eqref{eq:SLLBar}). The corresponding stochastic system is introduced in the following subsection.
\subsection{The stochastic LLBar equation}

Thermal fluctuations in ferromagnetic materials are modelled by adding noise to the effective magnetic field. This approach is widely used for the stochastic Landau--Lifshitz--Gilbert (LLG) equation (see \cite{BrzezniakGoldysJegaraj2013}). For the stochastic LLBar equation, Goldys, Soenjaya, and Tran~\cite{golds} established global pathwise well-posedness and the existence of invariant measures in dimensions \(d=1,2,3\).
Xu, Zhang, and Liu~\cite{xufan} studied the stochastic LLBar equation with Stratonovich noise in bounded domains. They proved local pathwise weak well-posedness for $\mathbb{H}^1$ initial data in dimensions $d=1,2,3$ and global well-posedness in one dimension. For $\mathbb{L}^2$ initial data, they established global very weak solutions in dimensions one and two, along with the existence of invariant measures. They also proved the existence of martingale solutions in dimension three. Liu and Xu~\cite{LiuXu2026} also studied the Cauchy problem on $\mathbb{R}^d$, $d=1,2,3$, where they established global well-posedness for $\mathbb{H}^1$ and $\mathbb{H}^2$ initial data and global very weak solutions for $\mathbb{L}^2$ initial data in dimensions one and two. More recently, Butori et al.~\cite{Butori2026} established global well-posedness for the stochastic LLBar equation in critical spaces, including scaling-critical Besov spaces, on smooth bounded domains.
Asymptotic behaviour of the stochastic LLBar equation has also been studied. Xu, Liu, and Zhang~\cite{fan} established global well-posedness and a large deviation principle for the stochastic LLBar equation driven by Marcus type jump noise. In our previous work~\cite{MannaSatpathi2026}, we established a small-time large deviation principle for the stochastic LLBar equation driven by Stratonovich type noise using the method of exponential equivalence.

In this work, we study the stochastic Landau--Lifshitz--Baryakhtar equation with spin-transfer torque on a bounded interval $\ms D\subset\mathbb{R}$. The equation is driven by a one-dimensional Wiener process in the Stratonovich sense and is given by
\begin{equation}\label{eq:SLLBar}
\left\{
\begin{aligned}
d\bm{\mathfrak u}
={}&\Big[
\beta_1\Delta\bm{\mathfrak u}
-\beta_2\Delta^2\bm{\mathfrak u}
+\beta_3(1-|\bm{\mathfrak u}|^2)\bm{\mathfrak u}
-\beta_4\,\bm{\mathfrak u}\times\Delta\bm{\mathfrak u}\\
&\qquad
+\beta_5\,\Delta\bigl(|\bm{\mathfrak u}|^2\bm{\mathfrak u}\bigr)
+\nu\nabla\bm{\mathfrak u}
+\bm{\mathfrak u}\times\bigl(\nu\nabla\bm{\mathfrak u}\bigr)
\Big]\,dt
+(\bm{\mathfrak u}\times\bm g)\circ dW(t),
&&\text{in }(0,T)\times\ms D,\\
\frac{\partial\bm{\mathfrak u}}{\partial\bm n}
={}&\frac{\partial\Delta\bm{\mathfrak u}}{\partial\bm n}=0,
&&\text{on }(0,T)\times\partial\ms D,\\
\bm{\mathfrak u}(0)
={}&\bm{\mathfrak  u}_0,
&&\text{in }\ms D.
\end{aligned}
\right.
\end{equation}
Here, \(W\) is a real-valued Wiener process, and \(\circ\,\mathrm{d}W(t)\) denotes the Stratonovich differential. The coefficients \(\beta_1,\ldots,\beta_5\) are the parameters defined above. We assume that the current density \(\nu\) belongs to \(H^2(\ms D;\mathbb R)\) and that, for a fixed \(\nu_\infty>0\),
\begin{align}\label{nu}
\|\nu\|_{H^2(\ms{D};\mathbb{R})}\leq \nu_\infty .
\end{align}
Here, \(H^2=W^{2,2}\) denotes the usual Sobolev space. We also assume that
\begin{align}{\label{gassum}}
\bm g\in \mathbb W^{4,\infty}(\ms{D};\mathbb{R}^3),
\ \
|\bm g(x)|=1
\quad\text{for all }x\in\ms{D}.
\end{align}

We now fix some notation that will be used throughout the paper. For \(1\le p\le\infty\) and an integer \(k\ge 0\), let \(\mathbb L^p:=\mathbb L^p(\ms D;\mathbb R^3)\) and \(\mathbb W^{k,p}:=\mathbb W^{k,p}(\ms D;\mathbb R^3)\) be the Lebesgue and Sobolev spaces of \(\mathbb R^3\)-valued functions, and set \(\mathbb H^k:=\mathbb W^{k,2}\). We write \(\mathbb H:=\mathbb L^2\), with inner product and norm
\[
(\boldsymbol u,\boldsymbol v)_{\mathbb H}:=\int_{\ms D}\boldsymbol u(x)\cdot\boldsymbol v(x)\,dx,
\qquad
\|\boldsymbol u\|_{\mathbb H}:=(\boldsymbol u,\boldsymbol u)_{\mathbb H}^{1/2}.
\]
The norm on \(\mathbb H^k\) is given by
\[
\|\boldsymbol u\|_{\mathbb H^k}^2:=\sum_{j=0}^{k}\|\partial_x^j\boldsymbol u\|_{\mathbb H}^2 .
\]
We drop \(\ms D\) and \(\mathbb R^3\) from the notation when this causes no confusion.

Throughout the paper, \((\Omega,\mathcal F,\mathbb F,\mathbb P)\) denotes a filtered probability space satisfying the usual conditions, where \(\mathbb F=\{\mathcal F_t\}_{t\in[0,T]}\) is the filtration.

We use \(C\) to denote a generic positive constant whose value may change from line to line. We also write \(A\lesssim B\) whenever there exists a positive constant \(C\) such that \(A\leq CB\).
\subsection{Wong--Zakai approximations}
Wong and Zakai~\cite{WongZakai1965-} studied the convergence of stochastic integrals when a Wiener process is approximated by regular processes, and many works have followed. Convergence of solutions of stochastic equations driven by such approximations was proved in~\cite{BrzezniakCapinskiFlandoli1988}, and white noise was approximated by smooth coloured noise in~\cite{AcquistapaceTerreni1984}. SPDEs with L\'evy noise, including the correction term and the rate of convergence, were treated in~\cite{Erika}. The case of \(M\)-type~2 Banach spaces was studied in~\cite{BrzezniakCarroll2003}, and convergence rates for SPDEs with finite-dimensional Brownian motion were obtained in~\cite{NakayamaTappe2018}. For further results, see~\cite{Clark1966,McShane1972,Doss1977,Sussmann1978,Bismut1982,Konecny1983,Twardowska1992,Twardowska1996,GyongyShmatkov2006,TessitoreZabczyk2006,DawidowiczTwardowska2010,MaShuQin2020,KinraMohan2022,KumarKinraMohan2024} and the monograph~\cite{IkedaWatanabe1989}.

Our approach follows Sussmann~\cite{Sussmann1978} and the methods of~\cite{GoldysLeTran2016,soham,BrzezniakMannaMukherjee2019}. Using a Doss--Sussmann type transformation~\eqref{trans}, we turn the stochastic equation into a PDE with random coefficients that contains no stochastic integral. A transformation of the same kind was used in~\cite{GoldysLeTran2016} to build a FEM scheme for the stochastic LLG equation. Its properties are given in the next section.

For stochastic micromagnetic models, Wong--Zakai approximations are known for the stochastic LLG equation~\cite{BrzezniakMannaMukherjee2019,MannaMukherjeePanda2019}, the stochastic LLB equation~\cite{soham}, and the stochastic LLB equation with helicity~\cite{Gokhale2024}. For the LLG equation, rough path methods have also been used~\cite{FahimHausenblasMukherjee2021,FahimMukherjeeHausenblas2026}. To our knowledge, however, neither Wong--Zakai approximations nor support theorems are available for the stochastic LLBar equation. This equation is harder than the stochastic LLG and LLB equations for two reasons: it is of fourth order, and it contains the quasilinear term $\beta_5\Delta\bigl(|\bm{\mathfrak u}|^2\bm{\mathfrak u}\bigr)$. In addition, applying the Doss--Sussmann transformation to the fourth-order operator creates new terms with derivatives of the solution up to order three. This is the motivation for the present work. We plan to study Wong--Zakai approximations based on rough path theory in future work.

The main idea behind the Wong--Zakai approximation is to establish the robustness of the solution with respect to the driving Wiener process. Let $(W^n)_{n\geq 1}$ be processes whose sample paths are continuously differentiable, \(W^n(0)=0\) and which satisfy
\begin{equation}\label{eq:Wn-conv}
W^n\longrightarrow W \quad\text{in } C([0,T];\mathbb{R}),\qquad \mathbb{P}\text{-a.s.}
\end{equation}
In general, $W^n$ is not a Wiener process, so the Stratonovich integral in \eqref{eq:SLLBar} cannot be defined with respect to $W^n$. Since $W^n$ is differentiable, we can instead consider the pathwise equation
\begin{equation}\label{eq:SLLBar-n}
\begin{aligned}
\partial_t\bm{\mathfrak u}^n
&=\beta_1\Delta\bm{\mathfrak u}^n-\beta_2\Delta^2\bm{\mathfrak u}^n
+\beta_3\bigl(1-|\bm{\mathfrak u}^n|^2\bigr)\bm{\mathfrak u}^n
-\beta_4\,\bm{\mathfrak u}^n\times\Delta\bm{\mathfrak u}^n
+\beta_5\Delta\bigl(|\bm{\mathfrak u}^n|^2\bm{\mathfrak u}^n\bigr)\\
&\quad+\nu\nabla\bm{\mathfrak u}^n
+\bm{\mathfrak u}^n\times(\nu\nabla\bm{\mathfrak u}^n)
+\bigl(\bm{\mathfrak u}^n\times\bm{g}\bigr)\,\dot{W}^n(t),
\end{aligned}
\end{equation}
with the initial datum and boundary conditions of \eqref{eq:SLLBar}.

We show that $\bm{\mathfrak u}^n\to\bm{\mathfrak u}$ whenever $W^n\to W$ in $C([0,T];\mathbb{R})$. To this end, we set $\bm{\mathfrak N}=e^{-W\mathcal G}\bm{\mathfrak u}$, see~\eqref{trans}, and $\bm{\mathfrak N}^n=e^{-W^n\mathcal G}\bm{\mathfrak u}^n$. By the classical chain rule, $\bm{\mathfrak N}^n$ solves the same transformed equation as $\bm{\mathfrak N}$, with $W$ replaced by $W^n$. We prove that this equation is well posed for every continuous path and that its solution depends continuously on the path; in particular,
\[
\bm{\mathfrak N}^n\longrightarrow\bm{\mathfrak N}
\quad\text{in } C([0,T];\mathbb{H}^1)\cap L^2(0,T;\mathbb{H}^3).
\]
Since $W\mapsto e^{W\mathcal G}$ is continuous, the inverse transformation $\bm{\mathfrak u}=e^{W\mathcal G}\bm{\mathfrak N}$ then gives
\[
\bm{\mathfrak u}^n\longrightarrow\bm{\mathfrak u}
\quad\text{in } C([0,T];\mathbb{H}^1)\cap L^2(0,T;\mathbb{H}^3),
\]
which is the Wong--Zakai approximation for the stochastic LLBar equation.
\subsection{Organisation of the paper}

Section~\ref{sec:doss_sussmann} recalls the operators $\mathcal G$ and $e^{t\mathcal G}$ with their main properties, and states the transformed equation with its thirteen correction terms $\bm{\mathrm F}_1,\dots,\bm{\mathrm F}_{13}$. In Section~\ref{s3}, we show that the transformed equation has a unique weak solution for every continuous driving path (Theorem~\ref{thm:existence_uniqueness}). Section~\ref{robustness} proves that this solution depends continuously on the path (Theorem~\ref{thm:robustness-for-m}), which gives the Wong--Zakai approximation for the stochastic LLBar equation (Theorem~\ref{thm:WZ}). Finally, Section~\ref{sec:support} describes the support of the law of the solution (Theorem~\ref{thm:support}).

\label{sec:introduction}

\section{The Doss--Sussmann Transformation and Auxiliary Results}
\label{sec:doss_sussmann}
In this section, we discuss the Doss--Sussmann-type transformation and present the auxiliary results that will be used throughout the paper.
For \(p\geq 1\) and \(\ms D\subset\mathbb R\), define the linear operator
\begin{equation}\label{eq:G_def}
\mathcal G \colon \mathbb L^{p}(\ms D;\mathbb R^{3}) \to \mathbb L^{p}(\ms D;\mathbb R^{3}),
\ \
\mathcal G(\bm v) := \bm v \times \bm g,
\end{equation}
where \(\bm g\in \mathbb W^{4,\infty}(\ms D;\mathbb R^{3})\) satisfies
\[
|\bm g(x)|_{\mathbb R^{3}} = 1 \ \ \text{for a.e. } x\in\ms D.
\]
We also consider the exponential operator \(\mathcal E(t):\mathbb L^{2}(\ms D;\mathbb R^{3})\to\mathbb L^{2}(\ms D;\mathbb R^{3})\), defined for each \(t\in\mathbb R\) by
\begin{equation}\label{eq:E_series}
\mathcal E(t)\bm v
=\sum_{k=0}^{\infty}\frac{t^{k}}{k!}\mathcal G^{k}(\bm v).
\end{equation}

\subsection{Some auxiliary results}
\label{subsec:auxiliary_results}
We now state some crucial properties of the operators \(\mathcal G\) and \(\mathcal E(t)\), which will be used repeatedly in the subsequent sections. These properties are well known, and their proofs can be found in Section~3 of \cite{GoldysLeTran2016} (see also \cite{MannaMukherjeePanda2019,FahimHausenblasMukherjee2021,BrzezniakMannaMukherjee2019}).
\begin{lemma}\label{lem:E_properties}
Assume that $|\bm g(x)|_{\mathbb R^{3}}=1$ for a.e.\ $x\in\ms D$.
Then, for every $t\in\mathbb R$, $\bm v,\bm v_{1},\bm v_{2}
\in \mathbb L^{2}(\ms D;\mathbb R^{3})$
and $k\in\mathbb N$, the following statements hold:
\begin{enumerate}[label=(\roman*)]
\item \(\mathcal{G}^*=-\mathcal{G}\)

\item $\displaystyle \mathcal G^{2k+1}(\bm v)
= (-1)^{k}\,\mathcal G(\bm v)$.

\item $\displaystyle \mathcal G^{2k+2}(\bm v)
= (-1)^{k}\,\mathcal G^{2}(\bm v)$.

\item $\displaystyle \mathcal E(t)\bm v
= \bm v + \sin(t)\,\mathcal G\bm v
+ (1-\cos t)\mathcal G^{2}\bm v$.

\item $\displaystyle \mathcal E(-t)\mathcal E(t)\bm v = \bm v$.

\item $\displaystyle \mathcal E(t)(\bm v_{1}\times\bm v_{2})
= \mathcal E(t)\bm v_{1} \times \mathcal E(t)\bm v_{2}$.

\item $\displaystyle |\mathcal E(t)\bm v(x)|_{\mathbb R^{3}}
= |\bm v(x)|_{\mathbb R^{3}}$.

\item For every scalar-valued function $f$,
$\displaystyle \mathcal E(t)(f\bm v)
= f\,\mathcal E(t)\bm v$.
\end{enumerate}
\end{lemma}

\begin{remark}
The assumption $|\bm g(x)|_{\mathbb R^3}=1$ simplifies the algebraic properties of the noise operator $\mathcal G\bm v=\bm v\times\bm g$. In particular, $\mathcal G^3=-\mathcal G$, which gives $\mathcal G^{2k+1}=(-1)^k\mathcal G$ and $\mathcal G^{2k+2}=(-1)^k\mathcal G^2$. Consequently, the exponential operator $\mathcal E(t)=e^{t\mathcal G}$ admits the representation $\mathcal E(t)\bm v=\bm v+\sin(t)\mathcal G\bm v+(1-\cos(t))\mathcal G^2\bm v$. These identities simplify the computations and estimates involving the Doss--Sussmann transformation.
\end{remark}

We now introduce a new variable $\bm{\mathfrak N}$ through the transformation
\begin{align}{\label{trans}}
\bm{\mathfrak u}(t) = e^{W(t)\mathcal G}\,\bm{\mathfrak N}(t)
\quad \Longleftrightarrow \quad
\bm{\mathfrak N}(t) = e^{-W(t)\mathcal G}\,\bm{\mathfrak u}(t).
\end{align}
Following the method of \cite{GoldysLeTran2016,MannaMukherjeePanda2019}, one can show that the process \(\bm{\mathfrak u}\) is a solution to the stochastic LLBar equation \eqref{eq:SLLBar} if and only if the process \(\bm{\mathfrak N}\) is a solution to the following equation.
\begin{align}\label{meq}
\partial_t\bm{\mathfrak N}
&= \beta_{1}\Delta\bm{\mathfrak N} - \beta_{2}\Delta^{2}\bm{\mathfrak N}
+ \beta_{3}\bigl(1-|\bm{\mathfrak N}|^{2}\bigr)\bm{\mathfrak N}
- \beta_{4}\,\bm{\mathfrak N}\times\Delta\bm{\mathfrak N}\notag\\
&\quad + \beta_{5}\,\Delta\bigl(|\bm{\mathfrak N}|^{2}\bm{\mathfrak N}\bigr)
+ \nu\,\nabla\bm{\mathfrak N}
+ \bm{\mathfrak N}\times(\nu\nabla\bm{\mathfrak N})
+ \mathbf{F}(\bm{\mathfrak N},W),
\end{align}
where
\begin{equation}
\mathbf{F}(\bm{\mathfrak N},W)
= \sum_{i=1}^{13}\mathbf{F}_{i}(\bm{\mathfrak N},W).
\end{equation}
\allowdisplaybreaks
The terms \(\mathbf{F}_i\) are listed below. We omit the derivation since it follows the same approach as in \cite{FahimHausenblasMukherjee2021,MannaMukherjeePanda2019,GoldysLeTran2016}. For convenience, we first introduce the following auxiliary expressions:
\begin{align}
\bm{\mathfrak C}_1(\bm{\mathfrak N})
&= (\bm{\mathfrak N}\times\Delta \bm{g})\times\bm{g}
 + (\bm{\mathfrak N}\times\bm{g})\times\Delta \bm{g}
\notag\\
&\quad + 2\Bigl[
(\nabla \bm{\mathfrak N}\times\nabla \bm{g})\times\bm{g}
+(\nabla \bm{\mathfrak N}\times\bm{g})\times\nabla \bm{g}
+(\bm{\mathfrak N}\times\nabla \bm{g})\times\nabla \bm{g}
\Bigr],
\label{eq:C1}\\[2mm]
\bm{\mathfrak C}_2(\bm{\mathfrak N})
&= 2(\nabla\Delta \bm{\mathfrak N}\times\nabla \bm{g})\times\bm{g}
 + 2(\nabla\Delta \bm{\mathfrak N}\times\bm{g})\times\nabla \bm{g}
\notag\\
&\quad +(\Delta \bm{\mathfrak N}\times\Delta \bm{g})\times\bm{g}
 +(\Delta \bm{\mathfrak N}\times\bm{g})\times\Delta \bm{g}
\notag\\
&\quad +2(\Delta \bm{\mathfrak N}\times\nabla \bm{g})\times\nabla \bm{g}.
\label{eq:C2}
\end{align}

With these notations, the terms \(\bm{\mathrm F}_i(\bm{\mathfrak N},W)\) are defined as follows:
\begin{align}
\bm{\mathrm F}_1(\bm{\mathfrak N},W)
&= \beta_1 e^{-W\mathcal G}\sin W
\bigl(
\bm{\mathfrak N}\times\Delta \bm{g}
+2\nabla \bm{\mathfrak N}\times\nabla \bm{g}
\bigr),
\label{eq:F1}\\[1mm]
\bm{\mathrm F}_2(\bm{\mathfrak N},W)
&= \beta_1 e^{-W\mathcal G}(1-\cos W)
\bm{\mathfrak C}_1(\bm{\mathfrak N}),
\label{eq:F2}\\[1mm]
\bm{\mathrm F}_3(\bm{\mathfrak N},W)
&= -\beta_2 e^{-W\mathcal G}\sin W
\Bigl[
4(\nabla\Delta \bm{\mathfrak N}\times\nabla \bm{g})
+6(\Delta \bm{\mathfrak N}\times\Delta \bm{g})
+4(\nabla \bm{\mathfrak N}\times\nabla\Delta \bm{g})
+\bm{\mathfrak N}\times\Delta^2 \bm{g}
\Bigr],
\label{eq:F3}\\[1mm]
\bm{\mathrm F}_4(\bm{\mathfrak N},W)
&= -\beta_2 e^{-W\mathcal G}(1-\cos W)
\Bigl[
\Delta \bm{\mathfrak C}_1(\bm{\mathfrak N})
+\bm{\mathfrak C}_2(\bm{\mathfrak N})
\Bigr],
\label{eq:F4}\\[1mm]
\bm{\mathrm F}_5(\bm{\mathfrak N},W)
&= -\beta_4\bm{\mathfrak N}\times
\Bigl[
e^{-W\mathcal G}\sin W
\bigl(
\bm{\mathfrak N}\times\Delta \bm{g}
+2\nabla \bm{\mathfrak N}\times\nabla \bm{g}
\bigr)
\Bigr],
\label{eq:F5}\\[1mm]
\bm{\mathrm F}_6(\bm{\mathfrak N},W)
&= -\beta_4\bm{\mathfrak N}\times
\Bigl[
e^{-W\mathcal G}(1-\cos W)
\bm{\mathfrak C}_1(\bm{\mathfrak N})
\Bigr],
\label{eq:F6}\\[1mm]
\bm{\mathrm F}_7(\bm{\mathfrak N},W)
&= 2\beta_5 \nabla (|\bm{\mathfrak N}|^2)
e^{-W\mathcal G}\sin W
(\bm{\mathfrak N}\times\nabla \bm{g}),
\label{eq:F7}\\[1mm]
\bm{\mathrm F}_8(\bm{\mathfrak N},W)
&= 2\beta_5 \nabla (|\bm{\mathfrak N}|^2)
e^{-W\mathcal G}(1-\cos W)
\Bigl[
(\bm{\mathfrak N}\times\bm g)\times\nabla \bm{g}
+(\bm{\mathfrak N}\times\nabla \bm{g})\times\bm g
\Bigr],
\label{eq:F8}\\[1mm]
\bm{\mathrm F}_9(\bm{\mathfrak N},W)
&= \beta_5|\bm{\mathfrak N}|^2
e^{-W\mathcal G}
\Bigl[
\sin W
\bigl(
\bm{\mathfrak N}\times\Delta \bm{g}
+2\nabla \bm{\mathfrak N}\times\nabla \bm{g}
\bigr)
+(1-\cos W)\bm{\mathfrak C}_1(\bm{\mathfrak N})
\Bigr],
\label{eq:F9}\\[1mm]
\bm{\mathrm F}_{10}(\bm{\mathfrak N},W)
&= \nu e^{-W\mathcal G}\sin W
(\bm{\mathfrak N}\times\nabla \bm{g}),
\label{eq:F10}\\[1mm]
\bm{\mathrm F}_{11}(\bm{\mathfrak N},W)
&= \nu e^{-W\mathcal G}(1-\cos W)
\Bigl[
(\bm{\mathfrak N}\times\bm g)\times\nabla \bm{g}
+(\bm{\mathfrak N}\times\nabla \bm{g})\times\bm g
\Bigr],
\label{eq:F11}\\[1mm]
\bm{\mathrm F}_{12}(\bm{\mathfrak N},W)
&= \nu\bm{\mathfrak N}\times
\Bigl[
e^{-W\mathcal G}\sin W
(\bm{\mathfrak N}\times\nabla \bm{g})
\Bigr],
\label{eq:F12}\\[1mm]
\bm{\mathrm F}_{13}(\bm{\mathfrak N},W)
&= \nu\bm{\mathfrak N}\times
\Bigl[
e^{-W\mathcal G}(1-\cos W)
\Bigl(
(\bm{\mathfrak N}\times\bm g)\times\nabla \bm{g}
+(\bm{\mathfrak N}\times\nabla \bm{g})\times\bm g
\Bigr)
\Bigr].
\label{eq:F13}
\end{align}

\section{Well-posedness of the Transformed Equation}{\label{s3}}

\begin{definition}[Weak solution]
\label{def:weak_solution}
Let $T>0$, $W\in C([0,T];\mathbb R)$.
A function \(\bm{\mathfrak N}\) is called a \emph{weak solution}
of the transformed equation \eqref{meq},
with initial condition $\bm{\mathfrak N}(0)=\bm{\mathfrak N}_0\in\mathbb H^1$,
if the following conditions are satisfied:
\begin{enumerate}[label=(\roman*)]
\item There exists a constant $C>0$ such that
\begin{equation}\label{eq:weak_H1}
\sup_{t\in[0,T]}
\|\bm{\mathfrak N}(t)\|_{\mathbb H^1}^2
\le C,
\end{equation}
and
\begin{equation}\label{eq:weak_H3_}
\int_0^T
\|\bm{\mathfrak N}(s)\|_{\mathbb H^3}^2\,ds
\le C.
\end{equation}
\item
\(
\bm{\mathfrak N}\in C([0,T];\mathbb H^1)\cap L^2([0,T];\mathbb H^3).
\)

\item For every $\bm v\in\mathbb H^1$
and $t\in[0,T]$, the following identity holds:
\begin{equation}\label{eq:weak_transformed}
\begin{aligned}
\bigl(\bm{\mathfrak N}(t),\bm v\bigr)_{\mathbb H}
={}&\bigl(\bm{\mathfrak N}_0,\bm v\bigr)_{\mathbb H}-\beta_1\int_0^t
\bigl(\nabla\bm{\mathfrak N}(s),
\nabla\bm v\bigr)_{\mathbb H}\,ds+\beta_2\int_0^t
\bigl(\nabla\Delta\bm{\mathfrak N}(s),
\nabla\bm v\bigr)_{\mathbb H}\,ds\\
&+\beta_3\int_0^t
\bigl((1-|\bm{\mathfrak N}(s)|^2)
\bm{\mathfrak N}(s),\bm v\bigr)_{\mathbb H}\,ds+\beta_4\int_0^t
\bigl(\bm{\mathfrak N}(s)\times
\nabla\bm{\mathfrak N}(s),
\nabla\bm v\bigr)_{\mathbb H}\,ds\\
&-\beta_5\int_0^t
\bigl(\nabla(|\bm{\mathfrak N}(s)|^2
\bm{\mathfrak N}(s)),
\nabla\bm v\bigr)_{\mathbb H}\,ds+\int_0^t
\bigl(\nu\nabla\bm{\mathfrak N}(s)
+\bm{\mathfrak N}(s)\times
(\nu\nabla\bm{\mathfrak N}(s)),
\bm v\bigr)_{\mathbb H}\,ds\\
&+\int_0^t
\bigl(\bm{\mathrm{F}}(\bm{\mathfrak N}(s),W(s)),
\bm v\bigr)_{\mathbb H}\,ds.
\end{aligned}
\end{equation}
\end{enumerate}
\end{definition}
Let us also define the notion of a weak solution of \eqref{eq:SLLBar}.
Throughout, $(\Omega,\mathcal F,\mathbb F,\mathbb P)$ and $W$ are as in Section~1.

\begin{definition}[Weak solution]\label{def:weak_solution_SLLBar}
Let \(T>0\), \(\bm{\mathfrak u}_0\in\mathbb H^1\), and \(\ms D\subset\mathbb R\). A weak solution of
\eqref{eq:SLLBar} on $[0,T]$ is an $\mathbb F$-progressively measurable
process $\bm{\mathfrak u}:[0,T]\times\Omega\to \mathbb H^1$ such that,
$\mathbb P$-almost surely,
\[
\bm{\mathfrak u}\in C([0,T];\mathbb H^1)\cap L^2(0,T;\mathbb H^3),
\]
and, for every $\bm v\in \mathbb H^1$, $\mathbb P$-almost surely,
for all $t\in[0,T]$,
\begin{align}
(\bm{\mathfrak u}(t),\bm v)_{\mathbb H} ={}& (\bm{\mathfrak u}_0,\bm v)_{\mathbb H}
 - \beta_1\int_0^t (\nabla \bm{\mathfrak u}(s),\nabla \bm v)_{\mathbb H}\,ds
 + \beta_2\int_0^t (\nabla\Delta \bm{\mathfrak u}(s),\nabla \bm v)_{\mathbb H}\,ds \nonumber\\
&+ \beta_3\int_0^t \big((1-|\bm{\mathfrak u}(s)|^2)\bm{\mathfrak u}(s),\bm v\big)_{\mathbb H}\,ds
 + \beta_4\int_0^t \big(\bm{\mathfrak u}(s)\times\nabla \bm{\mathfrak u}(s),\nabla \bm v\big)_{\mathbb H}\,ds \nonumber\\
&- \beta_5\int_0^t \big(\nabla(|\bm{\mathfrak u}(s)|^2\bm{\mathfrak u}(s)),\nabla \bm v\big)_{\mathbb H}\,ds
 + \int_0^t \big(\nu\nabla \bm{\mathfrak u}(s)+\bm{\mathfrak u}(s)\times(\nu\nabla \bm{\mathfrak u}(s)),\bm v\big)_{\mathbb H}\,ds \nonumber\\
&+ \frac12\int_0^t \big((\bm{\mathfrak u}(s)\times \bm g)\times \bm g,\bm v\big)_{\mathbb H}\,ds
 + \int_0^t \big(\bm{\mathfrak u}(s)\times \bm g,\bm v\big)_{\mathbb H}\,dW(s),
\label{eq:weak_solution_SLLBar}
\end{align}
where the stochastic integral is understood in the It\^o sense.
\end{definition}

\begin{theorem}[Existence and uniqueness]
\label{thm:existence_uniqueness}
Let \(\ms D\subset\mathbb R\) and \(\bm g\in \mathbb W^{4,\infty}(\ms{D};\mathbb{R}^3)\) satisfy
\(|\bm g(x)|_{\mathbb{R}^3}=1\) for a.e.\ \(x\in\ms{D}\), and let \(\nu\) satisfy assumption \eqref{nu}.
Furthermore, let $W\in C([0,T];\mathbb R)$ and
$\bm{\mathfrak N}_0\in\mathbb H^1(\ms D;\mathbb R^3)$.
Then, the transformed equation \eqref{meq}
admits a unique weak solution in the sense of
Definition~\ref{def:weak_solution}.
\end{theorem}
This section is devoted to the proof of Theorem~\ref{thm:existence_uniqueness}, which we establish using the Faedo-Galerkin approximation; see Subsection~\ref{subsec:faedo_galerkin}. 

Before proving Theorem~\ref{thm:existence_uniqueness}, we state and prove some lemmas that will be essential in deriving the \textit{a priori} estimates.
\begin{lemma}{\label{lemf9}}
 \begin{equation}\label{eqf9}
\begin{aligned}
&\beta_5\bigl(
\Delta(|\bm{\mathfrak N}|^2\bm{\mathfrak N}),
\bm{\mathfrak N}
\bigr)_{\mathbb H}
+\bigl(\bm{\mathrm{F}}_9(\bm{\mathfrak{N}},W),\bm{\mathfrak N}\bigr)_{\mathbb H}\le0,
\end{aligned}
\end{equation}
where \(\bm{\mathrm F}_9(\bm{\mathfrak N},W)\) is defined in \eqref{eq:F9}.
\end{lemma}
\begin{proof}
Recall that
\begin{align*}
e^{W\mathcal G}\bm{\mathfrak N}
&= \bm{\mathfrak N}
+ \sin W(\bm{\mathfrak N}\times\bm g)
+ (1-\cos W)\bigl((\bm{\mathfrak N}\times\bm g)\times\bm g\bigr).
\end{align*}
Applying the product rule yields
\begin{align*}
\Delta(e^{W\mathcal G}\bm{\mathfrak N})
&= \Delta\bm{\mathfrak N}
+ \sin W\Bigl[
\Delta\bm{\mathfrak N}\times\bm g
+2\nabla\bm{\mathfrak N}\times\nabla\bm g
+\bm{\mathfrak N}\times\Delta\bm g
\Bigr] \\
&\quad + (1-\cos W)\Bigl[
(\Delta\bm{\mathfrak N}\times\bm g)\times\bm g
+2(\nabla\bm{\mathfrak N}\times\nabla\bm g)\times\bm g
+2(\nabla\bm{\mathfrak N}\times\bm g)\times\nabla\bm g \\
&\qquad +(\bm{\mathfrak N}\times\Delta\bm g)\times\bm g
+2(\bm{\mathfrak N}\times\nabla\bm g)\times\nabla\bm g
+(\bm{\mathfrak N}\times\bm g)\times\Delta\bm g
\Bigr].
\end{align*}
We also observe that
\begin{align*}
e^{W\mathcal G}\Delta\bm{\mathfrak N}
&= \Delta\bm{\mathfrak N}
+ \sin W(\Delta\bm{\mathfrak N}\times\bm g)
+ (1-\cos W)\bigl((\Delta\bm{\mathfrak N}\times\bm g)\times\bm g\bigr).
\end{align*}
Therefore, we infer
\begin{align*}
\Delta(e^{W\mathcal G}\bm{\mathfrak N})
- e^{W\mathcal G}\Delta\bm{\mathfrak N}
&= \sin W\Bigl(
\bm{\mathfrak N}\times\Delta\bm g
+2\nabla\bm{\mathfrak N}\times\nabla\bm g
\Bigr) \\
&\quad + (1-\cos W)\Bigl[
(\bm{\mathfrak N}\times\Delta\bm g)\times\bm g
+(\bm{\mathfrak N}\times\bm g)\times\Delta\bm g \\
&\qquad +2(\nabla\bm{\mathfrak N}\times\nabla\bm g)\times\bm g
+2(\nabla\bm{\mathfrak N}\times\bm g)\times\nabla\bm g
+2(\bm{\mathfrak N}\times\nabla\bm g)\times\nabla\bm g
\Bigr].
\end{align*}
Equivalently,
\begin{align*}
\Delta(e^{W\mathcal G}\bm{\mathfrak N})
- e^{W\mathcal G}\Delta\bm{\mathfrak N}
&= \sin W\Bigl(
\bm{\mathfrak N}\times\Delta\bm g
+2\nabla\bm{\mathfrak N}\times\nabla\bm g
\Bigr)
+ (1-\cos W)\bm{\mathfrak{C}}_1(\bm{\mathfrak N}).
\end{align*}
Thus, \(\bm{\mathrm F}_9\) \eqref{eq:F9} can be rewritten as
\begin{equation}\label{f9}
\bm{\mathrm{F}}_9(\bm{\mathfrak N},W)
= \beta_5|\bm{\mathfrak N}|^2
\Bigl[
e^{-W\mathcal G}
\Delta(e^{W\mathcal G}\bm{\mathfrak N})
-\Delta\bm{\mathfrak N}
\Bigr].
\end{equation}
By a standard calculation, we obtain
\begin{align*}
&e^{-W\mathcal G}\Delta\bigl(e^{W\mathcal G}\bm{\mathfrak N}\bigr)\\
&= \Delta\bm{\mathfrak N}
+ 2\nabla\bm{\mathfrak N}\times
\Bigl[\sin W\,\nabla \bm g
+(1-\cos W)(\bm g\times\nabla \bm g)
\Bigr] +\bm{\mathfrak N}\times
\Bigl[\sin W\,\Delta \bm g
+(1-\cos W)(\bm g\times\Delta \bm g)
\Bigr]\\
&\quad +\Bigl(
\bm{\mathfrak N}\times\bigl[
\sin W\,\nabla \bm g
+(1-\cos W)(\bm g\times\nabla \bm g)\bigr]\Bigr)\Bigl[
\sin W\,\nabla \bm g
+(1-\cos W)(\bm g\times\nabla \bm g)
\Bigr].
\end{align*}
Therefore from \eqref{f9} we get
\begin{equation}\label{eq:F9expanded}
\begin{aligned}
&\bm{\mathrm{F}}_9(\bm{\mathfrak N},W)
\\&=2\beta_5|\bm{\mathfrak N}|^2
\nabla\bm{\mathfrak N}\times
\Big[
\sin W\,\nabla\bm g
+(1-\cos W)(\bm g\times\nabla\bm g)
\Big]+\beta_5|\bm{\mathfrak N}|^2
\bm{\mathfrak N}\times
\Big[
\sin W\,\Delta\bm g
+(1-\cos W)(\bm g\times\Delta\bm g)
\Big]\\
&\quad+\beta_5|\bm{\mathfrak N}|^2
\Big(
\bm{\mathfrak N}\times
\big[
\sin W\,\nabla\bm g
+(1-\cos W)(\bm g\times\nabla\bm g)
\big]
\Big)
\Big[
\sin W\,\nabla\bm g
+(1-\cos W)(\bm g\times\nabla\bm g)
\Big],
\end{aligned}
\end{equation}
which implies
\begin{equation}\label{eq:F9inner}
\begin{aligned}
\bigl(
\bm{\mathrm{F}}_9(\bm{\mathfrak N},W),
\bm{\mathfrak N}
\bigr)_{\mathbb H}
&=-2\beta_5\int_{\ms D}
|\bm{\mathfrak N}|^2
\nabla\bm{\mathfrak N}\cdot
\Big(
\bm{\mathfrak N}\times
\big[
\sin W\,\nabla\bm g
+(1-\cos W)(\bm g\times\nabla\bm g)
\big]
\Big)\,dx\\
&\quad\quad-\beta_5\int_{\ms D}
|\bm{\mathfrak N}|^2
\left|
\bm{\mathfrak N}\times
\big[
\sin W\,\nabla\bm g
+(1-\cos W)(\bm g\times\nabla\bm g)
\big]
\right|^2\,dx.
\end{aligned}
\end{equation}
Using integration by parts, we obtain
\begin{align}{\label{b5t}}
&\beta_5\bigl(
\Delta(|\bm{\mathfrak N}|^2\bm{\mathfrak N}),
\bm{\mathfrak N}
\bigr)_{\mathbb H}=-\beta_5\int_{\ms D}
|\bm{\mathfrak N}|^2|\nabla\bm{\mathfrak N}|^2\,dx-2\beta_5\int_{\ms D}
|\bm{\mathfrak N}\cdot\nabla\bm{\mathfrak N}|^2\,dx.
\end{align}
Hence, combining \eqref{b5t} and \eqref{eq:F9inner}, we finally have
\begin{equation}\label{eq:dissipative}
\begin{aligned}
&\beta_5\bigl(
\Delta(|\bm{\mathfrak N}|^2\bm{\mathfrak N}),
\bm{\mathfrak N}
\bigr)_{\mathbb H}
+\bigl(\bm{\mathrm{F}}_9(\bm{\mathfrak{N}},W),\bm{\mathfrak N}\bigr)_{\mathbb H}\\
&=-\beta_5\int_{\ms D}
|\bm{\mathfrak N}|^2
\left|
\nabla\bm{\mathfrak N}+
\bm{\mathfrak N}\times
\big[
\sin W\,\nabla\bm g
+(1-\cos W)(\bm g\times\nabla\bm g)
\big]
\right|^2\,dx\\
&\quad-2\beta_5\int_{\ms D}
|\bm{\mathfrak N}\cdot\nabla\bm{\mathfrak N}|^2\,dx\\
&\le0.
\end{aligned}
\end{equation}
\end{proof}
\begin{lemma}\label{f-f9}
For every \(\varepsilon,\delta>0\), there exists a constant
\(C=C(\varepsilon,\delta,\beta_1,\beta_2,{\nu}_{\infty})>0\), such that
\begin{align}
\left|
\sum_{\substack{i=1\\i\neq 9}}^{13}
\big(
\bm{\mathrm F}_i(\bm{\mathfrak N},W),
\bm{\mathfrak N}
\big)_{\mathbb H}
\right|
&\leq
2\varepsilon\beta_1
\|\nabla\bm{\mathfrak N}\|_{\mathbb H}^2
+3\delta\beta_2
\|\Delta\bm{\mathfrak N}\|_{\mathbb H}^2
+C
\|\bm{\mathfrak N}\|_{\mathbb H}^2.
\end{align}
\end{lemma}
\begin{proof}
We estimate each term separately. Recall that
\begin{align*}
\bm{\mathrm F}_1(\bm{\mathfrak N},W)
&= \beta_1 e^{-W\mathcal G}\sin W
\left(
\bm{\mathfrak N}\times\Delta\bm g
+2\nabla\bm{\mathfrak N}\times\nabla\bm g
\right).
\end{align*}
Since \(\bm g\in\mathbb W^{4,\infty}\), we obtain
\begin{align*}
\left|
\left(
\bm{\mathrm F}_1(\bm{\mathfrak N},W),
\bm{\mathfrak N}
\right)_{\mathbb H}
\right|
&\leq
\beta_1|\sin W|
\left\|
\bm{\mathfrak N}\times\Delta\bm g
+2\nabla\bm{\mathfrak N}\times\nabla\bm g
\right\|_{\mathbb H}
\|\bm{\mathfrak N}\|_{\mathbb H}\\
&\leq
C\beta_1
\left(
\|\bm{\mathfrak N}\|_{\mathbb H}
+\|\nabla\bm{\mathfrak N}\|_{\mathbb H}
\right)
\|\bm{\mathfrak N}\|_{\mathbb H}\\
&\leq
C\beta_1\|\bm{\mathfrak N}\|_{\mathbb H}^2
+
C\beta_1
\|\nabla\bm{\mathfrak N}\|_{\mathbb H}
\|\bm{\mathfrak N}\|_{\mathbb H},
\end{align*}
where \(C>0\) is a generic constant.
By Young's inequality, for every \(\varepsilon>0\), we infer
\begin{align}
\left|
\left(
\bm{\mathrm F}_1(\bm{\mathfrak N},W),
\bm{\mathfrak N}
\right)_{\mathbb H}
\right|
&\leq
\varepsilon\beta_1
\|\nabla\bm{\mathfrak N}\|_{\mathbb H}^2
+
C_{\varepsilon,\beta_1}
\|\bm{\mathfrak N}\|_{\mathbb H}^2.
\end{align}
Using the definition of \(\bm{\mathrm F}_2\) (see \eqref{eq:F2}) together with the bound \(|1-\cos W|\leq 2\), we obtain
\begin{align*}
\left|
\left(
\bm{\mathrm F}_2(\bm{\mathfrak N},W),
\bm{\mathfrak N}
\right)_{\mathbb H}
\right|
&\leq
2\beta_1
\|\bm{\mathfrak C}_1(\bm{\mathfrak N})\|_{\mathbb H}
\|\bm{\mathfrak N}\|_{\mathbb H}.
\end{align*}
Moreover, from the definition of \(\bm{\mathfrak C}_1\) (see \eqref{eq:C1}) and the boundedness of
\(\bm g,\nabla\bm g,\Delta\bm g\), we have
\begin{align*}
|\bm{\mathfrak C}_1(\bm{\mathfrak N})|
&\leq C\left(
|\bm{\mathfrak N}|+
|\nabla\bm{\mathfrak N}|
\right).
\end{align*}
Consequently, applying Young's inequality yields
\begin{align}
\left|
\left(
\bm{\mathrm F}_2(\bm{\mathfrak N},W),
\bm{\mathfrak N}
\right)_{\mathbb H}
\right|
&\leq
C\beta_1
\left(
\|\bm{\mathfrak N}\|_{\mathbb H}
+
\|\nabla\bm{\mathfrak N}\|_{\mathbb H}
\right)
\|\bm{\mathfrak N}\|_{\mathbb H}\notag\\
&\leq
\varepsilon\beta_1
\|\nabla\bm{\mathfrak N}\|_{\mathbb H}^{2}
+
C_{\varepsilon,\beta_1}
\|\bm{\mathfrak N}\|_{\mathbb H}^{2}.
\end{align}
For \(\bm{\mathrm F}_3\) (see \eqref{eq:F3}), we obtain
\begin{align*}
\big(\bm{\mathrm F}_3(\bm{\mathfrak N},W),\bm{\mathfrak N}\big)_{\mathbb H}
&=-\beta_2\sin W
\Bigl(
4(\nabla\Delta\bm{\mathfrak N}\times\nabla\bm g)
+6(\Delta\bm{\mathfrak N}\times\Delta\bm g)\\
&\qquad\qquad
+4(\nabla\bm{\mathfrak N}\times\nabla\Delta\bm g)
+\bm{\mathfrak N}\times\Delta^2\bm g,\,
e^{W\mathcal G}\bm{\mathfrak N}
\Bigr)_{\mathbb H}.
\end{align*}
We estimate the four terms on the right-hand side separately.

For the first term, using the properties of the cross product and integration by parts, we obtain
\begin{align}{\label{term1}}
\big(
\nabla\Delta\bm{\mathfrak N}\times\nabla\bm g,\,
e^{W\mathcal G}\bm{\mathfrak N}
\big)_{\mathbb H}
&=
\big(
\nabla\Delta\bm{\mathfrak N},\,
\nabla\bm g\times e^{W\mathcal G}\bm{\mathfrak N}
\big)_{\mathbb H}\notag\\
&=-
\big(
\Delta\bm{\mathfrak N},\,
\nabla\big[
\nabla\bm g\times e^{W\mathcal G}\bm{\mathfrak N}
\big]
\big)_{\mathbb H}\notag\\
&=-
\big(
\Delta\bm{\mathfrak N},\,
\Delta\bm g\times e^{W\mathcal G}\bm{\mathfrak N}
+\nabla\bm g\times\nabla(e^{W\mathcal G}\bm{\mathfrak N})
\big)_{\mathbb H}.
\end{align}
Therefore, using \(\bm g\in \mathbb W^{4,\infty}\) and the Cauchy--Schwarz inequality, we write
\begin{align}
\left|
\big(
\nabla\Delta\bm{\mathfrak N}
\times\nabla\bm g,\,
e^{W\mathcal G}\bm{\mathfrak N}
\big)_{\mathbb H}
\right|
&\leq
C\|\Delta\bm{\mathfrak N}\|_{\mathbb H}
\left(
\|\nabla\bm{\mathfrak N}\|_{\mathbb H}
+\|\bm{\mathfrak N}\|_{\mathbb H}
\right).
\end{align}
For the second term, by the Cauchy--Schwarz inequality, we have
\begin{align}
\left|
\big(
\Delta\bm{\mathfrak N}
\times\Delta\bm g,\,
e^{W\mathcal G}\bm{\mathfrak N}
\big)_{\mathbb H}
\right|
&\leq
\|\Delta\bm g\|_{\mathbb{L}^\infty}
\|\Delta\bm{\mathfrak N}\|_{\mathbb H}
\|\bm{\mathfrak N}\|_{\mathbb H}\notag\\
&\leq
C\|\Delta\bm{\mathfrak N}\|_{\mathbb H}
\|\bm{\mathfrak N}\|_{\mathbb H}.
\label{eq:term2}
\end{align}
For the third term, we similarly obtain
\begin{align}
\left|
\big(
\nabla\bm{\mathfrak N}
\times\nabla\Delta\bm g,\,
e^{W\mathcal G}\bm{\mathfrak N}
\big)_{\mathbb H}
\right|
&\leq
\|\nabla\Delta\bm g\|_{\mathbb{L}^\infty}
\|\nabla\bm{\mathfrak N}\|_{\mathbb H}
\|\bm{\mathfrak N}\|_{\mathbb H}\notag\\
&\leq
C\|\nabla\bm{\mathfrak N}\|_{\mathbb H}
\|\bm{\mathfrak N}\|_{\mathbb H}.
\label{eq:term3}
\end{align}
Finally, for the fourth term, we get
\begin{align}
\left|
\big(
\bm{\mathfrak N}\times\Delta^2\bm g,\,
e^{W\mathcal G}\bm{\mathfrak N}
\big)_{\mathbb H}
\right|
&\leq
\|\Delta^2\bm g\|_{\mathbb{L}^\infty}
\|\bm{\mathfrak N}\|_{\mathbb H}^2\notag\\
&\leq
C\|\bm{\mathfrak N}\|_{\mathbb H}^2.
\label{eq:term4}
\end{align}
Combining the estimates \eqref{term1}--\eqref{eq:term4} and using \(|\sin W|\leq 1\), we deduce
\begin{align}
\left|
\big(
\bm{\mathrm F}_3(\bm{\mathfrak N},W),
\bm{\mathfrak N}
\big)_{\mathbb H}
\right|
&\leq C\beta_2\Bigl[
\|\Delta\bm{\mathfrak N}\|_{\mathbb H}
\bigl(
\|\bm{\mathfrak N}\|_{\mathbb H}
+\|\nabla\bm{\mathfrak N}\|_{\mathbb H}
\bigr)\notag\\
&\qquad\qquad
+\|\nabla\bm{\mathfrak N}\|_{\mathbb H}
\|\bm{\mathfrak N}\|_{\mathbb H}
+\|\bm{\mathfrak N}\|_{\mathbb H}^2
\Bigr].
\label{eq:F3_estimate}
\end{align}
Note that
\begin{align}
\|\nabla\bm{\mathfrak N}\|_{\mathbb H}
&\leq
\|\bm{\mathfrak N}\|_{\mathbb H}^{1/2}
\|\Delta\bm{\mathfrak N}\|_{\mathbb H}^{1/2}.
\label{eq:grad_bound}
\end{align}
By Young's inequality with exponents \(4/3\) and \(4\), we obtain
\begin{align}
\|\Delta\bm{\mathfrak N}\|_{\mathbb H}
\|\nabla\bm{\mathfrak N}\|_{\mathbb H}
&\leq
\|\bm{\mathfrak N}\|_{\mathbb H}^{1/2}
\|\Delta\bm{\mathfrak N}\|_{\mathbb H}^{3/2}
\leq
\frac{\delta}{3}\|\Delta\bm{\mathfrak N}\|_{\mathbb H}^2
+C_\delta\|\bm{\mathfrak N}\|_{\mathbb H}^2.
\end{align}
Moreover, Young's inequality yields
\begin{align}
\|\Delta\bm{\mathfrak N}\|_{\mathbb H}
\|\bm{\mathfrak N}\|_{\mathbb H}
&\leq
\frac{\delta}{3}\|\Delta\bm{\mathfrak N}\|_{\mathbb H}^2
+C_\delta\|\bm{\mathfrak N}\|_{\mathbb H}^2.
\end{align}
Similarly, using \eqref{eq:grad_bound} and applying Young's inequality, we have
\begin{align}
\|\nabla\bm{\mathfrak N}\|_{\mathbb H}
\|\bm{\mathfrak N}\|_{\mathbb H}
&\leq
\|\bm{\mathfrak N}\|_{\mathbb H}^{3/2}
\|\Delta\bm{\mathfrak N}\|_{\mathbb H}^{1/2}
\leq
\frac{\delta}{3}\|\Delta\bm{\mathfrak N}\|_{\mathbb H}^2
+C_\delta\|\bm{\mathfrak N}\|_{\mathbb H}^2.
\end{align}
Substituting these estimates into \eqref{eq:F3_estimate} and choosing \(\delta>0\), we conclude that
\begin{align*}
\left|
\big(
\bm{\mathrm F}_3(\bm{\mathfrak N},W),
\bm{\mathfrak N}
\big)_{\mathbb H}
\right|
&\leq
\delta\beta_2
\|\Delta\bm{\mathfrak N}\|_{\mathbb H}^2
+C_{\delta,\beta_2}
\|\bm{\mathfrak N}\|_{\mathbb H}^2.
\end{align*}
By the definition of \(\bm{\mathrm F}_4\) (see \eqref{eq:F4}), we have
\begin{align*}
\bm{\mathrm F}_4(\bm{\mathfrak N},W)
&=-\beta_2e^{-W\mathcal G}(1-\cos W)
\Bigl[
\Delta\bm{\mathfrak C}_1(\bm{\mathfrak N})
+\bm{\mathfrak C}_2(\bm{\mathfrak N})
\Bigr].
\end{align*}
Consequently, we write
\begin{align}
\big(
\bm{\mathrm F}_4(\bm{\mathfrak N},W),
\bm{\mathfrak N}
\big)_{\mathbb H}
&=-\beta_2(1-\cos W)
\big(
\Delta\bm{\mathfrak C}_1(\bm{\mathfrak N})
+\bm{\mathfrak C}_2(\bm{\mathfrak N}),\,
e^{W\mathcal G}\bm{\mathfrak N}
\big)_{\mathbb H}.
\label{eq:F4_orthogonality}
\end{align}
By integration by parts, we obtain
\begin{align}
\big(
\Delta\bm{\mathfrak C}_1(\bm{\mathfrak N}),\,
e^{W\mathcal G}\bm{\mathfrak N}
\big)_{\mathbb H}
&=
\big(
\bm{\mathfrak C}_1(\bm{\mathfrak N}),\,
\Delta(e^{W\mathcal G}\bm{\mathfrak N})
\big)_{\mathbb H}.
\label{eq:F4_integration_by_parts}
\end{align}
Recalling the definition of \(\bm{\mathfrak C}_1(\bm{\mathfrak N})\), and using the standard properties of the cross product together with the boundedness of \(\bm g\) and its spatial derivatives, we get
\begin{align}
|\bm{\mathfrak C}_1(\bm{\mathfrak N})|
&\leq C\bigl(
|\bm{\mathfrak N}|
+|\nabla\bm{\mathfrak N}|
\bigr).
\label{eq:C1_pointwise_bound}
\end{align}
Moreover, since \(\bm g\) and its spatial derivatives up to order four are bounded, the product rule gives
\begin{align}
|\Delta(e^{W\mathcal G}\bm{\mathfrak N})|
&\leq C\bigl(
|\Delta\bm{\mathfrak N}|
+|\nabla\bm{\mathfrak N}|
+|\bm{\mathfrak N}|
\bigr).
\label{eq:Delta_orthogonal_bound}
\end{align}
From \eqref{eq:F4_integration_by_parts}, \eqref{eq:C1_pointwise_bound}, and \eqref{eq:Delta_orthogonal_bound}, together with the Cauchy--Schwarz inequality, it follows that
\begin{align}
\left|
\big(
\Delta\bm{\mathfrak C}_1(\bm{\mathfrak N}),\,
e^{W\mathcal G}\bm{\mathfrak N}
\big)_{\mathbb H}
\right|
&\leq C\bigg[
\|\bm{\mathfrak N}\|_{\mathbb H}
\|\Delta\bm{\mathfrak N}\|_{\mathbb H}
+\|\bm{\mathfrak N}\|_{\mathbb H}
\|\nabla\bm{\mathfrak N}\|_{\mathbb H}
+\|\bm{\mathfrak N}\|_{\mathbb H}^2\notag\\
&\qquad
+\|\nabla\bm{\mathfrak N}\|_{\mathbb H}
\|\Delta\bm{\mathfrak N}\|_{\mathbb H}
+\|\nabla\bm{\mathfrak N}\|_{\mathbb H}^2
+\|\nabla\bm{\mathfrak N}\|_{\mathbb H}
\|\bm{\mathfrak N}\|_{\mathbb H}
\bigg].
\label{eq:DeltaC1_estimate}
\end{align}
Using \eqref{eq:grad_bound} and Young's inequality, we obtain
\begin{align}
\|\bm{\mathfrak N}\|_{\mathbb H}
\|\Delta\bm{\mathfrak N}\|_{\mathbb H}
&\leq
\frac{\delta}{4}\|\Delta\bm{\mathfrak N}\|_{\mathbb H}^2
+C_\delta\|\bm{\mathfrak N}\|_{\mathbb H}^2.
\label{eq:young_m_Delta_m}
\end{align}
Similarly, we have
\begin{align}
\|\nabla\bm{\mathfrak N}\|_{\mathbb H}^2
&\leq
\|\bm{\mathfrak N}\|_{\mathbb H}
\|\Delta\bm{\mathfrak N}\|_{\mathbb H}\leq
\frac{\delta}{4}\|\Delta\bm{\mathfrak N}\|_{\mathbb H}^2
+C_\delta\|\bm{\mathfrak N}\|_{\mathbb H}^2.
\label{eq:grad_sq_bound}\\
\|\nabla\bm{\mathfrak N}\|_{\mathbb H}
\|\bm{\mathfrak N}\|_{\mathbb H}
&\leq
\|\bm{\mathfrak N}\|_{\mathbb H}^{3/2}
\|\Delta\bm{\mathfrak N}\|_{\mathbb H}^{1/2}\leq
\frac{\delta}{4}\|\Delta\bm{\mathfrak N}\|_{\mathbb H}^2
+C_\delta\|\bm{\mathfrak N}\|_{\mathbb H}^2.
\label{eq:grad_m_bound}\\
\|\nabla\bm{\mathfrak N}\|_{\mathbb H}
\|\Delta\bm{\mathfrak N}\|_{\mathbb H}
&\leq
\|\bm{\mathfrak N}\|_{\mathbb H}^{1/2}
\|\Delta\bm{\mathfrak N}\|_{\mathbb H}^{3/2}\leq
\frac{\delta}{4}\|\Delta\bm{\mathfrak N}\|_{\mathbb H}^2
+C_\delta\|\bm{\mathfrak N}\|_{\mathbb H}^2.
\end{align}
Combining \eqref{eq:DeltaC1_estimate}--\eqref{eq:grad_m_bound}, we arrive at
\begin{align}
\left|
\big(
\Delta\bm{\mathfrak C}_1(\bm{\mathfrak N}),\,
e^{W\mathcal G}\bm{\mathfrak N}
\big)_{\mathbb H}
\right|
&\leq
\delta\|\Delta\bm{\mathfrak N}\|_{\mathbb H}^2
+C_\delta\|\bm{\mathfrak N}\|_{\mathbb H}^2.
\label{eq:DeltaC1_final}
\end{align}
Next, we estimate \(\bm{\mathfrak C}_2(\bm{\mathfrak N})\). Recall that
\begin{align}
\bm{\mathfrak C}_2(\bm{\mathfrak N})
&={}2(\nabla\Delta\bm{\mathfrak N}
\times\nabla\bm g)\times\bm g
+2(\nabla\Delta\bm{\mathfrak N}
\times\bm g)\times\nabla\bm g\notag\\
&\quad +(\Delta\bm{\mathfrak N}
\times\Delta\bm g)\times\bm g
+(\Delta\bm{\mathfrak N}
\times\bm g)\times\Delta\bm g
+2(\Delta\bm{\mathfrak N}
\times\nabla\bm g)\times\nabla\bm g.
\label{eq:C2_definition}
\end{align}
Using integration by parts for the terms containing \(\nabla\Delta\bm{\mathfrak N}\), and the boundedness of \(\bm g\) and its spatial derivatives together with the Cauchy--Schwarz inequality for the remaining terms, we obtain
\begin{align}
\left|
\big(
\bm{\mathfrak C}_2(\bm{\mathfrak N}),\,
e^{W\mathcal G}\bm{\mathfrak N}
\big)_{\mathbb H}
\right|
&\leq
C\|\Delta\bm{\mathfrak N}\|_{\mathbb H}
\bigl(
\|\bm{\mathfrak N}\|_{\mathbb H}
+\|\nabla\bm{\mathfrak N}\|_{\mathbb H}
\bigr).
\label{eq:C2_combined}
\end{align}
Young's inequality yields
\begin{align}
\left|
\big(
\bm{\mathfrak C}_2(\bm{\mathfrak N}),\,
e^{W\mathcal G}\bm{\mathfrak N}
\big)_{\mathbb H}
\right|
&\leq
\delta\|\Delta\bm{\mathfrak N}\|_{\mathbb H}^2
+C_\delta\|\bm{\mathfrak N}\|_{\mathbb H}^2.
\label{eq:C2_final}
\end{align}
Finally, since \(|1-\cos W|\leq 2\), combining \eqref{eq:F4_orthogonality}, \eqref{eq:DeltaC1_final}, and \eqref{eq:C2_final}, and choosing \(\delta>0\), we conclude that
\begin{align}
\left|
\big(
\bm{\mathrm F}_4(\bm{\mathfrak N},W),\,
\bm{\mathfrak N}
\big)_{\mathbb H}
\right|
&\leq
2\delta\beta_2
\|\Delta\bm{\mathfrak N}\|_{\mathbb H}^2
+C_{\delta,\beta_2}
\|\bm{\mathfrak N}\|_{\mathbb H}^2.
\label{eq:F4_final}
\end{align}
Recall that
\begin{align*}
\bm{\mathrm F}_5(\bm{\mathfrak N},W)
&= -\beta_4\bm{\mathfrak N}\times
\Bigl[e^{-W\mathcal G}\sin W
\bigl(\bm{\mathfrak N}\times\Delta\bm g
+2\nabla\bm{\mathfrak N}\times\nabla\bm g\bigr)\Bigr],\\
\bm{\mathrm F}_6(\bm{\mathfrak N},W)
&= -\beta_4\bm{\mathfrak N}\times
\Bigl[e^{-W\mathcal G}(1-\cos W)\bm{\mathfrak C}_1(\bm{\mathfrak N})\Bigr],\\
\bm{\mathrm F}_7(\bm{\mathfrak N},W)
&= 2\beta_5\nabla(|\bm{\mathfrak N}|^2)\,
e^{-W\mathcal G}\sin W\,(\bm{\mathfrak N}\times\nabla\bm g),\\
\bm{\mathrm F}_8(\bm{\mathfrak N},W)
&= 2\beta_5\nabla(|\bm{\mathfrak N}|^2)\,
e^{-W\mathcal G}(1-\cos W)
\bigl[(\bm{\mathfrak N}\times\bm g)\times\nabla\bm g
+(\bm{\mathfrak N}\times\nabla\bm g)\times\bm g\bigr].
\end{align*}
Since \((\bm a\times\bm b)\cdot\bm a=0\), we have
\begin{align}
(\bm{\mathrm F}_5(\bm{\mathfrak N},W),\bm{\mathfrak N})_{\mathbb H}
=(\bm{\mathrm F}_6(\bm{\mathfrak N},W),\bm{\mathfrak N})_{\mathbb H}=0,
\label{eq:F5_F6_zero}
\end{align}
and similarly 
\begin{align}
(\bm{\mathrm F}_{12}(\bm{\mathfrak N},W),\bm{\mathfrak N})_{\mathbb H}&=0,\label{eq:F12_zero}\\
(\bm{\mathrm F}_{13}(\bm{\mathfrak N},W),\bm{\mathfrak N})_{\mathbb H}&=0.\label{eq:F13_zero}
\end{align}
Using $|\bm g|=1$ (see \eqref{gassum}) and the identity
\begin{align}
e^{W\mathcal G}\bm v=\bm v+\sin W\,(\bm v\times\bm g)+(1-\cos W)\bigl(\bm g(\bm v\cdot\bm g)-\bm v\bigr),
\end{align}
a direct computation gives
\begin{align}
e^{-W\mathcal G}\bigl[\nabla(e^{W\mathcal G}\bm{\mathfrak N})-e^{W\mathcal G}\nabla\bm{\mathfrak N}\bigr]
=\bm{\mathfrak N}\times\bm a,
\end{align}
where $\bm a:=\sin W\,\nabla\bm g+(1-\cos W)(\bm g\times\nabla\bm g)$. Hence, a simple calculation yields
\begin{align}
\mathbf F_7+\mathbf F_8=2\beta_5\nabla(|\bm{\mathfrak N}|^2)\,(\bm{\mathfrak N}\times\bm a)
\end{align}
is pointwise orthogonal to $\bm{\mathfrak N}$, so that
\begin{align}
\bigl(\mathbf F_7(\bm{\mathfrak N},W)+\mathbf F_8(\bm{\mathfrak N},W),\bm{\mathfrak N}\bigr)_{\mathbb H}=0.
\end{align}

A simple calculation yields
\begin{align}
\left|
\bigl(
\bm{\mathrm F}_{10}(\bm{\mathfrak N},W)
+\bm{\mathrm F}_{11}(\bm{\mathfrak N},W),
\bm{\mathfrak N}
\bigr)_{\mathbb H}
\right|
&\leq
C_{{\nu}_{\infty}}\|\bm{\mathfrak N}\|_{\mathbb H}^2.
\label{eq:F10_F11_estimate}
\end{align}
Hence, for every \(\varepsilon,\delta>0\), we conclude that
\begin{align}
\left|
\sum_{\substack{i=1\\i\neq 9}}^{13}
\big(
\bm{\mathrm F}_i(\bm{\mathfrak N},W),
\bm{\mathfrak N}
\big)_{\mathbb H}
\right|
&\leq
2\varepsilon\beta_1
\|\nabla\bm{\mathfrak N}\|_{\mathbb H}^2
+3\delta\beta_2
\|\Delta\bm{\mathfrak N}\|_{\mathbb H}^2
+C_{\varepsilon,\delta,\beta_1,\beta_2,{\nu}_{\infty}}
\|\bm{\mathfrak N}\|_{\mathbb H}^2,
\end{align}
where the constant \(C_{\varepsilon,\delta,\beta_1,\beta_2,{\nu}_{\infty}}>0\).
\end{proof}

\begin{lemma}\label{lem:F_estimate}
For every \(\varepsilon,\delta>0\), there exists a constant
\(C=C(\delta,\varepsilon,\beta_1,\beta_2,\beta_4,\beta_5,{\nu}_{\infty})>0\), such that
\begin{align}
\left|
\bigl(\bm{\mathrm F}(\bm{\mathfrak N},W),-\Delta\bm{\mathfrak N}\bigr)_{\mathbb H}
\right|
&\le 8\delta\beta_2\|\nabla\Delta\bm{\mathfrak N}\|_{\mathbb H}^2
+7\varepsilon\beta_1\|\Delta\bm{\mathfrak N}\|_{\mathbb H}^2
+C\|\bm{\mathfrak N}\|_{\mathbb H^1}^2
\notag\\
&\qquad
+C\bigl(1+\|\bm{\mathfrak N}\|_{\mathbb H}^{10}\bigr).
\label{Fest}
\end{align}
\end{lemma}

\begin{proof}
Similar to the previous lemma, we proceed term by term. We establish the required estimate for \(\bm{\mathrm F}\) by estimating each \(\bm{\mathrm F}_i\) separately. For \(\bm{\mathrm F}_1\), using the Cauchy--Schwarz inequality, Holder's inequality, Young's inequality, \(|\sin W|\le 1\), and the boundedness of \(\nabla\bm g,\Delta\bm g\), we obtain
\begin{align}{\label{f1f}}
\left|
\left(
\bm{\mathrm F}_1(\bm{\mathfrak N},W),
-\Delta\bm{\mathfrak N}
\right)_{\mathbb H}
\right|
&\leq
 \beta_1 
\left(
\|\bm{\mathfrak N}\times\Delta\bm g\|_{\mathbb H}
+2\|\nabla\bm{\mathfrak N}\times\nabla\bm g\|_{\mathbb H}
\right)
\|\Delta\bm{\mathfrak N}\|_{\mathbb H}\notag\\
&\leq
C \beta_1 
\left(
\|\bm{\mathfrak N}\|_{\mathbb H}
+\|\nabla\bm{\mathfrak N}\|_{\mathbb H}
\right)
\|\Delta\bm{\mathfrak N}\|_{\mathbb H}\notag\\
&\leq
\varepsilon\beta_1\|\Delta\bm{\mathfrak N}\|_{\mathbb H}^2
+
C_{\varepsilon,\beta_1}
\|\bm{\mathfrak N}\|_{\mathbb H^1}^2.
\end{align}
From \eqref{eq:F2}, together with \(|1-\cos W|\leq 2\) and 
\begin{align*}
|\bm{\mathfrak C}_1(\bm{\mathfrak N})|
&\leq C\bigl(|\bm{\mathfrak N}|+|\nabla\bm{\mathfrak N}|\bigr),
\end{align*}
which follows from \eqref{eq:C1} and the boundedness of \(\bm g,\nabla\bm g,\Delta\bm g\), we similarly obtain
\begin{align}{\label{f2f}}
\left|
\left(
\bm{\mathrm F}_2(\bm{\mathfrak N},W),
-\Delta\bm{\mathfrak N}
\right)_{\mathbb H}
\right|
\leq
2 \beta_1 
\|\bm{\mathfrak C}_1(\bm{\mathfrak N})\|_{\mathbb H}
\|\Delta\bm{\mathfrak N}\|_{\mathbb H}
&\leq
C \beta_1 
\left(
\|\bm{\mathfrak N}\|_{\mathbb H}
+\|\nabla\bm{\mathfrak N}\|_{\mathbb H}
\right)
\|\Delta\bm{\mathfrak N}\|_{\mathbb H}\notag\\
&\leq
\varepsilon\beta_1\|\Delta\bm{\mathfrak N}\|_{\mathbb H}^2
+
C_{\varepsilon,\beta_1}
\|\bm{\mathfrak N}\|_{\mathbb H^1}^2.
\end{align}
Recall \eqref{eq:F3}. Using the Cauchy--Schwarz inequality, we get
\begin{align}
\left|
\big(
\bm{\mathrm F}_3(\bm{\mathfrak N},W),
-\Delta\bm{\mathfrak N}
\big)_{\mathbb H}
\right|
&\leq
C\beta_2\Bigl[
\|\nabla\Delta\bm{\mathfrak N}\|_{\mathbb H}
\|\Delta\bm{\mathfrak N}\|_{\mathbb H}
+\|\Delta\bm{\mathfrak N}\|_{\mathbb H}^2
+\bigl(\|\nabla\bm{\mathfrak N}\|_{\mathbb H}
+\|\bm{\mathfrak N}\|_{\mathbb H}\bigr)
\|\Delta\bm{\mathfrak N}\|_{\mathbb H}
\Bigr].
\end{align}
Applying Young's inequality, we obtain
\begin{align*}
C\beta_2\|\nabla\Delta\bm{\mathfrak N}\|_{\mathbb H}
\|\Delta\bm{\mathfrak N}\|_{\mathbb H}
&\leq
\delta\beta_2\|\nabla\Delta\bm{\mathfrak N}\|_{\mathbb H}^2
+C_{\delta,\beta_2}\|\Delta\bm{\mathfrak N}\|_{\mathbb H}^2,\\
C\beta_2\bigl(\|\nabla\bm{\mathfrak N}\|_{\mathbb H}
+\|\bm{\mathfrak N}\|_{\mathbb H}\bigr)
\|\Delta\bm{\mathfrak N}\|_{\mathbb H}
&\leq
\varepsilon\beta_1\|\Delta\bm{\mathfrak N}\|_{\mathbb H}^2
+C_{\varepsilon,\beta_1,\beta_2}\|\bm{\mathfrak N}\|_{\mathbb H^1}^2.
\end{align*}
Moreover, integrating by parts and using the boundary conditions, we deduce
\begin{align*}
C_{\delta,\beta_2}\|\Delta\bm{\mathfrak N}\|_{\mathbb H}^2
= -C_{\delta,\beta_2}\bigl(\nabla\bm{\mathfrak N},\nabla\Delta\bm{\mathfrak N}\bigr)_{\mathbb H}
&\leq
C_{\delta,\beta_2}\|\nabla\bm{\mathfrak N}\|_{\mathbb H}\|\nabla\Delta\bm{\mathfrak N}\|_{\mathbb H}\\
&\leq
\delta\beta_2\|\nabla\Delta\bm{\mathfrak N}\|_{\mathbb H}^2
+C_{\delta,\beta_2}\|\nabla\bm{\mathfrak N}\|_{\mathbb H}^2.
\end{align*}
Hence, from the above estimates, we conclude that
\begin{align}{\label{f3f}}
\left|
\big(
\bm{\mathrm F}_3(\bm{\mathfrak N},W),
-\Delta\bm{\mathfrak N}
\big)_{\mathbb H}
\right|
&\leq
2\delta\beta_2
\|\nabla\Delta\bm{\mathfrak N}\|_{\mathbb H}^2
+\varepsilon\beta_1
\|\Delta\bm{\mathfrak N}\|_{\mathbb H}^2
+C_{\varepsilon,\delta,\beta_1,\beta_2}
\|\bm{\mathfrak N}\|_{\mathbb H^1}^2.
\end{align}
Recall the definitions of \(\bm{\mathfrak C}_1\) and \(\bm{\mathfrak C}_2\):
\begin{align*}
\bm{\mathfrak C}_1(\bm{\mathfrak N})
&={}(\bm{\mathfrak N}\times\Delta\bm g)\times\bm g
+(\bm{\mathfrak N}\times\bm g)\times\Delta\bm g
+2(\nabla\bm{\mathfrak N}\times\nabla\bm g)\times\bm g\\
&\quad +2(\nabla\bm{\mathfrak N}\times\bm g)\times\nabla\bm g
+2(\bm{\mathfrak N}\times\nabla\bm g)\times\nabla\bm g,\\[2mm]
\bm{\mathfrak C}_2(\bm{\mathfrak N})
&={}2(\nabla\Delta\bm{\mathfrak N}\times\nabla\bm g)\times\bm g
+2(\nabla\Delta\bm{\mathfrak N}\times\bm g)\times\nabla\bm g
+(\Delta\bm{\mathfrak N}\times\Delta\bm g)\times\bm g\\
&\quad +(\Delta\bm{\mathfrak N}\times\bm g)\times\Delta\bm g
+2(\Delta\bm{\mathfrak N}\times\nabla\bm g)\times\nabla\bm g,
\end{align*}
and
\begin{align*}
\bm{\mathrm F}_4(\bm{\mathfrak N},W)
&=-\beta_2e^{-W\mathcal G}(1-\cos W)
\bigl[
\Delta\bm{\mathfrak C}_1(\bm{\mathfrak N})
+\bm{\mathfrak C}_2(\bm{\mathfrak N})
\bigr].
\end{align*}
By the product rule, the boundedness of \(\bm g\) and its derivatives, and the Cauchy--Schwarz inequality, we get
\begin{align}
|\Delta\bm{\mathfrak C}_1(\bm{\mathfrak N})|
&\leq C\bigl(
|\nabla\Delta\bm{\mathfrak N}|
+|\Delta\bm{\mathfrak N}|
+|\nabla\bm{\mathfrak N}|
+|\bm{\mathfrak N}|
\bigr),\notag\\
|\bm{\mathfrak C}_2(\bm{\mathfrak N})|
&\leq C\bigl(
|\nabla\Delta\bm{\mathfrak N}|
+|\Delta\bm{\mathfrak N}|
\bigr).
\label{c1c2}
\end{align}
Using \eqref{c1c2}, we obtain
\begin{align}
\left|
\bigl(
\bm{\mathrm F}_4(\bm{\mathfrak N},W),
-\Delta\bm{\mathfrak N}
\bigr)_{\mathbb H}
\right|
&\leq
C\beta_2\Bigl[
\|\nabla\Delta\bm{\mathfrak N}\|_{\mathbb H}
\|\Delta\bm{\mathfrak N}\|_{\mathbb H}
+\|\Delta\bm{\mathfrak N}\|_{\mathbb H}^2\notag\\
&\qquad\qquad
+\bigl(
\|\nabla\bm{\mathfrak N}\|_{\mathbb H}
+\|\bm{\mathfrak N}\|_{\mathbb H}
\bigr)
\|\Delta\bm{\mathfrak N}\|_{\mathbb H}
\Bigr].
\label{F4esti}
\end{align}
Applying Young's inequality to the first and last terms in \eqref{F4esti}, we arrive at
\begin{align*}
\left|
\bigl(
\bm{\mathrm F}_4(\bm{\mathfrak N},W),
-\Delta\bm{\mathfrak N}
\bigr)_{\mathbb H}
\right|
&\leq
\delta\beta_2\|\nabla\Delta\bm{\mathfrak N}\|_{\mathbb H}^2
+\varepsilon\beta_1\|\Delta\bm{\mathfrak N}\|_{\mathbb H}^2
+C_{\delta,\beta_2}\|\Delta\bm{\mathfrak N}\|_{\mathbb H}^2
+C_{\varepsilon,\beta_1,\beta_2}
\|\bm{\mathfrak N}\|_{\mathbb H^1}^2.
\end{align*}
We also have
\begin{align*}
C_{\delta,\beta_2}\|\Delta\bm{\mathfrak N}\|_{\mathbb H}^2
= -C_{\delta,\beta_2}\bigl(\nabla\bm{\mathfrak N},\nabla\Delta\bm{\mathfrak N}\bigr)_{\mathbb H}&\leq C_{\delta,\beta_2}\|\nabla\bm{\mathfrak N}\|_{\mathbb H}\|\nabla\Delta\bm{\mathfrak N}\|_{\mathbb H}\\
&\leq \delta\beta_2\|\nabla\Delta\bm{\mathfrak N}\|_{\mathbb H}^2
+C_{\delta,\beta_2}\|\nabla\bm{\mathfrak N}\|_{\mathbb H}^2.
\end{align*}
Combining the above estimates, we conclude that
\begin{align}{\label{f4f}}
\left|
\bigl(
\bm{\mathrm F}_4(\bm{\mathfrak N},W),
-\Delta\bm{\mathfrak N}
\bigr)_{\mathbb H}
\right|
&\leq
2\delta\beta_2
\|\nabla\Delta\bm{\mathfrak N}\|_{\mathbb H}^2
+\varepsilon\beta_1
\|\Delta\bm{\mathfrak N}\|_{\mathbb H}^2
+C_{\varepsilon,\delta,\beta_1,\beta_2}
\|\bm{\mathfrak N}\|_{\mathbb H^1}^2.
\end{align}
For the term
\begin{align*}
\bm{\mathrm F}_5(\bm{\mathfrak N},W)
&=-\beta_4\,\bm{\mathfrak N}\times\Bigl[e^{-W\mathcal G}\sin W\bigl(\bm{\mathfrak N}\times\Delta\bm g
+2\nabla\bm{\mathfrak N}\times\nabla\bm g\bigr)\Bigr],
\end{align*}
the Cauchy--Schwarz and Hölder inequalities give
\begin{align*}
\left|\bigl(\bm{\mathrm F}_5(\bm{\mathfrak N},W),-\Delta\bm{\mathfrak N}\bigr)_{\mathbb H}\right|
&\le C\beta_4\|\bm{\mathfrak N}\|_{\mathbb{L}^\infty}\|\bm{\mathfrak N}\|_{\mathbb H^1}\|\Delta\bm{\mathfrak N}\|_{\mathbb H}.
\end{align*}
Since \(\ms D\subset\mathbb R\) is bounded, the Gagliardo--Nirenberg inequality \cite{Nirenberg1959} gives
\begin{align}
\|\bm{\mathfrak N}\|_{\mathbb{L}^\infty}
&\le C\bigl(\|\bm{\mathfrak N}\|_{\mathbb H}^{3/4}\|\Delta\bm{\mathfrak N}\|_{\mathbb H}^{1/4}
+\|\bm{\mathfrak N}\|_{\mathbb H}\bigr),\\
\|\nabla\bm{\mathfrak N}\|_{\mathbb H}
&\le C\bigl(\|\bm{\mathfrak N}\|_{\mathbb H}^{1/2}\|\Delta\bm{\mathfrak N}\|_{\mathbb H}^{1/2}
+\|\bm{\mathfrak N}\|_{\mathbb H}\bigr).
\end{align}
Therefore,
\begin{align*}
\left|\bigl(\bm{\mathrm F}_5(\bm{\mathfrak N},W),-\Delta\bm{\mathfrak N}\bigr)_{\mathbb H}\right|
&\le C\beta_4\Bigl(
\|\bm{\mathfrak N}\|_{\mathbb H}^{5/4}\|\Delta\bm{\mathfrak N}\|_{\mathbb H}^{7/4}
+\|\bm{\mathfrak N}\|_{\mathbb H}^{3/2}\|\Delta\bm{\mathfrak N}\|_{\mathbb H}^{3/2}\\
&\qquad\qquad
+\|\bm{\mathfrak N}\|_{\mathbb H}^{7/4}\|\Delta\bm{\mathfrak N}\|_{\mathbb H}^{5/4}
+\|\bm{\mathfrak N}\|_{\mathbb H}^{2}\|\Delta\bm{\mathfrak N}\|_{\mathbb H}
\Bigr).
\end{align*}
Applying Young's inequality to each of the four terms, we obtain
\begin{align}{\label{f5ff}}
\left|\bigl(\bm{\mathrm F}_5(\bm{\mathfrak N},W),-\Delta\bm{\mathfrak N}\bigr)_{\mathbb H}\right|
&\le\varepsilon\beta_1\|\Delta\bm{\mathfrak N}\|_{\mathbb H}^{2}
+C_{\varepsilon,\beta_1,\beta_4}\bigl(1+\|\bm{\mathfrak N}\|_{\mathbb H}^{10}\bigr),
\end{align}
where \(C_{\varepsilon,\beta_1,\beta_4}>0\) depends on \(\varepsilon,\beta_1,\beta_4\), but not on \(W\).

Recall the definition of \(\bm{\mathrm F}_6\) from \eqref{eq:F6}. We obtain
\begin{align*}
\left|
\bigl(\bm{\mathrm F}_6(\bm{\mathfrak N},W),-\Delta\bm{\mathfrak N}\bigr)_{\mathbb H}
\right|
&\le C\beta_4\|\bm{\mathfrak N}\|_{\mathbb{L}^\infty}\|\bm{\mathfrak N}\|_{\mathbb H^1}\|\Delta\bm{\mathfrak N}\|_{\mathbb H}.
\end{align*}
This is the same product as for \(\bm{\mathrm F}_5\), and proceeding exactly as there yields
\begin{align}{\label{f6f}}
\left|
\bigl(\bm{\mathrm F}_6(\bm{\mathfrak N},W),-\Delta\bm{\mathfrak N}\bigr)_{\mathbb H}
\right|
&\le \varepsilon\beta_1\|\Delta\bm{\mathfrak N}\|_{\mathbb H}^{2}
+C_{\varepsilon,\beta_1,\beta_4}\bigl(1+\|\bm{\mathfrak N}\|_{\mathbb H}^{10}\bigr).
\end{align}
For \(\bm{\mathrm F}_7\), \(\bm{\mathrm F}_8\), and \(\bm{\mathrm F}_9\), the estimate is analogous to that for \(\bm{\mathrm F}_5\) and \(\bm{\mathrm F}_6\). Indeed, we have
\begin{align*}
\left|
\bigl(\bm{\mathrm F}_i(\bm{\mathfrak N},W),-\Delta\bm{\mathfrak N}\bigr)_{\mathbb H}
\right|
&\le C\beta_5\|\bm{\mathfrak N}\|_{\mathbb{L}^\infty}^2\|\bm{\mathfrak N}\|_{\mathbb H^1}\|\Delta\bm{\mathfrak N}\|_{\mathbb H}.
\end{align*}
Using the Gagliardo--Nirenberg inequality, we obtain
\begin{align}{\label{fie}}
\left|
\bigl(\bm{\mathrm F}_i(\bm{\mathfrak N},W),-\Delta\bm{\mathfrak N}\bigr)_{\mathbb H}
\right|\leq C\beta_5\|\bm{\mathfrak N}\|_{\mathbb{L}^\infty}^2
\|\bm{\mathfrak N}\|_{\mathbb H^1}
\|\Delta\bm{\mathfrak N}\|_{\mathbb H}
&\le
\delta\beta_2\|\nabla\Delta\bm{\mathfrak N}\|_{\mathbb H}^2
+C_{\delta,\beta_2,\beta_5}\|\bm{\mathfrak N}\|_{\mathbb H}^8.
\end{align}
For \(\bm{\mathrm F}_{10}\) and \(\bm{\mathrm F}_{11}\), we write
\begin{align}{\label{f10}}
\left|
\bigl(\bm{\mathrm F}_{10}(\bm{\mathfrak N},W)+\bm{\mathrm F}_{11}(\bm{\mathfrak N},W),-\Delta\bm{\mathfrak N}\bigr)_{\mathbb H}
\right|
&\le C|\nu|\|\bm{\mathfrak N}\|_{\mathbb H}\|\Delta\bm{\mathfrak N}\|_{\mathbb H}\\
&\le \varepsilon{\beta_1}\|\Delta\bm{\mathfrak N}\|_{\mathbb H}^2
+C_{\beta_1,{\nu}_{\infty}}\|\bm{\mathfrak N}\|_{\mathbb H}^2.
\end{align}
For \(\bm{\mathrm F}_{12}\) and \(\bm{\mathrm F}_{13}\), we can similarly write like \eqref{fie}. Indeed,
\begin{align*}
\left|
\bigl(\bm{\mathrm F}_{12}(\bm{\mathfrak N},W)+\bm{\mathrm F}_{13}(\bm{\mathfrak N},W),-\Delta\bm{\mathfrak N}\bigr)_{\mathbb H}
\right|
&\le C|\nu|\|\bm{\mathfrak N}\|_{\mathbb H}\|\bm{\mathfrak N}\|_{\mathbb{L}^\infty}\|\Delta\bm{\mathfrak N}\|_{\mathbb H}\\
&\le C_{{\nu}_{\infty}} \|\bm{\mathfrak N}\|_{\mathbb H^1}\|\bm{\mathfrak N}\|_{\mathbb{L}^\infty}\|\Delta\bm{\mathfrak N}\|_{\mathbb H}.
\end{align*}
Thus, by the same Gagliardo--Nirenberg and Young arguments as above,
\begin{align}{\label{f1213}}
\left|
\bigl(\bm{\mathrm F}_{12}(\bm{\mathfrak N},W)+\bm{\mathrm F}_{13}(\bm{\mathfrak N},W),-\Delta\bm{\mathfrak N}\bigr)_{\mathbb H}
\right|
&\le
\delta\beta_2\|\nabla\Delta\bm{\mathfrak N}\|_{\mathbb H}^2
+C_{{\nu}_{\infty},\delta,\beta_2,\beta_5}\|\bm{\mathfrak N}\|_{\mathbb H}^8.
\end{align}
Combining the estimates \eqref{f1f}--\eqref{f1213}, we arrive at
\begin{align}
\left|
\bigl(\bm{\mathrm F}(\bm{\mathfrak N},W),-\Delta\bm{\mathfrak N}\bigr)_{\mathbb H}
\right|
&\le 8\delta\beta_2\|\nabla\Delta\bm{\mathfrak N}\|_{\mathbb H}^2
+7\varepsilon\beta_1\|\Delta\bm{\mathfrak N}\|_{\mathbb H}^2
+C_{\delta,\varepsilon,\beta_1,\beta_2,\beta_4}\|\bm{\mathfrak N}\|_{\mathbb H^1}^2
\notag\\
&\qquad
+C_{\varepsilon,\delta,{\nu}_{\infty},\beta_1,\beta_2,\beta_4,\beta_5}\bigl(1+\|\bm{\mathfrak N}\|_{\mathbb H}^{10}\bigr).
\label{Fest1}
\end{align}
\end{proof}

\subsection{Faedo--Galerkin Approximation}\label{subsec:faedo_galerkin}

\begin{proof}[Proof of Theorem~\ref{thm:existence_uniqueness}]

\noindent\textbf{(Existence)}

Let \(\mathcal A=-\Delta\) denote the Neumann Laplacian on
\(\mathbb H(\ms D;\mathbb R^3)\), with domain
\begin{align*}
\ms D(\mathcal A)=\left\{
\bm v\in\mathbb H^2(\ms D;\mathbb R^3):
\frac{\partial\bm v}{\partial\bm n}=0
\text{ on }\partial\ms D
\right\},
\end{align*}
where \(\bm n\) denotes the outward unit normal to \(\partial\ms D\).
Let \(\{e_j\}_{j\in\mathbb N}\) be a complete orthonormal system
of \(\mathbb H(\ms D;\mathbb R^3)\) consisting of eigenfunctions
of \(\mathcal A\), with corresponding eigenvalues
\(\{\lambda_j\}_{j\in\mathbb N}\) satisfying
\begin{align*}
\mathcal A e_j=\lambda_j e_j,\ \
0\le\lambda_1\le\lambda_2\le\cdots,
\ \ \lambda_j\longrightarrow\infty
\ \ \text{as }j\to\infty.
\end{align*}
For each \(n\in\mathbb N\), we introduce the finite-dimensional space
\begin{align*}
\mathbb H_n
:= \operatorname{span}\{e_1,e_2,\ldots,e_n\}.
\end{align*}
Let \(\mathscr P_n:\mathbb H(\ms D;\mathbb R^3)\longrightarrow\mathbb H_n\)
be the orthogonal projection given by
\begin{align*}
\mathscr P_n\bm v
= \sum_{j=1}^{n}
(\bm v,e_j)_{\mathbb H}\,e_j,
\qquad
\bm v\in\mathbb H(\ms D;\mathbb R^3).
\end{align*}
Since \(\mathbb H_n\) is spanned by eigenfunctions of \(\mathcal A\), the projection \(\mathscr P_n\) commutes with \(\mathcal A\) on \(\ms D(\mathcal A)\). With this setting, we now consider the following finite-dimensional approximation:
\begin{equation}\label{eq:galerkin_approximation}
\begin{aligned}
\frac{d\bm{\mathfrak N}_n(t)}{dt}
=\mathscr P_n\Big[
&\beta_1\Delta\bm{\mathfrak N}_n(t)
-\beta_2\Delta^2\bm{\mathfrak N}_n(t)+\beta_3(1-|\bm{\mathfrak N}_n(t)|^2)
  \bm{\mathfrak N}_n(t)\\
&-\beta_4\bm{\mathfrak N}_n(t)
  \times\Delta\bm{\mathfrak N}_n(t)+\beta_5\Delta\bigl(
  |\bm{\mathfrak N}_n(t)|^2\bm{\mathfrak N}_n(t)
  \bigr)\\
&+\nu\nabla\bm{\mathfrak N}_n(t)
+\bm{\mathfrak N}_n(t)\times
  (\nu\nabla\bm{\mathfrak N}_n(t))+\bm{\mathrm{F}}(\bm{\mathfrak N}_n(t),W(t))
\Big],
\end{aligned}
\end{equation}
with initial condition
\begin{equation}\label{eq:galerkin_initial}
\bm{\mathfrak N}_n(0)=\mathscr P_n\bm{\mathfrak N}_0.
\end{equation}
It is straightforward to verify that the right-hand side of
\eqref{eq:galerkin_approximation} is locally
Lipschitz. Therefore, by the standard theory of ordinary differential equations in finite-dimensional spaces, there exists a solution \(\bm{\mathfrak N}_n\) to the Galerkin system \eqref{eq:galerkin_approximation}--\eqref{eq:galerkin_initial}.

We now derive some \textit{a priori} estimates for the approximations \(\{\bm{\mathfrak N}^n\}_{n\in\mathbb{N}}\) given in the following lemma.
\begin{lemma}\label{lem:uniform-bounds}
There exists a constant
\[
C=C\bigl(T,\|\bm{\mathfrak N}_0\|_{\mathbb{H}},\nu_\infty,\beta_1,\beta_2,\beta_3,\beta_4,\beta_5\bigr)>0,
\]
independent of $n$, such that the following inequalities hold for each $n\in\mathbb{N}$:
\begin{gather}
\sup_{t\in[0,T]}\|\bm{\mathfrak N}^n(t)\|_{\mathbb{H}}^2 \leq C, \label{eq:bound-H}\\
\int_0^T \|\Delta\bm{\mathfrak N}^n(s)\|_{\mathbb{H}}^2\,\mathrm{d}s \leq C, \label{eq:bound-Delta}\\
\int_0^T \|\bm{\mathfrak N}^n(s)\|_{\mathbb L^4}^4\,\mathrm{d}s \leq C, \label{eq:bound-L4}\\
\sup_{t\in[0,T]}\|\bm{\mathfrak N}^n(t)\|_{\mathbb{H}^1}^2 \leq C, \label{eq:bound-H1}\\
\int_0^T \|\bm{\mathfrak N}^n(s)\|_{\mathbb{H}^3}^2\,\mathrm{d}s \leq C. \label{eq:bound-H3}
\end{gather}
\end{lemma}
\begin{proof}
Taking the \(\mathbb H\)-inner product of \eqref{eq:galerkin_approximation} with \(\bm{\mathfrak N}_n(t)\), and using the fact that \(\mathscr P_n\) is an orthogonal projection, we obtain
\begin{align}
\frac{1}{2}\frac{d}{dt}\|\bm{\mathfrak N}_n(t)\|_{\mathbb H}^2
&= -\beta_1\|\nabla\bm{\mathfrak N}_n(t)\|_{\mathbb H}^2
-\beta_2\|\Delta\bm{\mathfrak N}_n(t)\|_{\mathbb H}^2 \notag\\
&\quad +\beta_3\bigl((1-|\bm{\mathfrak N}_n(t)|^2)\bm{\mathfrak N}_n(t),\bm{\mathfrak N}_n(t)\bigr)_{\mathbb H} \notag\\
&\quad +\beta_5\bigl(\Delta(|\bm{\mathfrak N}_n(t)|^2\bm{\mathfrak N}_n(t)),\bm{\mathfrak N}_n(t)\bigr)_{\mathbb H} \notag\\
&\quad +\bigl(\nu\nabla\bm{\mathfrak N}_n(t),\bm{\mathfrak N}_n(t)\bigr)_{\mathbb H}
+\bigl(\bm{\mathrm{F}}(\bm{\mathfrak N}_n(t),W(t)),\bm{\mathfrak N}_n(t)\bigr)_{\mathbb H}.
\label{eq:energy_identity}
\end{align}
From Lemma~\ref{f-f9}, choosing \(\varepsilon=\tfrac18\) and \(\delta=\tfrac1{12}\), we deduce
\begin{align}\label{f-f9new}
\left|
\sum_{\substack{i=1\\i\neq 9}}^{13}
\bigl(\bm{\mathrm F}_i(\bm{\mathfrak N}_n,W),\bm{\mathfrak N}_n\bigr)_{\mathbb H}
\right|
&\le
\frac{\beta_1}{4}
\|\nabla\bm{\mathfrak N}_n\|_{\mathbb H}^2
+\frac{\beta_2}{4}
\|\Delta\bm{\mathfrak N}_n\|_{\mathbb H}^2
+C_{\beta_1,\beta_2,{\nu}_{\infty}}
\|\bm{\mathfrak N}_n\|_{\mathbb H}^2.
\end{align}
Moreover, from Lemma~\ref{lemf9}, we infer
\begin{align}
\beta_5\bigl(
\Delta(|\bm{\mathfrak N}_n|^2\bm{\mathfrak N}_n),
\bm{\mathfrak N}_n
\bigr)_{\mathbb H}
+
\bigl(\bm{\mathrm F}_9(\bm{\mathfrak N}_n,W),\bm{\mathfrak N}_n\bigr)_{\mathbb H}
&\le 0.
\label{eq:F7F8F9_combined}
\end{align}
Also, we have
\begin{align*}
\beta_3\bigl((1-|\bm{\mathfrak N}_n(t)|^2)\bm{\mathfrak N}_n(t),\bm{\mathfrak N}_n(t)\bigr)_{\mathbb H}
&= \beta_3\bigl(\|\bm{\mathfrak N}_n(t)\|_{\mathbb H}^2
-\|\bm{\mathfrak N}_n(t)\|_{\mathbb L^4}^4\bigr).
\end{align*}
By Hölder's and Young's inequalities, we write
\begin{align}
\bigl|
(\nu\nabla\bm{\mathfrak N}_n,\bm{\mathfrak N}_n)_{\mathbb H}
\bigr|
&\leq
C\|\nabla\bm{\mathfrak N}_n\|_{\mathbb H}
\|\bm{\mathfrak N}_n\|_{\mathbb H}
\notag\\
&\leq
\frac{\beta_1}{4}
\|\nabla\bm{\mathfrak N}_n\|_{\mathbb H}^2
+C_{{\nu}_{\infty},\beta_1}\|\bm{\mathfrak N}_n\|_{\mathbb H}^2.
\label{eq:transport_L2_estimate}
\end{align}

Substituting \eqref{f-f9new}--\eqref{eq:transport_L2_estimate} into \eqref{eq:energy_identity},
we obtain
\begin{equation}\label{eq:galerkin_first_inequality}
\begin{aligned}
\frac12\frac{d}{dt}\|\bm{\mathfrak N}_n(t)\|_{\mathbb H}^2
+\frac{\beta_1}{2}\|\nabla\bm{\mathfrak N}_n(t)\|_{\mathbb H}^2
+\frac{3\beta_2}{4}\|\Delta\bm{\mathfrak N}_n(t)\|_{\mathbb H}^2
+\beta_3\|\bm{\mathfrak N}_n(t)\|_{\mathbb L^4}^4
&\leq C_{{\nu}_{\infty},\beta_1,\beta_2,\beta_5}\|\bm{\mathfrak N}_n(t)\|_{\mathbb H}^2.
\end{aligned}
\end{equation}

Integrating \eqref{eq:galerkin_first_inequality} over \([0,t]\) and applying Gronwall's inequality, one have
\begin{align}
\sup_{t\in[0,T]}\|\bm{\mathfrak N}_n(t)\|_{\mathbb H}^2 &\leq C,
\label{eq:galerkin_L2_bound}\\
\int_0^T \|\Delta\bm{\mathfrak N}_n(s)\|_{\mathbb H}^2\,ds &\leq C,
\label{eq:galerkin_H2_bound}\\
\int_0^T \|\bm{\mathfrak N}_n(s)\|_{\mathbb L^4}^4\,ds &\leq C,
\label{eq:galerkin_L4_bound}
\end{align}
where \(C=C\bigl(T,\|\bm{\mathfrak N}_n(0)\|_{\mathbb H},{\nu}_{\infty},\beta_1,\beta_2,\beta_3,\beta_5\bigr)>0\) is a constant independent of \(n\).

Next, we establish uniform estimates in \(C(0,T;\mathbb H^1)\) and \(L^2(0,T;\mathbb H^3)\) for the approximations. Taking the \(\mathbb H\)-inner product of \eqref{eq:galerkin_approximation} with \(-\Delta\bm{\mathfrak N}_n(t)\), we obtain
\begin{equation}\label{eq:galerkin_H1}
\begin{aligned}
&\frac12\frac{d}{dt}\|\nabla\bm{\mathfrak N}_n(t)\|_{\mathbb H}^2
+\beta_1\|\Delta\bm{\mathfrak N}_n(t)\|_{\mathbb H}^2
+\beta_2\|\nabla\Delta\bm{\mathfrak N}_n(t)\|_{\mathbb H}^2\\
&\quad=
\beta_3\bigl((1-|\bm{\mathfrak N}_n(t)|^2)\bm{\mathfrak N}_n(t),-\Delta\bm{\mathfrak N}_n(t)\bigr)_{\mathbb H}
+\beta_5\bigl(\Delta(|\bm{\mathfrak N}_n(t)|^2\bm{\mathfrak N}_n(t)),-\Delta\bm{\mathfrak N}_n(t)\bigr)_{\mathbb H}\\
&\qquad+
\bigl(\nu\nabla\bm{\mathfrak N}_n(t)+\bm{\mathfrak N}_n(t)\times(\nu\nabla\bm{\mathfrak N}_n(t)),-\Delta\bm{\mathfrak N}_n(t)\bigr)_{\mathbb H}
+\bigl(\bm{\mathrm F}(\bm{\mathfrak N}_n(t),W(t)),-\Delta\bm{\mathfrak N}_n(t)\bigr)_{\mathbb H}.
\end{aligned}
\end{equation}
Integration by parts gives
\begin{equation}\label{eq:H1_reaction_estimate}
\begin{aligned}
\beta_3\bigl((1-|\bm{\mathfrak N}_n|^2)\bm{\mathfrak N}_n,-\Delta\bm{\mathfrak N}_n\bigr)_{\mathbb H}
&=
\beta_3\|\nabla\bm{\mathfrak N}_n\|_{\mathbb H}^2
-\beta_3\int_{\ms D}|\bm{\mathfrak N}_n|^2|\nabla\bm{\mathfrak N}_n|^2\,dx
-2\beta_3\int_{\ms D}|\bm{\mathfrak N}_n\cdot\nabla\bm{\mathfrak N}_n|^2\,dx\\
&\le
\beta_3\|\nabla\bm{\mathfrak N}_n\|_{\mathbb H}^2.
\end{aligned}
\end{equation}
Using the identity
\begin{equation}\label{eq:nonlinear_diffusion_identity}
\begin{aligned}
\Delta(|\bm{\mathfrak N}_n|^2\bm{\mathfrak N}_n)
={}&|\bm{\mathfrak N}_n|^2\Delta\bm{\mathfrak N}_n
+2(\bm{\mathfrak N}_n\cdot\Delta\bm{\mathfrak N}_n)\bm{\mathfrak N}_n
+2|\nabla\bm{\mathfrak N}_n|^2\bm{\mathfrak N}_n
+4(\bm{\mathfrak N}_n\cdot\nabla\bm{\mathfrak N}_n)\nabla\bm{\mathfrak N}_n,
\end{aligned}
\end{equation}
 and applying Hölder's and Young's inequalities, we obtain
\begin{equation}\label{eq:H1_nonlinear_diffusion}
\begin{aligned}
\beta_5\bigl(\Delta(|\bm{\mathfrak N}_n|^2\bm{\mathfrak N}_n),-\Delta\bm{\mathfrak N}_n\bigr)_{\mathbb H}
={}&-\beta_5\||\bm{\mathfrak N}_n|\Delta\bm{\mathfrak N}_n\|_{\mathbb H}^2
-2\beta_5\|\bm{\mathfrak N}_n\cdot\Delta\bm{\mathfrak N}_n\|_{L^2}^2\\
&-2\beta_5\bigl(|\nabla\bm{\mathfrak N}_n|^2\bm{\mathfrak N}_n,\Delta\bm{\mathfrak N}_n\bigr)_{\mathbb H}
-4\beta_5\bigl((\bm{\mathfrak N}_n\cdot\nabla\bm{\mathfrak N}_n)\nabla\bm{\mathfrak N}_n,\Delta\bm{\mathfrak N}_n\bigr)_{\mathbb H}\\
\le{}&
-\frac{\beta_5}{2}\||\bm{\mathfrak N}_n|\Delta\bm{\mathfrak N}_n\|_{\mathbb H}^2
-\beta_5\|\bm{\mathfrak N}_n\cdot\Delta\bm{\mathfrak N}_n\|_{\mathbb H}^2
+C_{\beta_5}\|\nabla\bm{\mathfrak N}_n\|_{\mathbb L^4}^4.
\end{aligned}
\end{equation}
Since \(\ms D\subset\mathbb R\), the Gagliardo--Nirenberg inequality yields
\begin{align*}
\|\nabla\bm{\mathfrak N}_n\|_{\mathbb L^4}^4
&\le C\|\bm{\mathfrak N}_n\|_{\mathbb H}^{7/3}\|\bm{\mathfrak N}_n\|_{\mathbb H^3}^{5/3}
\le \frac{\beta_2}{8C_{\beta_5}}\|\bm{\mathfrak N}_n\|_{\mathbb H^3}^2
+C_{\beta_2,\beta_5}\|\bm{\mathfrak N}_n\|_{\mathbb H}^{14}.
\end{align*}
Consequently, we write
\begin{equation}\label{eq:H1_nonlinear_diffusion_bound}
\beta_5\bigl(\Delta(|\bm{\mathfrak N}_n|^2\bm{\mathfrak N}_n),-\Delta\bm{\mathfrak N}_n\bigr)_{\mathbb H}
\le
\frac{\beta_2}{8}\|\bm{\mathfrak N}_n\|_{\mathbb H^3}^2
+C_{\beta_2,\beta_5}\|\bm{\mathfrak N}_n\|_{\mathbb H}^{14}.
\end{equation}
By the standard elliptic regularity result together with Neumann boundary data \cite{xufan}, we have
\begin{align*}
\|\bm{\mathfrak N}_n\|_{\mathbb H^3}^2
&\eqsim \|\bm{\mathfrak N}_n\|_{\mathbb H}^2
+\|\nabla\bm{\mathfrak N}_n\|_{\mathbb H}^2
+\|\nabla\Delta\bm{\mathfrak N}_n\|_{\mathbb H}^2,
\end{align*}
and hence \eqref{eq:H1_nonlinear_diffusion_bound} implies that
\begin{align*}
\|\nabla\bm{\mathfrak N}_n\|_{\mathbb L^4}^4
&\le \frac{\beta_2}{8C_{\beta_5}}\|\nabla\Delta\bm{\mathfrak N}_n\|_{\mathbb H}^2
+C_{\beta_2,\beta_5}\|\nabla\bm{\mathfrak N}_n\|_{\mathbb H}^2
+C_{\beta_2,\beta_5}\bigl(1+\|\bm{\mathfrak N}_n\|_{\mathbb H}^{14}\bigr).
\end{align*}
Before we estimate the remaining terms, we recall some standard norm inequalities. These follow from the one-dimensional Gagliardo--Nirenberg inequality; see \cite{xufan}. We have
\begin{align}
\|\bm{\mathfrak N}_n\|_{\mathbb L^\infty}
&\le C\|\bm{\mathfrak N}_n\|_{\mathbb H}^{5/6}
\|\nabla\Delta\bm{\mathfrak N}_n\|_{\mathbb H}^{1/6}
+C\|\bm{\mathfrak N}_n\|_{\mathbb H},
\label{eq:GN_Linfty}\\
\|\nabla\bm{\mathfrak N}_n\|_{\mathbb H}
&\le C\|\bm{\mathfrak N}_n\|_{\mathbb H}^{2/3}
\|\nabla\Delta\bm{\mathfrak N}_n\|_{\mathbb H}^{1/3}
+C\|\bm{\mathfrak N}_n\|_{\mathbb H},
\label{eq:GN_grad}\\
\|\Delta\bm{\mathfrak N}_n\|_{\mathbb H}
&\le C\|\bm{\mathfrak N}_n\|_{\mathbb H}^{1/3}
\|\nabla\Delta\bm{\mathfrak N}_n\|_{\mathbb H}^{2/3}
+C\|\bm{\mathfrak N}_n\|_{\mathbb H}.
\label{eq:GN_Delta}
\end{align}
Using integration by parts and Young's inequality, we get
\begin{align}
\bigl|(\nu\nabla\bm{\mathfrak N}_n,-\Delta\bm{\mathfrak N}_n)_{\mathbb H}\bigr|
&\le \frac{\beta_2}{8}\|\nabla\Delta\bm{\mathfrak N}_n\|_{\mathbb H}^2
+C_{{\nu}_{\infty},\beta_2}\|\bm{\mathfrak N}_n\|_{\mathbb H}^2.
\label{eq:H1_transport_linear}
\end{align}
In the same way, using Hölder's inequality, the inequalities \eqref{eq:GN_Linfty}--\eqref{eq:GN_Delta}, and Young's inequality, we obtain
\begin{align}
\bigl|(\bm{\mathfrak N}_n\times(\nu\nabla\bm{\mathfrak N}_n),-\Delta\bm{\mathfrak N}_n)_{\mathbb H}\bigr|
&\le C_{{\nu}_{\infty}}\|\bm{\mathfrak N}_n\|_{\mathbb L^\infty}
\|\nabla\bm{\mathfrak N}_n\|_{\mathbb H}
\|\Delta\bm{\mathfrak N}_n\|_{\mathbb H}\notag\\
&\le C_{{\nu}_{\infty}}\bigl(\|\bm{\mathfrak N}_n\|_{\mathbb H}^{5/6}
\|\nabla\Delta\bm{\mathfrak N}_n\|_{\mathbb H}^{1/6}
+\|\bm{\mathfrak N}_n\|_{\mathbb H}\bigr)
\bigl(\|\bm{\mathfrak N}_n\|_{\mathbb H}^{2/3}
\|\nabla\Delta\bm{\mathfrak N}_n\|_{\mathbb H}^{1/3}
+\|\bm{\mathfrak N}_n\|_{\mathbb H}\bigr)\notag\\
&\qquad\times
\bigl(\|\bm{\mathfrak N}_n\|_{\mathbb H}^{1/3}
\|\nabla\Delta\bm{\mathfrak N}_n\|_{\mathbb H}^{2/3}
+\|\bm{\mathfrak N}_n\|_{\mathbb H}\bigr)\notag\\
&\le C_{{\nu}_{\infty}}\|\bm{\mathfrak N}_n\|_{\mathbb H}^{11/6}
\|\nabla\Delta\bm{\mathfrak N}_n\|_{\mathbb H}^{7/6}
+C\|\bm{\mathfrak N}_n\|_{\mathbb H}^{3}\notag\\
&\le \frac{\beta_2}{8}\|\nabla\Delta\bm{\mathfrak N}_n\|_{\mathbb H}^2
+C_{{\nu}_{\infty},\beta_2}\bigl(1+\|\bm{\mathfrak N}_n\|_{\mathbb H}^{22/5}\bigr).
\label{eq:H1_transport_cross}
\end{align}
In Lemma~\ref{lem:F_estimate}, choosing \(\delta=\tfrac{1}{64}\) and \(\varepsilon=\tfrac{1}{28}\), we infer
\begin{align}
\left|
\bigl(\bm{\mathrm F}(\bm{\mathfrak N},W),-\Delta\bm{\mathfrak N}\bigr)_{\mathbb H}
\right|
&\le \frac{\beta_2}{8}\|\nabla\Delta\bm{\mathfrak N}\|_{\mathbb H}^2
+\frac{\beta_1}{4}\|\Delta\bm{\mathfrak N}\|_{\mathbb H}^2
+C_{\beta_1,\beta_2,\beta_4}\|\bm{\mathfrak N}\|_{\mathbb H^1}^2
\notag\\
&\qquad
+C_{{\nu}_{\infty},\beta_1,\beta_2,\beta_4,\beta_5}\bigl(1+\|\bm{\mathfrak N}\|_{\mathbb H}^{10}\bigr).
\label{eq:F_estimate_chosen}
\end{align}

Substituting \eqref{eq:H1_reaction_estimate}, \eqref{eq:H1_nonlinear_diffusion_bound}, \eqref{eq:H1_transport_linear}, \eqref{eq:H1_transport_cross}, and \eqref{eq:F_estimate_chosen} into \eqref{eq:galerkin_H1}, we deduce
\begin{equation}\label{eq:galerkin_H1_inequality_pre}
\begin{aligned}
&\frac12\frac{d}{dt}\|\nabla\bm{\mathfrak N}_n(t)\|_{\mathbb H}^2
+\beta_2\|\nabla\Delta\bm{\mathfrak N}_n(t)\|_{\mathbb H}^2\\
&\quad\le\frac{\beta_2}{2}\|\nabla\Delta\bm{\mathfrak N}_n(t)\|_{\mathbb H}^2
+C_{{\nu}_{\infty},\beta_1,\beta_2,\beta_4,\beta_5}\bigl(1+\|\bm{\mathfrak N}_n(t)\|_{\mathbb H}^{14}\bigr)+C_{\beta_2,\beta_3,\beta_5}\|\nabla \bm{\mathfrak N}_n(t)\|_{\mathbb H}^2.
\end{aligned}
\end{equation}
Integrating over \([0,t]\) and applying \eqref{eq:galerkin_L2_bound} together with Gronwall's inequality, we obtain
\begin{equation}\label{eq:galerkin_H1_bound}
\sup_{t\in[0,T]}\|\bm{\mathfrak N}_n(t)\|_{\mathbb H^1}^2\le C
\end{equation}
and
\begin{equation}\label{eq:galerkin_H3_bound}
\int_0^T\|\nabla\Delta\bm{\mathfrak N}_n(s)\|_{\mathbb H}^2\,ds\le C,
\end{equation}
where \(C=C\bigl(T,\|\bm{\mathfrak N}_n(0)\|_{\mathbb H^1},{\nu}_{\infty},\beta_1,\beta_2,\beta_3,\beta_4,\beta_5\bigr)>0\) is independent of \(n\). 

\end{proof}

\begin{proposition}\label{prop:time_derivative}
There exists a constant $C>0$ such that for every $n\in\mathbb{N}$, the following inequality holds:
\begin{equation}\label{eq:galerkin_time_estimate}
\|\partial_t\bm{\mathfrak N}_n\|_{L^2(0,T;\mathbb{H}^{-1})}^2\le C,
\end{equation}
where $\mathbb{H}^{-1}:=(\mathbb{H}^1)'$. The constant $C>0$ depends on $T$, $\|\bm{\mathfrak N}_0\|_{\mathbb{H}^1}$, $\|\bm{g}\|_{W^{4,\infty}}$, $\beta_1,\dots,\beta_5$ and $\nu_{\infty}$, but is independent of $n$.
\end{proposition}
\begin{proof}
Taking the inner product of \eqref{eq:galerkin_approximation} with \(\ms P_n\bm\phi\) and using integration by parts, we obtain
\begin{align*}
(\partial_t\bm{\mathfrak N}_n,\bm\phi)_{\mathbb H}
={}&-\beta_1(\nabla\bm{\mathfrak N}_n,\nabla\ms P_n\bm\phi)_{\mathbb H}
+\beta_2(\nabla\Delta\bm{\mathfrak N}_n,\nabla\ms P_n\bm\phi)_{\mathbb H}\\
&+\beta_3((1-|\bm{\mathfrak N}_n|^2)\bm{\mathfrak N}_n,\ms P_n\bm\phi)_{\mathbb H}
+\beta_4(\bm{\mathfrak N}_n\times\nabla\bm{\mathfrak N}_n,\nabla\ms P_n\bm\phi)_{\mathbb H}\\
&-\beta_5(\nabla(|\bm{\mathfrak N}_n|^2\bm{\mathfrak N}_n),\nabla\ms P_n\bm\phi)_{\mathbb H}
+\nu(\nabla\bm{\mathfrak N}_n+\bm{\mathfrak N}_n\times\nabla\bm{\mathfrak N}_n,\ms P_n\bm\phi)_{\mathbb H}\\
&+(\bm{\mathrm F}(\bm{\mathfrak N}_n,W),\ms P_n\bm\phi)_{\mathbb H}.
\end{align*}
By Hölder's and Cauchy--Schwarz inequalities, we write
\begin{align*}
|(\partial_t\bm{\mathfrak N}_n,\bm\phi)_{\mathbb H}|
\lesssim{}&
\bigl(\|\bm{\mathfrak N}_n\|_{\mathbb H^1}
+\|\bm{\mathfrak N}_n\|_{\mathbb H^3}\bigr)\|\bm\phi\|_{\mathbb H^1}\\
&+\bigl(\|\bm{\mathfrak N}_n\|_{\mathbb H}
+\|\bm{\mathfrak N}_n\|_{\mathbb L^\infty}^2\|\bm{\mathfrak N}_n\|_{\mathbb H}\bigr)\|\bm\phi\|_{\mathbb H}\\
&+\bigl(\|\bm{\mathfrak N}_n\|_{\mathbb L^\infty}
+\|\bm{\mathfrak N}_n\|_{\mathbb L^\infty}^2\bigr)
\|\nabla\bm{\mathfrak N}_n\|_{\mathbb H}\|\bm\phi\|_{\mathbb H^1}\\
&+\bigl(1+\|\bm{\mathfrak N}_n\|_{\mathbb L^\infty}\bigr)
\|\nabla\bm{\mathfrak N}_n\|_{\mathbb H}\|\bm\phi\|_{\mathbb H}
+\|\bm{\mathrm F}(\bm{\mathfrak N}_n,W)\|_{\mathbb H}\|\bm\phi\|_{\mathbb H}.
\end{align*}
For the last term we use the pointwise bounds on \(\bm{\mathrm F}_1,\dots,\bm{\mathrm F}_{13}\)
from the estimates of the correction terms. Together with the embedding
\(\mathbb H^1\subset \mathbb L^\infty\), they give
\begin{equation*}
\|\bm{\mathrm F}(\bm{\mathfrak N}_n,W)\|_{\mathbb H}
\lesssim\|\bm{\mathfrak N}_n\|_{\mathbb H^3}
+\|\bm{\mathfrak N}_n\|_{\mathbb H^1}
+\|\bm{\mathfrak N}_n\|_{\mathbb H^1}^2
+\|\bm{\mathfrak N}_n\|_{\mathbb H^1}^3.
\end{equation*}
Using \(\|\bm\phi\|_{\mathbb H^1}\leq1\) and the estimation
\[
\sup_{t\in[0,T]}\|\bm{\mathfrak N}_n(t)\|_{\mathbb H^1}\lesssim1,
\]
from Lemma~\ref{lem:uniform-bounds}, we obtain
\begin{equation}
|(\partial_t\bm{\mathfrak N}_n(t),\bm\phi)_{\mathbb H}|
\lesssim 1+\|\bm{\mathfrak N}_n(t)\|_{\mathbb H^3}.
\end{equation}
Taking the supremum over the set \{\(\bm\phi\in\mathbb H^1\) with \(\|\bm\phi\|_{\mathbb H^1}\leq1\)\}, we deduce that
\[
\|\partial_t\bm{\mathfrak N}_n(t)\|_{\mathbb H^{-1}}
\lesssim 1+\|\bm{\mathfrak N}_n(t)\|_{\mathbb H^3}.
\]
Squaring and integrating over \((0,T)\), we obtain
\begin{equation*}
\begin{aligned}
\|\partial_t\bm{\mathfrak N}_n\|_{L^2(0,T;\mathbb H^{-1})}^2
&\lesssim T+\int_0^T\|\bm{\mathfrak N}_n(s)\|_{\mathbb H^3}^2\,ds\\
&\lesssim 1.
\end{aligned}
\end{equation*}
This completes the proof.
\end{proof}

The estimates \eqref{eq:galerkin_H1_bound}, \eqref{eq:galerkin_H3_bound}, and \eqref{eq:galerkin_time_estimate} imply that there exist a subsequence, still denoted by \(\bm{\mathfrak N}_n\), and a function \(\bm{\mathfrak N}\) such that
\begin{align}
\bm{\mathfrak N}_n
&\overset{*}{\rightharpoonup}
\bm{\mathfrak N}
\ \ \text{in }L^{\infty}(0,T;\mathbb H^1),
\label{eq:weakstar_H1}\\
\bm{\mathfrak N}_n
&\rightharpoonup
\bm{\mathfrak N}
\ \ \text{in }L^2(0,T;\mathbb H^3),
\label{eq:weak_H3}\\
\bm{\mathfrak N}_n
&{\rightharpoonup}
\bm{\mathfrak N} \ \ \text{in } L^4(0, T;\mathbb L^4),\\
\partial_t\bm{\mathfrak N}_n
&\rightharpoonup
\partial_t\bm{\mathfrak N}
\ \ \text{in }L^2(0,T;\mathbb H^{-1}).
\label{eq:weak_time}
\end{align}
By the Aubin--Lions--Simon lemma \cite{ChenJungelLiu2014, Simon1987}, a further subsequence satisfies
\begin{align}{\label{str}}
\bm{\mathfrak N}_n &\to \bm{\mathfrak N}
\quad\text{strongly in }L^2(0,T;\mathbb H^1).
\end{align}

\begin{proposition}\label{prop:limit_bounds}
The limit \(\bm{\mathfrak N}\) satisfies
\begin{equation}\label{eq:limit_bounds}
\sup_{t\in[0,T]}\|\bm{\mathfrak N}(t)\|_{\mathbb H^1}^2
+\int_0^T\|\bm{\mathfrak N}(s)\|_{\mathbb H^3}^2\,ds
\le C.
\end{equation}
\end{proposition}

\begin{proof}
By weak lower semicontinuity of the norm, we obtain
\[
\|\bm{\mathfrak N}(t)\|_{\mathbb H^1}^2
\le\liminf_{n\to\infty}
\|\bm{\mathfrak N}_n(t)\|_{\mathbb H^1}^2
\le C.
\]
Since \(t\in[0,T]\) is arbitrary, this gives
\[
\sup_{t\in[0,T]}\|\bm{\mathfrak N}(t)\|_{\mathbb H^1}^2\le C.
\]
Furthermore, by \eqref{eq:weak_H3},
\(\bm{\mathfrak N}_n\rightharpoonup\bm{\mathfrak N}\) weakly in
\(L^2(0,T;\mathbb H^3)\). Hence, by weak lower semicontinuity,
\[
\int_0^T\|\bm{\mathfrak N}(s)\|_{\mathbb H^3}^2\,ds
\le\liminf_{n\to\infty}
\int_0^T\|\bm{\mathfrak N}_n(s)\|_{\mathbb H^3}^2\,ds
\le C.
\]

\end{proof}

\begin{lemma}\label{lem:term_conv}
Let \(\bm\phi\in\mathbb H^1\) and \(t\in[0,T]\). Then the following
convergences hold:
\begin{align}
\lim_{n\to\infty}\int_0^t(\Delta\bm{\mathfrak N}_n(s),\bm\phi)_{\mathbb H}\,ds
&=\int_0^t(\Delta\bm{\mathfrak N}(s),\bm\phi)_{\mathbb H}\,ds,
\label{eq:lim1}\\
\lim_{n\to\infty}\int_0^t\langle\Delta^2\bm{\mathfrak N}_n(s),\bm\phi\rangle\,ds
&=\int_0^t\langle\Delta^2\bm{\mathfrak N}(s),\bm\phi\rangle\,ds,
\label{eq:lim2}\\
\lim_{n\to\infty}\int_0^t\bigl(\ms P_n[(1-|\bm{\mathfrak N}_n(s)|^2)\bm{\mathfrak N}_n(s)],\bm\phi\bigr)_{\mathbb H}\,ds
&=\int_0^t\bigl((1-|\bm{\mathfrak N}(s)|^2)\bm{\mathfrak N}(s),\bm\phi\bigr)_{\mathbb H}\,ds,
\label{eq:lim3}\\
\lim_{n\to\infty}\int_0^t\bigl(\ms P_n[\bm{\mathfrak N}_n(s)\times\Delta\bm{\mathfrak N}_n(s)],\bm\phi\bigr)_{\mathbb H}\,ds
&=\int_0^t\bigl(\bm{\mathfrak N}(s)\times\Delta\bm{\mathfrak N}(s),\bm\phi\bigr)_{\mathbb H}\,ds,
\label{eq:lim4}\\
\lim_{n\to\infty}\int_0^t\bigl(\ms P_n[\Delta(|\bm{\mathfrak N}_n(s)|^2\bm{\mathfrak N}_n(s))],\bm\phi\bigr)_{\mathbb H}\,ds
&=\int_0^t\bigl(\Delta(|\bm{\mathfrak N}(s)|^2\bm{\mathfrak N}(s)),\bm\phi\bigr)_{\mathbb H}\,ds,
\label{eq:lim5}\\
\lim_{n\to\infty}\int_0^t\bigl(\ms P_n[\nu\nabla\bm{\mathfrak N}_n(s)+\bm{\mathfrak N}_n(s)\times(\nu\nabla\bm{\mathfrak N}_n(s))],\bm\phi\bigr)_{\mathbb H}\,ds
&=\int_0^t\bigl(\nu\nabla\bm{\mathfrak N}(s)+\bm{\mathfrak N}(s)\times(\nu\nabla\bm{\mathfrak N}(s)),\bm\phi\bigr)_{\mathbb H}\,ds,
\label{eq:lim6}\\
\lim_{n\to\infty}\int_0^t\bigl(\ms P_n\bm F(\bm{\mathfrak N}_n(s),W(s)),\bm\phi\bigr)_{\mathbb H}\,ds
&=\int_0^t\bigl(\bm F(\bm{\mathfrak N}(s),W(s)),\bm\phi\bigr)_{\mathbb H}\,ds.
\label{eq:lim7}
\end{align}
\end{lemma}
\begin{proof}
The proofs of \eqref{eq:lim1}--\eqref{eq:lim5} are standard and can be found in \cite{xufan}. Although the convergence \eqref{eq:lim6} is not explicitly established in that paper, but the underlying arguments are similar. We show the convergence of some of the terms in \eqref{eq:lim7}.

The terms \(\bm{\mathrm F}_1,\dots,\bm{\mathrm F}_4\) are linear, so their convergence is standard. We therefore begin with \(\bm{\mathrm F}_5\).
We write
\begin{align*}
\bm{\mathrm F}_5(\bm{\mathfrak N}_n,W)-\bm{\mathrm F}_5(\bm{\mathfrak N},W)
={}&-\beta_4(\bm{\mathfrak N}_n-\bm{\mathfrak N})\times
\Bigl[e^{-W\mathcal G}\sin W\bigl(\bm{\mathfrak N}_n\times\Delta\bm g
+2\nabla\bm{\mathfrak N}_n\times\nabla\bm g\bigr)\Bigr]\\
&-\beta_4\bm{\mathfrak N}\times
\Bigl[e^{-W\mathcal G}\sin W\bigl((\bm{\mathfrak N}_n-\bm{\mathfrak N})\times\Delta\bm g
+2\nabla(\bm{\mathfrak N}_n-\bm{\mathfrak N})\times\nabla\bm g\bigr)\Bigr].
\end{align*}
Using \(|\sin W|\le1\), \(\bm g\in \mathbb W^{4,\infty}\), and the one-dimensional embedding
\(\|\bm{\mathfrak  u}\|_{\mathbb L^\infty}\le C\|\bm{\mathfrak  u}\|_{\mathbb H^1}\), Hölder's inequality gives
\begin{align*}
\bigl\|\bm{\mathrm F}_5(\bm{\mathfrak N}_n,W)-\bm{\mathrm F}_5(\bm{\mathfrak N},W)\bigr\|_{\mathbb H}
&\le C\beta_4\bigl(\|\bm{\mathfrak N}_n-\bm{\mathfrak N}\|_{\mathbb L^\infty}\|\bm{\mathfrak N}_n\|_{\mathbb H^1}
+\|\bm{\mathfrak N}\|_{\mathbb L^\infty}\|\bm{\mathfrak N}_n-\bm{\mathfrak N}\|_{\mathbb H^1}\bigr)\\
&\le C\beta_4\bigl(\|\bm{\mathfrak N}_n\|_{\mathbb H^1}+\|\bm{\mathfrak N}\|_{\mathbb H^1}\bigr)
\|\bm{\mathfrak N}_n-\bm{\mathfrak N}\|_{\mathbb H^1}.
\end{align*}
Since \((\bm{\mathfrak N}_n)\) is bounded in \(C(0,T;\mathbb H^1)\), the Cauchy--Schwarz inequality in time yields
\begin{align*}
\left|
\int_0^t\bigl(\bm{\mathrm F}_5(\bm{\mathfrak N}_n,W)-\bm{\mathrm F}_5(\bm{\mathfrak N},W),\bm\phi\bigr)_{\mathbb H}\,ds
\right|
&\le C\sqrt T\,\|\bm\phi\|_{\mathbb H}\,
\|\bm{\mathfrak N}_n-\bm{\mathfrak N}\|_{L^2(0,T;\mathbb H^1)}\to0
\end{align*}
by the strong convergence \eqref{str}. 
For \(\bm{\mathrm F}_7\), using \(\nabla(|\bm{\mathfrak N}|^2)=2\bm{\mathfrak N}\cdot\nabla\bm{\mathfrak N}\), we have
\begin{align*}
\bm{\mathrm F}_7(\bm{\mathfrak N}_n,W)-\bm{\mathrm F}_7(\bm{\mathfrak N},W)
={}&4\beta_5\bigl((\bm{\mathfrak N}_n-\bm{\mathfrak N})\cdot\nabla\bm{\mathfrak N}_n\bigr)
e^{-W\mathcal G}\sin W(\bm{\mathfrak N}_n\times\nabla\bm g)\\
&+4\beta_5\bigl(\bm{\mathfrak N}\cdot\nabla(\bm{\mathfrak N}_n-\bm{\mathfrak N})\bigr)
e^{-W\mathcal G}\sin W(\bm{\mathfrak N}_n\times\nabla\bm g)\\
&+4\beta_5(\bm{\mathfrak N}\cdot\nabla\bm{\mathfrak N})
e^{-W\mathcal G}\sin W\bigl((\bm{\mathfrak N}_n-\bm{\mathfrak N})\times\nabla\bm g\bigr).
\end{align*}
Hence, we deduce
\begin{align*}
&\left|
\int_0^t\bigl(\bm{\mathrm F}_7(\bm{\mathfrak N}_n,W)-\bm{\mathrm F}_7(\bm{\mathfrak N},W),\bm\phi\bigr)_{\mathbb H}\,ds
\right|\\
&\quad\le C\beta_5\|\bm\phi\|_{\mathbb H}\int_0^t
\Bigl(\|\bm{\mathfrak N}_n-\bm{\mathfrak N}\|_{\mathbb L^\infty}\|\nabla\bm{\mathfrak N}_n\|_{\mathbb H}\|\bm{\mathfrak N}_n\|_{\mathbb L^\infty}\\
&\qquad\qquad
+\|\bm{\mathfrak N}\|_{\mathbb L^\infty}\|\nabla(\bm{\mathfrak N}_n-\bm{\mathfrak N})\|_{\mathbb H}\|\bm{\mathfrak N}_n\|_{\mathbb L^\infty}
+\|\bm{\mathfrak N}\|_{\mathbb L^\infty}\|\nabla\bm{\mathfrak N}\|_{\mathbb H}\|\bm{\mathfrak N}_n-\bm{\mathfrak N}\|_{\mathbb L^\infty}\Bigr)\,ds\\
&\quad\le C\|\bm\phi\|_{\mathbb H}\int_0^t\|\bm{\mathfrak N}_n-\bm{\mathfrak N}\|_{\mathbb H^1}\,ds\to0.
\end{align*}
For \(\bm{\mathrm F}_9\), using
\(|\bm{\mathfrak N}_n|^2-|\bm{\mathfrak N}|^2=(\bm{\mathfrak N}_n-\bm{\mathfrak N})\cdot(\bm{\mathfrak N}_n+\bm{\mathfrak N})\), we write
\begin{align*}
&\bm{\mathrm F}_9(\bm{\mathfrak N}_n,W)-\bm{\mathrm F}_9(\bm{\mathfrak N},W)\\
&=\beta_5\bigl((\bm{\mathfrak N}_n-\bm{\mathfrak N})\cdot(\bm{\mathfrak N}_n+\bm{\mathfrak N})\bigr)e^{-W\mathcal G}
\Bigl[\sin W\bigl(\bm{\mathfrak N}_n\times\Delta\bm g+2\nabla\bm{\mathfrak N}_n\times\nabla\bm g\bigr)
+(1-\cos W)\bm{\mathfrak C}_1(\bm{\mathfrak N}_n)\Bigr]\\
&\quad+\beta_5|\bm{\mathfrak N}|^2e^{-W\mathcal G}
\Bigl[\sin W\bigl((\bm{\mathfrak N}_n-\bm{\mathfrak N})\times\Delta\bm g
+2\nabla(\bm{\mathfrak N}_n-\bm{\mathfrak N})\times\nabla\bm g\bigr)
+(1-\cos W)\bm{\mathfrak C}_1(\bm{\mathfrak N}_n-\bm{\mathfrak N})\Bigr].
\end{align*}
Consequently, we have
\begin{align*}
&\left|
\int_0^t\bigl(\bm{\mathrm F}_9(\bm{\mathfrak N}_n,W)-\bm{\mathrm F}_9(\bm{\mathfrak N},W),\bm\phi\bigr)_{\mathbb H}\,ds
\right|\\
&\quad\le C\beta_5\|\bm\phi\|_{\mathbb H}\int_0^t
\Bigl(\|\bm{\mathfrak N}_n-\bm{\mathfrak N}\|_{\mathbb L^\infty}
\|\bm{\mathfrak N}_n+\bm{\mathfrak N}\|_{\mathbb L^\infty}\|\bm{\mathfrak N}_n\|_{\mathbb H^1}
+\|\bm{\mathfrak N}\|_{\mathbb L^\infty}^2\|\bm{\mathfrak N}_n-\bm{\mathfrak N}\|_{\mathbb H^1}\Bigr)\,ds\\
&\quad\le C\|\bm\phi\|_{\mathbb H}\int_0^t\|\bm{\mathfrak N}_n-\bm{\mathfrak N}\|_{\mathbb H^1}\,ds\to0.
\end{align*}
\allowdisplaybreaks
Recall that
\(\bm{\mathrm F}_{12}(\bm{\mathfrak  N},W)=\nu\,\bm{\mathfrak  N}\times\bigl[e^{-W\mathcal G}\sin W\,(\bm{\mathfrak  N}\times\nabla\bm g)\bigr]\). Then
\begin{align*}
\bm{\mathrm F}_{12}(\bm{\mathfrak N}_n,W)-\bm{\mathrm F}_{12}(\bm{\mathfrak N},W)
={}&\nu\,(\bm{\mathfrak N}_n-\bm{\mathfrak N})\times\bigl[e^{-W\mathcal G}\sin W\,(\bm{\mathfrak N}_n\times\nabla\bm g)\bigr]\\
&+\nu\,\bm{\mathfrak N}\times\bigl[e^{-W\mathcal G}\sin W\,((\bm{\mathfrak N}_n-\bm{\mathfrak N})\times\nabla\bm g)\bigr].
\end{align*}
Hence, using \(\|\bm {\mathfrak N}\|_{\mathbb L^\infty}\le C\|\bm {\mathfrak N}\|_{\mathbb H^1}\) together with
\eqref{eq:limit_bounds},
\begin{equation*}
\|\bm{\mathrm F}_{12}(\bm{\mathfrak N}_n,W)-\bm{\mathrm F}_{12}(\bm{\mathfrak N},W)\|_{\mathbb H}
\le\nu\|\nabla\bm g\|_{\mathbb L^\infty}
\bigl(\|\bm{\mathfrak N}_n\|_{\mathbb L^\infty}+\|\bm{\mathfrak N}\|_{\mathbb L^\infty}\bigr)\|\bm{\mathfrak N}_n-\bm{\mathfrak N}\|_{\mathbb H}
\le C\|\bm{\mathfrak N}_n-\bm{\mathfrak N}\|_{\mathbb H}.
\end{equation*}
Therefore, for \(\bm\phi\in\mathbb H\) and \(t\in[0,T]\), by \eqref{str},
\begin{equation*}
\Bigl|\int_0^t\bigl(\bm{\mathrm F}_{12}(\bm{\mathfrak N}_n,W)-\bm{\mathrm F}_{12}(\bm{\mathfrak N},W),\bm\phi\bigr)_{\mathbb H}\,ds\Bigr|
\le CT\|\bm\phi\|_{\mathbb H}\sup_{s\in[0,T]}\|\bm{\mathfrak N}_n(s)-\bm{\mathfrak N}(s)\|_{\mathbb H^1}\to0.
\end{equation*}
The terms \(\bm{\mathrm F}_6,\bm{\mathrm F}_8,\bm{\mathrm F}_{13}\) are treated analogously, and this concludes the proof of \eqref{eq:lim7}.
\end{proof}
Thus it is simple to see that the limit $\bm{\mathfrak N}$ satisfies \eqref{meq} in the sense of Definition~\ref{def:weak_solution}.

\subsection*{Uniqueness}
\begin{proof}
Let \(\bm{\mathfrak N}_1\) and \(\bm{\mathfrak N}_2\) be two weak solutions of \eqref{meq} with the same initial condition \(\bm{\mathfrak N}_0\), and set
\[
\bm h=\bm{\mathfrak N}_1-\bm{\mathfrak N}_2.
\]
Taking the inner product of the difference equation with \(\bm h\), we get
\begin{align}
&\frac12\frac{d}{dt}\|\bm h\|_{\mathbb H}^2
+\beta_1\|\nabla\bm h\|_{\mathbb H}^2
+\beta_2\|\Delta\bm h\|_{\mathbb H}^2\\
&=\beta_3\bigl((1-|\bm{\mathfrak N}_1|^2)\bm{\mathfrak N}_1-(1-|\bm{\mathfrak N}_2|^2)\bm{\mathfrak N}_2,\bm h\bigr)_{\mathbb H}+\beta_4\bigl(\bm{\mathfrak N}_1\times\nabla\bm{\mathfrak N}_1-\bm{\mathfrak N}_2\times\nabla\bm{\mathfrak N}_2,\bm h\bigr)_{\mathbb H}\notag\\
&\quad-\beta_5\bigl(\nabla(|\bm{\mathfrak N}_1|^2\bm{\mathfrak N}_1)-\nabla(|\bm{\mathfrak N}_2|^2\bm{\mathfrak N}_2),\nabla\bm h\bigr)_{\mathbb H}+\bigl(\nu\nabla\bm h+\bm{\mathfrak N}_1\times(\nu\nabla\bm{\mathfrak N}_1)-\bm{\mathfrak N}_2\times(\nu\nabla\bm{\mathfrak N}_2),\bm h\bigr)_{\mathbb H}\notag\\
&\qquad+\bigl(\bm{\mathrm F}(\bm{\mathfrak N}_1,W)-\bm{\mathrm F}(\bm{\mathfrak N}_2,W),\bm h\bigr)_{\mathbb H}.
\label{eq:uniq_energy}
\end{align}
We estimate the terms on the right-hand side separately. Throughout the proof, \(C>0\) denotes a generic constant.
First, using
\begin{align*}
\bigl|(1-|\bm{\mathfrak N}_1|^2)\bm{\mathfrak N}_1
-(1-|\bm{\mathfrak N}_2|^2)\bm{\mathfrak N}_2\bigr|
&\le C(1+|\bm{\mathfrak N}_1|^2+|\bm{\mathfrak N}_2|^2)|\bm h|,
\end{align*}
together with the Sobolev embedding, we obtain
\begin{align}
\beta_3\left|\bigl((1-|\bm{\mathfrak N}_1|^2)\bm{\mathfrak N}_1
-(1-|\bm{\mathfrak N}_2|^2)\bm{\mathfrak N}_2,\bm h\bigr)_{\mathbb H}\right|
&\le C_{\beta_3}\bigl(1+\|\bm{\mathfrak N}_1\|_{\mathbb H^1}^2
+\|\bm{\mathfrak N}_2\|_{\mathbb H^1}^2\bigr)\|\bm h\|_{\mathbb H}^2.
\label{eq:uniq_F3}
\end{align}
Next, we write
\begin{align*}
\bm{\mathfrak N}_1\times\nabla\bm{\mathfrak N}_1
-\bm{\mathfrak N}_2\times\nabla\bm{\mathfrak N}_2
&=\bm h\times\nabla\bm{\mathfrak N}_1
+\bm{\mathfrak N}_2\times\nabla\bm h.
\end{align*}
Since \((\bm h\times\nabla\bm{\mathfrak N}_1,\bm h)_{\mathbb H}=0\), we have
\begin{align*}
\bigl(\bm{\mathfrak N}_1\times\nabla\bm{\mathfrak N}_1
-\bm{\mathfrak N}_2\times\nabla\bm{\mathfrak N}_2,\bm h\bigr)_{\mathbb H}
&=(\bm{\mathfrak N}_2\times\nabla\bm h,\bm h)_{\mathbb H}.
\end{align*}
By Hölder's and Young's inequalities, we get
\begin{align}
\beta_4\left|\bigl(\bm{\mathfrak N}_1\times\nabla\bm{\mathfrak N}_1
-\bm{\mathfrak N}_2\times\nabla\bm{\mathfrak N}_2,\bm h\bigr)_{\mathbb H}\right|
&\le C\|\bm{\mathfrak N}_2\|_{\mathbb L^\infty}\|\nabla\bm h\|_{\mathbb H}\|\bm h\|_{\mathbb H}\notag\\
&\le\varepsilon\|\nabla\bm h\|_{\mathbb H}^2
+C_{\varepsilon,\beta_4}\|\bm{\mathfrak{N}}_2\|_{\mathbb H^1}^2\|\bm h\|_{\mathbb H}^2.
\label{eq:uniq_F4}
\end{align}
For the \(\beta_5\)-term, applying the pointwise bound together with Young's inequality gives, for every \(\delta>0\),
\begin{align}
\left|
\beta_5\bigl(\nabla(|\bm{\mathfrak N}_1|^2\bm{\mathfrak N}_1)
-\nabla(|\bm{\mathfrak N}_2|^2\bm{\mathfrak N}_2),\nabla\bm h\bigr)_{\mathbb H}
\right|
&\le
C_{\delta}\beta_5
\bigl(\|\bm{\mathfrak N}_1\|_{\mathbb L^\infty}^4
+\|\bm{\mathfrak N}_2\|_{\mathbb L^\infty}^4\bigr)
\|\bm h\|_{\mathbb H}^2
+\delta\|\Delta\bm h\|_{\mathbb H}^2.
\label{eq:uniq_beta5_m}
\end{align}
For the terms involving \(\nu\), we observe that
\begin{align*}
\bm{\mathfrak N}_1\times(\nu\nabla\bm{\mathfrak N}_1)
-\bm{\mathfrak N}_2\times(\nu\nabla\bm{\mathfrak N}_2)
&=\bm h\times(\nu\nabla\bm{\mathfrak N}_1)
+\bm{\mathfrak N}_2\times(\nu\nabla\bm h).
\end{align*}
Since \((\bm h\times(\nu\nabla\bm{\mathfrak N}_1),\bm h)_{\mathbb H}=0\), we obtain
\begin{align}
\left|\bigl(\nu\nabla\bm h+\bm{\mathfrak N}_1\times(\nu\nabla\bm{\mathfrak N}_1)
-\bm{\mathfrak N}_2\times(\nu\nabla\bm{\mathfrak N}_2),\bm h\bigr)_{\mathbb H}\right|
&\le\varepsilon\|\nabla\bm h\|_{\mathbb H}^2
+C_{{\nu}_{\infty},\varepsilon}(1+\|\bm{\mathfrak{N}}_2\|_{\mathbb H^1}^2)\|\bm h\|_{\mathbb H}^2.
\label{eq:uniq_nu}
\end{align}
By Lemma~\ref{lem:F2-pairing}, we obtain
\begin{align}{\label{eq:uniq_F}}
\int_0^t
\bigl(\bm{\mathrm F}(\bm{\mathfrak N}_1,W)-\bm{\mathrm F}(\bm{\mathfrak N}_2,W),
\bm h\bigr)_{\mathbb H}\,ds
&\leq
\varepsilon\int_0^t
\|\nabla\bm h\|_{\mathbb H}^2\,ds
+C_\varepsilon\int_0^t
\|\bm h\|_{\mathbb H}^2\,ds.
\end{align}
Combining \eqref{eq:uniq_F3}--\eqref{eq:uniq_nu} with \eqref{eq:uniq_energy}, and choosing \(\varepsilon>0\) and \(\delta>0\) sufficiently small, we obtain
\begin{align}
\frac{d}{dt}\|\bm h\|_{\mathbb H}^2
+\frac{\beta_1}{2}\|\nabla\bm h\|_{\mathbb H}^2
+\frac{\beta_2}{2}\|\Delta\bm h\|_{\mathbb H}^2
&\leq C\|\bm h\|_{\mathbb H}^2,
\label{eq:uniq_gronwall}
\end{align}
where \(C>0\) depends on \(\beta_1,\dots,\beta_5\) and \(\nu\). 
Since the two solutions have the same initial condition,
\begin{align*}
\bm h(0)=\bm{\mathfrak N}_1(0)-\bm{\mathfrak N}_2(0)=0.
\end{align*}
Therefore, applying Gronwall's inequality to \eqref{eq:uniq_gronwall} yields
\begin{align*}
\|\bm h(t)\|_{\mathbb H}^2=0
\qquad\text{for all }t\in[0,T].
\end{align*}
Hence \(\bm h\equiv0\) on \([0,T]\).
\end{proof}
\end{proof}

\begin{remark}[Existence and uniqueness for \(\bm{\mathfrak N}^n\)]\label{rem:existence-mn}
Problem \eqref{meq} for the driving process \(W^n\) has a solution \(\bm{\mathfrak N}^n\) in the sense of Definition~\ref{def:weak_solution}. The proof of Theorem~\ref{thm:existence_uniqueness} carries over to \(W^n\), since it only uses continuity of \(W\). The term \(\mathbf{F}(\bm{\mathfrak N}^n,W^n)\) now depends on \(W^n\), so the resulting constants \(C_n\) may depend on \(n\). Because \(\{W^n\}_{n\in\mathbb{N}}\) is uniformly bounded, one constant \(C\) can be chosen such that \(\sup_{n\in\mathbb{N}} C_n \leq C\).
\end{remark}

\section{Robustness}{\label{robustness}}
In this section, we establish the continuous dependence of the process
\(\bm{\mathfrak{u}}\) on \(W\). We begin by proving the continuous dependence of
the transformed variable \(\bm{\mathfrak{N}}\) on \(W\). We then state some
technical results that are used frequently throughout this section. 

\begin{theorem}\label{thm:robustness-for-m}
Let $\{W^n\}_{n\in\mathbb{N}}$ be a sequence of continuous paths with $W^n(0)=W(0)=0$ such that
\begin{equation}\label{eq:Wn-to-W}
    W^n \longrightarrow W
    \quad \text{in } C([0,T];\mathbb{R}).
\end{equation}
For each $n\in\mathbb{N}$, let $\bm{\mathfrak N}^n$ and $\bm{\mathfrak N}$ be the solution to \eqref{meq} (corresponding to $W^n$ and $W$ respectively), with $\bm{\mathfrak N}^n(0)=\bm{\mathfrak N}(0)$. Then,
\[
    \bm{\mathfrak N}^n \longrightarrow \bm{\mathfrak N}
    \quad \text{in }
    C([0,T];\mathbb H^1)\cap L^2(0,T;\mathbb H^3).
\]
\end{theorem}
\begin{proposition}\label{eprop}
For \(\bm v\in\mathbb H\), there exists a constant \(C>0\), such that for every \(n\in\mathbb N\),
\begin{equation*}
\left\|\mathcal E(W^n)\bm v-\mathcal E(W)\bm v\right\|_{\mathbb H}
\leq C\left|W^n-W\right|\|\bm v\|_{\mathbb H}.
\end{equation*}
\end{proposition}
We refer the reader to Proposition~6.2 in \cite{soham} for the proof.

\medskip
Throughout, \(\bm{\mathfrak N}^n\) and \(\bm{\mathfrak N}\) denote the solutions of the transformed equation corresponding to \(W^n\) and \(W\), respectively, with the same initial data. By the uniform estimates established in the previous section, we have
\begin{equation}\label{eq:unifH1H3}
\sup_{n}\Bigl(\|\bm{\mathfrak N}^n\|_{C(0,T;\mathbb H^1)}^2
+\|\bm{\mathfrak N}^n\|_{L^2(0,T;\mathbb H^3)}^2\Bigr)
+\|\bm{\mathfrak N}\|_{C(0,T;\mathbb H^1)}^2
+\|\bm{\mathfrak N}\|_{L^2(0,T;\mathbb H^3)}^2
\le C.
\end{equation}

By Proposition~\ref{eprop}, for all \(\bm v\in\mathbb R^3\) and a.e.\ \(x\in\ms D\),
\begin{equation}\label{eq:Rlip}
\begin{aligned}
\bigl|\bigl(e^{-W^n\mathcal G}\sin W^n-e^{-W\mathcal G}\sin W\bigr)\bm v\bigr|
&\le C|W^n-W|\,|\bm v|,\\
\bigl|\bigl(e^{-W^n\mathcal G}(1-\cos W^n)-e^{-W\mathcal G}(1-\cos W)\bigr)\bm v\bigr|
&\le C|W^n-W|\,|\bm v|.
\end{aligned}
\end{equation}

\begin{lemma}\label{lem:W-difference-corrections}
There exists a constant \(C>0\), such that the following estimate holds:
\begin{equation}\label{eq:Wdiff-combined}
\begin{aligned}
&\bigl\|
\bm{\mathrm{F}}(\bm{\mathfrak N},W^n)
-\bm{\mathrm{F}}(\bm{\mathfrak N},W)
\bigr\|_{\mathbb H}\\
&\qquad\le
C|W^n-W|
\Bigl[
\|\bm{\mathfrak N}\|_{\mathbb H^3}
+\|\bm{\mathfrak N}\|_{\mathbb H^1}
+\|\bm{\mathfrak N}\|_{\mathbb H^1}^2
+\|\bm{\mathfrak N}\|_{\mathbb H^1}^3
\Bigr].
\end{aligned}
\end{equation}
\end{lemma}
\begin{lemma}\label{lem:F2-pairing}
Let \(\varepsilon>0\) and \(\bm h^n:=\bm{\mathfrak N}^n-\bm{\mathfrak N}\). Then there
exists \(C_\varepsilon>0\), such that for every
\(t\in[0,T]\),
\begin{equation}\label{eq:F2-pairing}
\int_0^t\bigl(\bm{\mathrm F}(\bm{\mathfrak N}^n,W^n)-\bm{\mathrm F}(\bm{\mathfrak N},W^n),
\bm h^n-\Delta\bm h^n\bigr)_{\mathbb H}\,ds
\le\varepsilon\int_0^t\|\nabla\Delta\bm h^n\|_{\mathbb H}^2\,ds
+C_\varepsilon\int_0^t\|\bm h^n\|_{\mathbb H^1}^2\,ds.
\end{equation}
\end{lemma}

\begin{proof}[Sketch of the proof]
We use \(|e^{-W^n\mathcal G}\bm v|=|\bm v|\), \(|\sin W^n|\le1\),
\(|1-\cos W^n|\le2\), \(\|\bm{\mathfrak  u}\|_{\mathbb L^\infty}\le C\|\bm{\mathfrak  u}\|_{\mathbb H^1}\), and the
uniform \(\mathbb H^1\)-bounds on \(\bm{\mathfrak N}^n\) and \(\bm{\mathfrak N}\).
Since \(W^n\) is the same in both terms, each difference
\(\bm{\mathrm F}_i(\bm{\mathfrak N}^n,W^n)-\bm{\mathrm F}_i(\bm{\mathfrak N},W^n)\) is
estimated separately. This gives
\begin{align*}
\|\bm{\mathrm F}_i(\bm{\mathfrak N}^n,W^n)-\bm{\mathrm F}_i(\bm{\mathfrak N},W^n)\|_{\mathbb H}
&\le C\|\bm h^n\|_{\mathbb H^1},\qquad i\neq3,4,\\
\|\bm{\mathrm F}_i(\bm{\mathfrak N}^n,W^n)-\bm{\mathrm F}_i(\bm{\mathfrak N},W^n)\|_{\mathbb H}
&\le C\bigl(\|\bm h^n\|_{\mathbb H^1}+\|\Delta\bm h^n\|_{\mathbb H}+\|\nabla\Delta\bm h^n\|_{\mathbb H}\bigr),\qquad i=3,4.
\end{align*}
Hence, by the Cauchy--Schwarz inequality,
\begin{align*}
&\bigl|\bigl(\bm{\mathrm F}(\bm{\mathfrak N}^n,W^n)-\bm{\mathrm F}(\bm{\mathfrak N},W^n),
\bm h^n-\Delta\bm h^n\bigr)_{\mathbb H}\bigr|\\
&\qquad\le C\bigl(\|\bm h^n\|_{\mathbb H^1}^2+\|\Delta\bm h^n\|_{\mathbb H}^2
+\|\bm h^n\|_{\mathbb H^1}\|\nabla\Delta\bm h^n\|_{\mathbb H}
+\|\Delta\bm h^n\|_{\mathbb H}\|\nabla\Delta\bm h^n\|_{\mathbb H}\bigr).
\end{align*}
Integrating by parts gives
\[
\|\Delta \bm h^n\|_{\mathbb{H}}^2
=-(\nabla \bm h^n,\nabla\Delta \bm h^n)_{\mathbb{H}}
\le \|\bm h^n\|_{\mathbb{H}^1}\|\nabla\Delta \bm h^n\|_{\mathbb{H}},
\]
and therefore
\[
\|\Delta \bm h^n\|_{\mathbb{H}}\|\nabla\Delta \bm h^n\|_{\mathbb{H}}
\le \|\bm h^n\|_{\mathbb{H}^1}^{1/2}
\|\nabla\Delta \bm h^n\|_{\mathbb{H}}^{3/2}.
\]
Young's inequality with exponents \(4/3\) and \(4\) bounds the right-hand side by
\[
\varepsilon\|\nabla\Delta \bm h^n\|_{\mathbb{H}}^2
+C_\varepsilon\|\bm h^n\|_{\mathbb{H}^1}^2.
\]
Integrating over \((0,t)\) gives \eqref{eq:F2-pairing}.
\end{proof}

\begin{proof}[Proof of Lemma \ref{lem:W-difference-corrections}]
For the proof, we first consider the differences between the terms
\(\bm{\mathrm F}_i(\bm{\mathfrak N},W^n)\) and
\(\bm{\mathrm F}_i(\bm{\mathfrak N},W)\), for \(i=1,\ldots,13\).
For \(\bm{\mathrm F}_1\) and \(\bm{\mathrm F}_2\), we have
\begin{align*}
&\bm{\mathrm F}_1(\bm{\mathfrak N},W^n)
-\bm{\mathrm F}_1(\bm{\mathfrak N},W)\\
&\quad=\beta_1
\bigl(e^{-W^n\mathcal G}\sin W^n
-e^{-W\mathcal G}\sin W\bigr)
\bigl(\bm{\mathfrak N}\times\Delta\bm g
+2\nabla\bm{\mathfrak N}\times\nabla\bm g\bigr),\\
&\bm{\mathrm F}_2(\bm{\mathfrak N},W^n)
-\bm{\mathrm F}_2(\bm{\mathfrak N},W)\\
&\quad=\beta_1
\bigl(e^{-W^n\mathcal G}(1-\cos W^n)
-e^{-W\mathcal G}(1-\cos W)\bigr)
\bm{\mathfrak C}_1(\bm{\mathfrak N}),
\end{align*}
where
\[
|\bm{\mathfrak C}_1(\bm{\mathfrak N})|
\le C\bigl(|\bm{\mathfrak N}|+|\nabla\bm{\mathfrak N}|\bigr).
\]
Thus, by the Cauchy--Schwarz and Hölder inequalities, together with
Proposition~\ref{eprop} and the assumption
\(\bm g\in\mathbb W^{4,\infty}\), we obtain
\begin{align*}
&\|\bm{\mathrm F}_1(\bm{\mathfrak N},W^n)
-\bm{\mathrm F}_1(\bm{\mathfrak N},W)\|_{\mathbb H}+
\|\bm{\mathrm F}_2(\bm{\mathfrak N},W^n)
-\bm{\mathrm F}_2(\bm{\mathfrak N},W)\|_{\mathbb H}
\le C|W^n-W|\|\bm{\mathfrak N}\|_{\mathbb H^1}.
\end{align*}
Similarly, for \(\bm{\mathrm F}_3\), we have
\begin{align*}
&\bm{\mathrm F}_3(\bm{\mathfrak N},W^n)
-\bm{\mathrm F}_3(\bm{\mathfrak N},W)\\
&=-\beta_2
\bigl(e^{-W^n\mathcal G}\sin W^n
-e^{-W\mathcal G}\sin W\bigr)
\bigl[
4(\nabla\Delta\bm{\mathfrak N}\times\nabla\bm g)
+6(\Delta\bm{\mathfrak N}\times\Delta\bm g)\\
&\qquad\qquad\qquad\qquad
+4(\nabla\bm{\mathfrak N}\times\nabla\Delta\bm g)
+\bm{\mathfrak N}\times\Delta^2\bm g
\bigr].
\end{align*}
Therefore, by Proposition~\ref{eprop} and the assumption
\(\bm g\in \mathbb W^{4,\infty}\), we obtain
\begin{align*}
\|\bm{\mathrm F}_3(\bm{\mathfrak N},W^n)
-\bm{\mathrm F}_3(\bm{\mathfrak N},W)\|_{\mathbb H}
\le C|W^n-W|\|\bm{\mathfrak N}\|_{\mathbb H^3}.
\end{align*}

For \(\bm{\mathrm F}_4\), we write
\begin{equation*}
\begin{aligned}
\bm{\mathrm F}_4(\bm{\mathfrak N},W^n)
-\bm{\mathrm F}_4(\bm{\mathfrak N},W)=-\beta_2
\bigl(e^{-W^n\mathcal G}(1-\cos W^n)
-e^{-W\mathcal G}(1-\cos W)\bigr)
\bigl[\Delta\bm{\mathfrak C}_1(\bm{\mathfrak N})
+\bm{\mathfrak C}_2(\bm{\mathfrak N})\bigr].
\end{aligned}
\end{equation*}
Moreover, we have
\begin{equation*}
|\Delta\bm{\mathfrak C}_1(\bm{\mathfrak N})|
\le C\bigl(
|\nabla\Delta\bm{\mathfrak N}|
+|\Delta\bm{\mathfrak N}|
+|\nabla\bm{\mathfrak N}|
+|\bm{\mathfrak N}|
\bigr),
\end{equation*}
and
\begin{equation*}
|\bm{\mathfrak C}_2(\bm{\mathfrak N})|
\le C\bigl(
|\nabla\Delta\bm{\mathfrak N}|
+|\Delta\bm{\mathfrak N}|
\bigr).
\end{equation*}
Therefore, by Proposition~\ref{eprop}, we obtain
\begin{equation*}
\begin{aligned}
\|\bm{\mathrm F}_4(\bm{\mathfrak N},W^n)
-\bm{\mathrm F}_4(\bm{\mathfrak N},W)\|_{\mathbb H}&\le C|W^n-W|\bigl(
\|\nabla\Delta\bm{\mathfrak N}\|_{\mathbb H}
+\|\Delta\bm{\mathfrak N}\|_{\mathbb H}
+\|\nabla\bm{\mathfrak N}\|_{\mathbb H}
+\|\bm{\mathfrak N}\|_{\mathbb H}
\bigr)\\
&\le C|W^n-W|\|\bm{\mathfrak N}\|_{\mathbb H^3}.
\end{aligned}
\end{equation*}
For \(\bm{\mathrm F}_5\) and \(\bm{\mathrm F}_6\), we have
\begin{align*}
&\bm{\mathrm F}_5(\bm{\mathfrak N},W^n)
-\bm{\mathrm F}_5(\bm{\mathfrak N},W)\\
&\quad=-\beta_4\bm{\mathfrak N}\times
\Big[
\big(e^{-W^n\mathcal G}\sin W^n
-e^{-W\mathcal G}\sin W\big)
\big(\bm{\mathfrak N}\times\Delta\bm g
+2\nabla\bm{\mathfrak N}\times\nabla\bm g\big)
\Big],\\
&\bm{\mathrm F}_6(\bm{\mathfrak N},W^n)
-\bm{\mathrm F}_6(\bm{\mathfrak N},W)\\
&\quad=-\beta_4\bm{\mathfrak N}\times
\Big[
\big(e^{-W^n\mathcal G}(1-\cos W^n)
-e^{-W\mathcal G}(1-\cos W)\big)
\bm{\mathfrak C}_1(\bm{\mathfrak N})
\Big].
\end{align*}
Proceeding analogously, we obtain
\begin{align*}
\|\bm{\mathrm F}_5(\bm{\mathfrak N},W^n)
-\bm{\mathrm F}_5(\bm{\mathfrak N},W)\|_{\mathbb H}
&\le C|W^n-W|\|\bm{\mathfrak N}\|_{\mathbb H^1}^2,\\
\|\bm{\mathrm F}_6(\bm{\mathfrak N},W^n)
-\bm{\mathrm F}_6(\bm{\mathfrak N},W)\|_{\mathbb H}
&\le C|W^n-W|\|\bm{\mathfrak N}\|_{\mathbb H^1}^2.
\end{align*}

For \(\bm{\mathrm F}_7\) and \(\bm{\mathrm F}_8\), an additional term arises in the estimates, namely
\begin{align*}
\nabla(|\bm{\mathfrak N}|^2)
&=2\bm{\mathfrak N}\cdot\nabla\bm{\mathfrak N}.
\end{align*}
For \(\bm{\mathrm F}_7\), we have
\begin{align*}
\bm{\mathrm F}_7(\bm{\mathfrak N},W^n)-\bm{\mathrm F}_7(\bm{\mathfrak N},W)
&=2\beta_5\nabla(|\bm{\mathfrak N}|^2)\bigl(e^{-W^n\mathcal G}\sin W^n-e^{-W\mathcal G}\sin W\bigr)(\bm{\mathfrak N}\times\nabla\bm g),
\end{align*}
which implies
\begin{align*}
\|\bm{\mathrm F}_7(\bm{\mathfrak N},W^n)-\bm{\mathrm F}_7(\bm{\mathfrak N},W)\|_{\mathbb H}
&\le C|W^n-W|\|\bm{\mathfrak N}\|_{\mathbb H^1}^3.
\end{align*}
Similarly, we infer
\begin{align*}
\|\bm{\mathrm F}_8(\bm{\mathfrak N},W^n)-\bm{\mathrm F}_8(\bm{\mathfrak N},W)\|_{\mathbb H}
&\le C|W^n-W|\|\bm{\mathfrak N}\|_{\mathbb H^1}^3.
\end{align*}
For \(\bm{\mathrm F}_9\), we have
\begin{align*}
\bm{\mathrm F}_9(\bm{\mathfrak N},W^n)-\bm{\mathrm F}_9(\bm{\mathfrak N},W)
={}&\beta_5|\bm{\mathfrak N}|^2\Bigl[\bigl(e^{-W^n\mathcal G}\sin W^n-e^{-W\mathcal G}\sin W\bigr)
\bigl(\bm{\mathfrak N}\times\Delta\bm g+2\nabla\bm{\mathfrak N}\times\nabla\bm g\bigr)\\
&\qquad+\bigl(e^{-W^n\mathcal G}(1-\cos W^n)-e^{-W\mathcal G}(1-\cos W)\bigr)\bm{\mathfrak C}_1(\bm{\mathfrak N})\Bigr].
\end{align*}
Since \(|\bm{\mathfrak C}_1(\bm{\mathfrak N})|\le C(|\bm{\mathfrak N}|+|\nabla\bm{\mathfrak N}|)\), we obtain
\begin{align*}
\|\bm{\mathrm F}_9(\bm{\mathfrak N},W^n)-\bm{\mathrm F}_9(\bm{\mathfrak N},W)\|_{\mathbb H}
&\le C|W^n-W|\|\bm{\mathfrak N}\|_{\mathbb L^\infty}^2\|\bm{\mathfrak N}\|_{\mathbb H^1}
\le C|W^n-W|\|\bm{\mathfrak N}\|_{\mathbb H^1}^3.
\end{align*}
For \(\bm{\mathrm F}_{10}\) and \(\bm{\mathrm F}_{11}\), we similarly have
\begin{align*}
\|\bm{\mathrm F}_{10}(\bm{\mathfrak N},W^n)-\bm{\mathrm F}_{10}(\bm{\mathfrak N},W)\|_{\mathbb H}
&\le C|W^n-W|\|\bm{\mathfrak N}\|_{\mathbb H},\\
\|\bm{\mathrm F}_{11}(\bm{\mathfrak N},W^n)-\bm{\mathrm F}_{11}(\bm{\mathfrak N},W)\|_{\mathbb H}
&\le C|W^n-W|\|\bm{\mathfrak N}\|_{\mathbb H}.
\end{align*}
For \(\bm{\mathrm F}_{12}\) and \(\bm{\mathrm F}_{13}\), we write
\begin{align*}
\bm{\mathrm F}_{12}(\bm{\mathfrak N},W^n)-\bm{\mathrm F}_{12}(\bm{\mathfrak N},W)
&=\nu\bm{\mathfrak N}\times\Bigl[\bigl(e^{-W^n\mathcal G}\sin W^n-e^{-W\mathcal G}\sin W\bigr)(\bm{\mathfrak N}\times\nabla\bm g)\Bigr],\\
\bm{\mathrm F}_{13}(\bm{\mathfrak N},W^n)-\bm{\mathrm F}_{13}(\bm{\mathfrak N},W)
&=\nu\bm{\mathfrak N}\times\Bigl[\bigl(e^{-W^n\mathcal G}(1-\cos W^n)-e^{-W\mathcal G}(1-\cos W)\bigr)\\
&\qquad\qquad\times\bigl((\bm{\mathfrak N}\times\bm g)\times\nabla\bm g+(\bm{\mathfrak N}\times\nabla\bm g)\times\bm g\bigr)\Bigr].
\end{align*}
By Proposition~\ref{eprop}, using Hölder's inequality and \(\|\bm{\mathfrak N}\|_{\mathbb L^\infty}\le C\|\bm{\mathfrak N}\|_{\mathbb H^1}\), we obtain
\begin{align*}
\|\bm{\mathrm F}_{12}(\bm{\mathfrak N},W^n)-\bm{\mathrm F}_{12}(\bm{\mathfrak N},W)\|_{\mathbb H}
&\le C|W^n-W|\|\bm{\mathfrak N}\|_{\mathbb L^\infty}\|\bm{\mathfrak N}\|_{\mathbb H}
\le C|W^n-W|\|\bm{\mathfrak N}\|_{\mathbb H^1}^2,\\
\|\bm{\mathrm F}_{13}(\bm{\mathfrak N},W^n)-\bm{\mathrm F}_{13}(\bm{\mathfrak N},W)\|_{\mathbb H}
&\le C|W^n-W|\|\bm{\mathfrak N}\|_{\mathbb L^\infty}\|\bm{\mathfrak N}\|_{\mathbb H}
\le C|W^n-W|\|\bm{\mathfrak N}\|_{\mathbb H^1}^2.
\end{align*}
Since \(\bm{\mathrm F}=\sum_{i=1}^{13}\bm{\mathrm F}_i\), the triangle inequality gives
\begin{align*}
\|\bm{\mathrm F}(\bm{\mathfrak N},W^n)-\bm{\mathrm F}(\bm{\mathfrak N},W)\|_{\mathbb H}
&\le\sum_{i=1}^{13}\|\bm{\mathrm F}_i(\bm{\mathfrak N},W^n)-\bm{\mathrm F}_i(\bm{\mathfrak N},W)\|_{\mathbb H}.
\end{align*}
Using the estimates obtained for \(\bm{\mathrm F}_1,\dots,\bm{\mathrm F}_{13}\), we deduce that
\begin{align*}
\|\bm{\mathrm F}(\bm{\mathfrak N},W^n)-\bm{\mathrm F}(\bm{\mathfrak N},W)\|_{\mathbb H}
&\le C|W^n-W|\bigl(\|\bm{\mathfrak N}\|_{\mathbb H^3}+\|\bm{\mathfrak N}\|_{\mathbb H^1}
+\|\bm{\mathfrak N}\|_{\mathbb H^1}^2+\|\bm{\mathfrak N}\|_{\mathbb H^1}^3\bigr),
\end{align*}
which concludes the proof.
\end{proof}

\begin{lemma}\label{lem:FW-Delta}
For every $\varepsilon>0$ there exists $C_\varepsilon>0$, such that for every \(t\in[0,T]\),
\begin{align*}
&\left|\int_0^t
\big(
\bm{\mathrm F}(\bm{\mathfrak N},W^n)
-\bm{\mathrm F}(\bm{\mathfrak N},W),
-\Delta(\bm{\mathfrak N}^n-\bm{\mathfrak N})
\big)_{\mathbb H}\,ds\right|\\
&\quad\le
\varepsilon\int_0^t
\|\nabla\Delta(\bm{\mathfrak N}^n-\bm{\mathfrak N})\|_{\mathbb H}^2\,ds
+\frac{\varepsilon}{4}\int_0^t
\|\bm{\mathfrak N}^n-\bm{\mathfrak N}\|_{\mathbb H^1}^2\,ds\\
&\qquad
+C_\varepsilon\|W^n-W\|_{C([0,T])}^2
\int_0^T
\Big(
\|\bm{\mathfrak N}\|_{\mathbb H^3}^2
+\|\bm{\mathfrak N}\|_{\mathbb H^1}^2
+\|\bm{\mathfrak N}\|_{\mathbb H^1}^4
+\|\bm{\mathfrak N}\|_{\mathbb H^1}^6
\Big)\,ds.
\end{align*}
\end{lemma}

\begin{proof}
By Lemma~\ref{lem:W-difference-corrections}, we have
\begin{equation*}
\|\bm{\mathrm F}(\bm{\mathfrak N},W^n)-\bm{\mathrm F}(\bm{\mathfrak N},W)\|_{\mathbb H}
\le C|W^n-W|\big(\|\bm{\mathfrak N}\|_{\mathbb H^3}+\|\bm{\mathfrak N}\|_{\mathbb H^1}
+\|\bm{\mathfrak N}\|_{\mathbb H^1}^2+\|\bm{\mathfrak N}\|_{\mathbb H^1}^3\big).
\end{equation*}
Hence, by the Cauchy--Schwarz and Young inequalities, for every \(\eta>0\),
\begin{equation*}
\begin{aligned}
&\big|\big(\bm{\mathrm F}(\bm{\mathfrak N},W^n)-\bm{\mathrm F}(\bm{\mathfrak N},W),-\Delta(\bm{\mathfrak N}^n-\bm{\mathfrak N})\big)_{\mathbb H}\big|\\
&\quad\le\|\bm{\mathrm F}(\bm{\mathfrak N},W^n)-\bm{\mathrm F}(\bm{\mathfrak N},W)\|_{\mathbb H}\|\Delta(\bm{\mathfrak N}^n-\bm{\mathfrak N})\|_{\mathbb H}\\
&\quad\le\eta\|\Delta(\bm{\mathfrak N}^n-\bm{\mathfrak N})\|_{\mathbb H}^2
+C_\eta|W^n-W|^2\big(\|\bm{\mathfrak N}\|_{\mathbb H^3}^2+\|\bm{\mathfrak N}\|_{\mathbb H^1}^2
+\|\bm{\mathfrak N}\|_{\mathbb H^1}^4+\|\bm{\mathfrak N}\|_{\mathbb H^1}^6\big).
\end{aligned}
\end{equation*}
By Young's inequality,
\begin{equation*}
\eta\|\Delta(\bm{\mathfrak N}^n-\bm{\mathfrak N})\|_{\mathbb H}^2
\le\eta\|\nabla(\bm{\mathfrak N}^n-\bm{\mathfrak N})\|_{\mathbb H}\|\nabla\Delta(\bm{\mathfrak N}^n-\bm{\mathfrak N})\|_{\mathbb H}
\le\eta\|\nabla\Delta(\bm{\mathfrak N}^n-\bm{\mathfrak N})\|_{\mathbb H}^2+\frac{\eta}{4}\|\bm{\mathfrak N}^n-\bm{\mathfrak N}\|_{\mathbb H^1}^2.
\end{equation*}

Choosing \(\eta=\varepsilon\) and integrating over \((0,t)\), we conclude that
\begin{align*}
&\left|\int_0^t
\big(
\bm{\mathrm F}(\bm{\mathfrak N},W^n)
-\bm{\mathrm F}(\bm{\mathfrak N},W),
-\Delta(\bm{\mathfrak N}^n-\bm{\mathfrak N})
\big)_{\mathbb H}\,ds\right|\\
&\quad\le
\varepsilon\int_0^t
\|\nabla\Delta(\bm{\mathfrak N}^n-\bm{\mathfrak N})\|_{\mathbb H}^2\,ds
+\frac{\varepsilon}{4}\int_0^t
\|\bm{\mathfrak N}^n-\bm{\mathfrak N}\|_{\mathbb H^1}^2\,ds\\
&\qquad
+C_\varepsilon\|W^n-W\|_{C([0,T])}^2
\int_0^T
\Big(
\|\bm{\mathfrak N}\|_{\mathbb H^3}^2
+\|\bm{\mathfrak N}\|_{\mathbb H^1}^2
+\|\bm{\mathfrak N}\|_{\mathbb H^1}^4
+\|\bm{\mathfrak N}\|_{\mathbb H^1}^6
\Big)\,ds.
\end{align*}

\end{proof}

\begin{lemma}\label{lem:Fm-Delta}
For every $\varepsilon>0$ there exists $C_\varepsilon>0$, such that for every $t\in[0,T]$,
\begin{equation*}
\left|\int_0^t\big(\bm{\mathrm F}(\bm{\mathfrak N}^n,W^n)-\bm{\mathrm F}(\bm{\mathfrak N},W^n),-\Delta(\bm{\mathfrak N}^n-\bm{\mathfrak N})\big)_{\mathbb H}\,ds\right|
\le\varepsilon\int_0^t\|\nabla\Delta(\bm{\mathfrak N}^n-\bm{\mathfrak N})\|_{\mathbb H}^2\,ds
+C_\varepsilon\int_0^t\|\bm{\mathfrak N}^n-\bm{\mathfrak N}\|_{\mathbb H^1}^2\,ds .
\end{equation*}
\end{lemma}

\begin{proof}
For \(\bm{\mathrm F}_1\) and \(\bm{\mathrm F}_2\), using linearity and the Cauchy--Schwarz inequality together with \(|\bm{\mathfrak C}_1(\bm{\mathfrak  u})|\le C(|\bm{\mathfrak  u}|+|\nabla\bm{\mathfrak  u}|)\), we get
\begin{equation*}
\bigl|\bigl(\bm{\mathrm F}_i(\bm{\mathfrak N}^n,W^n)-\bm{\mathrm F}_i(\bm{\mathfrak N},W^n),-\Delta(\bm{\mathfrak N}^n-\bm{\mathfrak N})\bigr)_{\mathbb H}\bigr|
\le C\|\bm{\mathfrak N}^n-\bm{\mathfrak N}\|_{\mathbb H^1}\|\Delta(\bm{\mathfrak N}^n-\bm{\mathfrak N})\|_{\mathbb H},
\qquad i=1,2.
\end{equation*}
Using
\begin{align*}
\|\Delta(\bm{\mathfrak N}^n-\bm{\mathfrak N})\|_{\mathbb H}^2
&\le\|\nabla(\bm{\mathfrak N}^n-\bm{\mathfrak N})\|_{\mathbb H}\|\nabla\Delta(\bm{\mathfrak N}^n-\bm{\mathfrak N})\|_{\mathbb H},
\end{align*}
we have \(\|\Delta(\bm{\mathfrak N}^n-\bm{\mathfrak N})\|_{\mathbb H}
\le\|\bm{\mathfrak N}^n-\bm{\mathfrak N}\|_{\mathbb H^1}^{1/2}\|\nabla\Delta(\bm{\mathfrak N}^n-\bm{\mathfrak N})\|_{\mathbb H}^{1/2}\).
Hence, by Young's inequality with exponents \(4/3\) and \(4\), for every \(\varepsilon>0\),
\begin{align*}
\bigl|\bigl(\bm{\mathrm F}_i(\bm{\mathfrak N}^n,W^n)-\bm{\mathrm F}_i(\bm{\mathfrak N},W^n),-\Delta(\bm{\mathfrak N}^n-\bm{\mathfrak N})\bigr)_{\mathbb H}\bigr|
&\le C\|\bm{\mathfrak N}^n-\bm{\mathfrak N}\|_{\mathbb H^1}^{3/2}\|\nabla\Delta(\bm{\mathfrak N}^n-\bm{\mathfrak N})\|_{\mathbb H}^{1/2}\\
&\le\varepsilon\|\nabla\Delta(\bm{\mathfrak N}^n-\bm{\mathfrak N})\|_{\mathbb H}^2
+C_\varepsilon\|\bm{\mathfrak N}^n-\bm{\mathfrak N}\|_{\mathbb H^1}^2.
\end{align*}

For \(\bm{\mathrm F}_3\) and \(\bm{\mathrm F}_4\), the differences involve up to third derivatives, and
\begin{align*}
\bigl|\bigl(\bm{\mathrm F}_i(\bm{\mathfrak N}^n,W^n)-\bm{\mathrm F}_i(\bm{\mathfrak N},W^n),-\Delta(\bm{\mathfrak N}^n-\bm{\mathfrak N})\bigr)_{\mathbb H}\bigr|
&\le C\|\nabla\Delta(\bm{\mathfrak N}^n-\bm{\mathfrak N})\|_{\mathbb H}\|\Delta(\bm{\mathfrak N}^n-\bm{\mathfrak N})\|_{\mathbb H}\\
&\quad+C\|\Delta(\bm{\mathfrak N}^n-\bm{\mathfrak N})\|_{\mathbb H}^2
+C\|\bm{\mathfrak N}^n-\bm{\mathfrak N}\|_{\mathbb H^1}\|\Delta(\bm{\mathfrak N}^n-\bm{\mathfrak N})\|_{\mathbb H}.
\end{align*}
Using the same interpolation inequality and Young's inequality, we obtain
\begin{align*}
\bigl|\bigl(\bm{\mathrm F}_i(\bm{\mathfrak N}^n,W^n)-\bm{\mathrm F}_i(\bm{\mathfrak N},W^n),-\Delta(\bm{\mathfrak N}^n-\bm{\mathfrak N})\bigr)_{\mathbb H}\bigr|
\le\varepsilon\|\nabla\Delta(\bm{\mathfrak N}^n-\bm{\mathfrak N})\|_{\mathbb H}^2
+C_\varepsilon\|\bm{\mathfrak N}^n-\bm{\mathfrak N}\|_{\mathbb H^1}^2,
\qquad i=3,4.
\end{align*}

For \(i\in\{5,6,7,8,9\}\), the differences are quadratic or cubic and satisfy
\begin{align*}
\bigl|\bigl(\bm{\mathrm F}_i(\bm{\mathfrak N}^n,W^n)-\bm{\mathrm F}_i(\bm{\mathfrak N},W^n),-\Delta(\bm{\mathfrak N}^n-\bm{\mathfrak N})\bigr)_{\mathbb H}\bigr|
\le C\|\bm{\mathfrak N}^n-\bm{\mathfrak N}\|_{\mathbb H^1}\|\Delta(\bm{\mathfrak N}^n-\bm{\mathfrak N})\|_{\mathbb H}.
\end{align*}
Proceeding as above and using Young's inequality yields
\begin{align*}
\bigl|\bigl(\bm{\mathrm F}_i(\bm{\mathfrak N}^n,W^n)-\bm{\mathrm F}_i(\bm{\mathfrak N},W^n),-\Delta(\bm{\mathfrak N}^n-\bm{\mathfrak N})\bigr)_{\mathbb H}\bigr|
\le\varepsilon\|\nabla\Delta(\bm{\mathfrak N}^n-\bm{\mathfrak N})\|_{\mathbb H}^2
+C_\varepsilon\|\bm{\mathfrak N}^n-\bm{\mathfrak N}\|_{\mathbb H^1}^2.
\end{align*}

For \(i\in\{10,11,12,13\}\), the differences are bounded by \(C\|\bm{\mathfrak N}^n-\bm{\mathfrak N}\|_{\mathbb H}\), and the same argument gives
\begin{align*}
\bigl|\bigl(\bm{\mathrm F}_i(\bm{\mathfrak N}^n,W^n)-\bm{\mathrm F}_i(\bm{\mathfrak N},W^n),-\Delta(\bm{\mathfrak N}^n-\bm{\mathfrak N})\bigr)_{\mathbb H}\bigr|
\le\varepsilon\|\nabla\Delta(\bm{\mathfrak N}^n-\bm{\mathfrak N})\|_{\mathbb H}^2
+C_\varepsilon\|\bm{\mathfrak N}^n-\bm{\mathfrak N}\|_{\mathbb H^1}^2.
\end{align*}

Since \(\bm{\mathrm F}=\sum_{i=1}^{13}\bm{\mathrm F}_i\), summing over \(i\) and replacing \(\varepsilon\) by \(\varepsilon/13\), we obtain
\begin{align*}
\bigl|\bigl(\bm{\mathrm F}(\bm{\mathfrak N}^n,W^n)-\bm{\mathrm F}(\bm{\mathfrak N},W^n),-\Delta(\bm{\mathfrak N}^n-\bm{\mathfrak N})\bigr)_{\mathbb H}\bigr|
\le\varepsilon\|\nabla\Delta(\bm{\mathfrak N}^n-\bm{\mathfrak N})\|_{\mathbb H}^2
+C_\varepsilon\|\bm{\mathfrak N}^n-\bm{\mathfrak N}\|_{\mathbb H^1}^2.
\end{align*}
Integrating over \((0,t)\) yields the claim, with \(C_\varepsilon>0\).
\end{proof}

\begin{proof}[Proof of Theorem~\ref{thm:robustness-for-m}]
As in the uniqueness part, we subtract the two equations; then \(\bm{\mathfrak N}^n-\bm{\mathfrak N}\) satisfies the following. Throughout the proof, we use the fact that \(C\) denotes a constant.
\begin{equation}\label{eq:diff}
\begin{aligned}
\partial_t(\bm{\mathfrak N}^n-\bm{\mathfrak N})={}&\beta_1\Delta(\bm{\mathfrak N}^n-\bm{\mathfrak N})-\beta_2\Delta^2(\bm{\mathfrak N}^n-\bm{\mathfrak N})
+\beta_3\big[(1-|\bm{\mathfrak N}^n|^2)\bm{\mathfrak N}^n-(1-|\bm{\mathfrak N}|^2)\bm{\mathfrak N}\big]\\
&-\beta_4\big[\bm{\mathfrak N}^n\times\Delta\bm{\mathfrak N}^n-\bm{\mathfrak N}\times\Delta\bm{\mathfrak N}\big]
+\beta_5\Delta\big(|\bm{\mathfrak N}^n|^2\bm{\mathfrak N}^n-|\bm{\mathfrak N}|^2\bm{\mathfrak N}\big)\\
&+\nu\nabla(\bm{\mathfrak N}^n-\bm{\mathfrak N})
+\big[\bm{\mathfrak N}^n\times(\nu\nabla\bm{\mathfrak N}^n)-\bm{\mathfrak N}\times(\nu\nabla\bm{\mathfrak N})\big]\\
&+\bm{\mathrm F}(\bm{\mathfrak N}^n,W^n)-\bm{\mathrm F}(\bm{\mathfrak N},W).
\end{aligned}
\end{equation}
Taking the inner product of \eqref{eq:diff} with \(\bm{\mathfrak N}^n-\bm{\mathfrak N}\), we obtain
\begin{equation}\label{eq:L2id}
\begin{aligned}
&\frac12\frac{d}{dt}\|\bm{\mathfrak N}^n-\bm{\mathfrak N}\|_{\mathbb H}^2+\beta_2\|\Delta(\bm{\mathfrak N}^n-\bm{\mathfrak N})\|_{\mathbb H}^2+\beta_1\|\nabla(\bm{\mathfrak N}^n-\bm{\mathfrak N})\|_{\mathbb H}^2\notag\\
&=\beta_3\big((1-|\bm{\mathfrak N}^n|^2)\bm{\mathfrak N}^n-(1-|\bm{\mathfrak N}|^2)\bm{\mathfrak N},\bm{\mathfrak N}^n-\bm{\mathfrak N}\big)_{\mathbb H}-\beta_4\big(\bm{\mathfrak N}^n\times\Delta\bm{\mathfrak N}^n-\bm{\mathfrak N}\times\Delta\bm{\mathfrak N},\bm{\mathfrak N}^n-\bm{\mathfrak N}\big)_{\mathbb H}\\
&\quad-\beta_5\big(\nabla\big(|\bm{\mathfrak N}^n|^2\bm{\mathfrak N}^n-|\bm{\mathfrak N}|^2\bm{\mathfrak N}\big),\nabla(\bm{\mathfrak N}^n-\bm{\mathfrak N})\big)_{\mathbb H}+\nu\big(\nabla(\bm{\mathfrak N}^n-\bm{\mathfrak N}),\bm{\mathfrak N}^n-\bm{\mathfrak N}\big)_{\mathbb H}\\
&\quad+\big(\bm{\mathfrak N}^n\times(\nu\nabla\bm{\mathfrak N}^n)-\bm{\mathfrak N}\times(\nu\nabla\bm{\mathfrak N}),\bm{\mathfrak N}^n-\bm{\mathfrak N}\big)_{\mathbb H}+\big(\bm{\mathrm F}(\bm{\mathfrak N}^n,W^n)-\bm{\mathrm F}(\bm{\mathfrak N},W),\bm{\mathfrak N}^n-\bm{\mathfrak N}\big)_{\mathbb H}.
\end{aligned}
\end{equation}
For the \(\beta_3\)-term, we write
\begin{align*}
&\beta_3\big((1-|\bm{\mathfrak N}^n|^2)\bm{\mathfrak N}^n-(1-|\bm{\mathfrak N}|^2)\bm{\mathfrak N},\bm{\mathfrak N}^n-\bm{\mathfrak N}\big)_{\mathbb H}\\
&\quad=\beta_3\|\bm{\mathfrak N}^n-\bm{\mathfrak N}\|_{\mathbb H}^2
-\beta_3\int_{\ms D}|\bm{\mathfrak N}^n|^2|\bm{\mathfrak N}^n-\bm{\mathfrak N}|^2\,dx
-\beta_3\int_{\ms D}\big((\bm{\mathfrak N}^n+\bm{\mathfrak N})\cdot(\bm{\mathfrak N}^n-\bm{\mathfrak N})\big)\big(\bm{\mathfrak N}\cdot(\bm{\mathfrak N}^n-\bm{\mathfrak N})\big)\,dx.
\end{align*}
By Hölder's inequality and Young's inequality, we get
\begin{align*}
\beta_3\big((1-|\bm{\mathfrak N}^n|^2)\bm{\mathfrak N}^n-(1-|\bm{\mathfrak N}|^2)\bm{\mathfrak N},\bm{\mathfrak N}^n-\bm{\mathfrak N}\big)_{\mathbb H}
&\le\beta_3\|\bm{\mathfrak N}^n-\bm{\mathfrak N}\|_{\mathbb H}^2\\
&\quad+\bigl(\|\bm{\mathfrak N}^n\|_{\mathbb L^\infty}+\|\bm{\mathfrak N}\|_{\mathbb L^\infty}\bigr)\|\bm{\mathfrak N}\|_{\mathbb L^\infty}\|\bm{\mathfrak N}^n-\bm{\mathfrak N}\|_{\mathbb H}^2\\
&\le C(1+\|\bm{\mathfrak{N}}^n\|^2_{\mathbb H^1}+\|\bm{\mathfrak{N}}\|^2_{\mathbb H^1})\|\bm{\mathfrak N}^n-\bm{\mathfrak N}\|_{\mathbb H}^2
\end{align*}
Using the identity
\[
\bm{\mathfrak N}_n\times\Delta\bm{\mathfrak N}_n
-\bm{\mathfrak N}\times\Delta\bm{\mathfrak N}
=(\bm{\mathfrak N}_n-\bm{\mathfrak N})\times\Delta\bm{\mathfrak N}_n
+\bm{\mathfrak N}\times\Delta(\bm{\mathfrak N}_n-\bm{\mathfrak N})
\]
and the fact that \(\bigl((\bm{\mathfrak N}_n-\bm{\mathfrak N})\times\Delta\bm{\mathfrak N}_n,
\bm{\mathfrak N}_n-\bm{\mathfrak N}\bigr)_{\mathbb H}=0\), we get similarly
\begin{align*}
&\left|-\beta_4\bigl(
\bm{\mathfrak N}_n\times\Delta\bm{\mathfrak N}_n
-\bm{\mathfrak N}\times\Delta\bm{\mathfrak N},
\bm{\mathfrak N}_n-\bm{\mathfrak N}
\bigr)_{\mathbb H}\right|
=\beta_4\left|\bigl(
\bm{\mathfrak N}\times\Delta(\bm{\mathfrak N}_n-\bm{\mathfrak N}),
\bm{\mathfrak N}_n-\bm{\mathfrak N}
\bigr)_{\mathbb H}\right|\\
&\quad\le \beta_4\|\bm{\mathfrak N}\|_{\mathbb L^\infty}
\|\Delta(\bm{\mathfrak N}_n-\bm{\mathfrak N})\|_{\mathbb H}
\|\bm{\mathfrak N}_n-\bm{\mathfrak N}\|_{\mathbb H}\\
&\quad\le \varepsilon
\|\Delta(\bm{\mathfrak N}_n-\bm{\mathfrak N})\|_{\mathbb H}^2
+C_\varepsilon
\|\bm{\mathfrak N}\|_{\mathbb L^\infty}^2
\|\bm{\mathfrak N}_n-\bm{\mathfrak N}\|_{\mathbb H}^2.
\end{align*}
For the \(\beta_5\)-term, using integration by parts and Young's inequality, we obtain, for every \(\varepsilon>0\)
\begin{align*}
&\left|\beta_5\left(
\nabla\bigl(|\bm{\mathfrak N}_n|^2\bm{\mathfrak N}_n
-|\bm{\mathfrak N}|^2\bm{\mathfrak N}\bigr),
\nabla(\bm{\mathfrak N}_n-\bm{\mathfrak N})
\right)_{\mathbb H}\right|\\
&\quad=\left|\beta_5\left(
|\bm{\mathfrak N}_n|^2\bm{\mathfrak N}_n
-|\bm{\mathfrak N}|^2\bm{\mathfrak N},
\Delta(\bm{\mathfrak N}_n-\bm{\mathfrak N})
\right)_{\mathbb H}\right|\\
&\quad\le C\left(
\|\bm{\mathfrak N}_n\|_{\mathbb L^\infty}^2
+\|\bm{\mathfrak N}\|_{\mathbb L^\infty}^2
\right)
\|\bm{\mathfrak N}_n-\bm{\mathfrak N}\|_{\mathbb H}
\|\Delta(\bm{\mathfrak N}_n-\bm{\mathfrak N})\|_{\mathbb H}\\
&\quad\le \varepsilon
\|\Delta(\bm{\mathfrak N}_n-\bm{\mathfrak N})\|_{\mathbb H}^2
+C_\varepsilon\left(
\|\bm{\mathfrak N}_n\|_{\mathbb L^\infty}^4
+\|\bm{\mathfrak N}\|_{\mathbb L^\infty}^4
\right)
\|\bm{\mathfrak N}_n-\bm{\mathfrak N}\|_{\mathbb H}^2.
\end{align*}
For the linear \(\nu\)-term, by applying Young's inequality we get
\begin{align*}
&\left|\nu\bigl(
\nabla(\bm{\mathfrak N}_n-\bm{\mathfrak N}),
\bm{\mathfrak N}_n-\bm{\mathfrak N}
\bigr)_{\mathbb H}\right|\\
&\quad\le \frac{\beta_1}{8}
\|\nabla(\bm{\mathfrak N}_n-\bm{\mathfrak N})\|_{\mathbb H}^2
+C_{{\nu}_{\infty},\beta_1}
\|\bm{\mathfrak N}_n-\bm{\mathfrak N}\|_{\mathbb H}^2,
\end{align*}
and similarly for the nonlinear \(\nu\)-term, we get
\[
\begin{aligned}
&\big(\bm{\mathfrak N}^n\times(\nu\nabla\bm{\mathfrak N}^n)
-\bm{\mathfrak N}\times(\nu\nabla\bm{\mathfrak N}),
\bm{\mathfrak N}^n-\bm{\mathfrak N}\big)_{\mathbb H}\\
&=\nu\big((\bm{\mathfrak N}^n-\bm{\mathfrak N})\times\nabla\bm{\mathfrak N}^n
+\bm{\mathfrak N}\times\nabla(\bm{\mathfrak N}^n-\bm{\mathfrak N}),
\bm{\mathfrak N}^n-\bm{\mathfrak N}\big)_{\mathbb H}\\
&=\nu\big(\bm{\mathfrak N}\times\nabla(\bm{\mathfrak N}^n-\bm{\mathfrak N}),
\bm{\mathfrak N}^n-\bm{\mathfrak N}\big)_{\mathbb H}\\
&\leq |\nu|\|\bm{\mathfrak N}\|_{\mathbb L^\infty}
\|\nabla(\bm{\mathfrak N}^n-\bm{\mathfrak N})\|_{\mathbb H}
\|\bm{\mathfrak N}^n-\bm{\mathfrak N}\|_{\mathbb H}\\
&\leq \frac{\beta_1}{8}\|\nabla(\bm{\mathfrak N}^n-\bm{\mathfrak N})\|_{\mathbb H}^2
+C_{{\nu}_{\infty},\beta_1}\|\bm{\mathfrak N}\|_{\mathbb L^\infty}^2
\|\bm{\mathfrak N}^n-\bm{\mathfrak N}\|_{\mathbb H}^2.
\end{aligned}
\]
To estimate the \(\bm{\mathrm F}\) term, we first decompose
\begin{align}\label{decmp}
\bm{\mathrm F}(\bm{\mathfrak N}^n,W^n)-\bm{\mathrm F}(\bm{\mathfrak N},W)
&=\bigl[\bm{\mathrm F}(\bm{\mathfrak N}^n,W^n)-\bm{\mathrm F}(\bm{\mathfrak N},W^n)\bigr]+\bigl[\bm{\mathrm F}(\bm{\mathfrak N},W^n)-\bm{\mathrm F}(\bm{\mathfrak N},W)\bigr].
\end{align}
Accordingly, we write
\begin{align*}
\bm{\mathrm I}_1^n(t)
&:=\int_0^t\bigl(\bm{\mathrm F}(\bm{\mathfrak N}^n,W^n)-\bm{\mathrm F}(\bm{\mathfrak N},W^n),
\bm{\mathfrak N}^n-\bm{\mathfrak N}\bigr)_{\mathbb H}\,ds,\\
\bm{\mathrm I}_2^n(t)
&:=\int_0^t\bigl(\bm{\mathrm F}(\bm{\mathfrak N},W^n)-\bm{\mathrm F}(\bm{\mathfrak N},W),
\bm{\mathfrak N}^n-\bm{\mathfrak N}\bigr)_{\mathbb H}\,ds.
\end{align*}

\textbf{Estimate of \(\bm{\mathrm I}_1^n\).}
For any \(\varepsilon>0\), Lemma~\ref{lem:F2-pairing} yields
\begin{align*}
|\bm{\mathrm I}_1^n(t)|
&\le \varepsilon\int_0^t
\|\nabla(\bm{\mathfrak N}^n(s)-\bm{\mathfrak N}(s))\|_{\mathbb H}^2\,ds+C_\varepsilon\int_0^t
\|\bm{\mathfrak N}^n(s)-\bm{\mathfrak N}(s)\|_{\mathbb H}^2\,ds.
\end{align*}

\textbf{Estimate of \(\bm{\mathrm I}_2^n\).}
 By Lemma~\ref{lem:W-difference-corrections}, there exists a constant \(C>0\), such that
\begin{align*}
&\bigl\|\bm{\mathrm F}(\bm{\mathfrak N},W^n)-\bm{\mathrm F}(\bm{\mathfrak N},W)\bigr\|_{\mathbb H}\le C|W^n-W|
\Bigl[\|\bm{\mathfrak N}\|_{\mathbb H^3}
+\|\bm{\mathfrak N}\|_{\mathbb H^1}
+\|\bm{\mathfrak N}\|_{\mathbb H^1}^2
+\|\bm{\mathfrak N}\|_{\mathbb H^1}^3\Bigr].
\end{align*}
Using this estimate together with the Cauchy--Schwarz and Young inequalities, we obtain
\begin{align*}
|\bm{\mathrm I}_2^n(t)|
&\le \int_0^t
\bigl\|\bm{\mathrm F}(\bm{\mathfrak N},W^n)-\bm{\mathrm F}(\bm{\mathfrak N},W)\bigr\|_{\mathbb H}
\|\bm{\mathfrak N}^n(s)-\bm{\mathfrak N}(s)\|_{\mathbb H}\,ds\\
&\le \frac12\int_0^t
\|\bm{\mathfrak N}^n(s)-\bm{\mathfrak N}(s)\|_{\mathbb H}^2\,ds+\frac12\int_0^t
\bigl\|\bm{\mathrm F}(\bm{\mathfrak N},W^n)-\bm{\mathrm F}(\bm{\mathfrak N},W)\bigr\|_{\mathbb H}^2\,ds\\
&\le \frac12\int_0^t
\|\bm{\mathfrak N}^n(s)-\bm{\mathfrak N}(s)\|_{\mathbb H}^2\,ds+2C^2\int_0^t|W^n(s)-W(s)|^2
\Bigl[\|\bm{\mathfrak N}(s)\|_{\mathbb H^3}^2
+\|\bm{\mathfrak N}(s)\|_{\mathbb H^1}^2\\
&\hspace{7.5cm}
+\|\bm{\mathfrak N}(s)\|_{\mathbb H^1}^4
+\|\bm{\mathfrak N}(s)\|_{\mathbb H^1}^6\Bigr]\,ds.
\end{align*}

Finally, combining the estimates for \(\bm{\mathrm I}_1^n\) and \(\bm{\mathrm I}_2^n\), we arrive at
\begin{align}{\label{Fdiff_}}
&\left|\int_0^t
\bigl(\bm{\mathrm F}(\bm{\mathfrak N}^n,W^n)
-\bm{\mathrm F}(\bm{\mathfrak N},W),
\bm{\mathfrak N}^n-\bm{\mathfrak N}\bigr)_{\mathbb H}\,ds\right|\notag\\
&\le \varepsilon\int_0^t
\|\nabla(\bm{\mathfrak N}^n(s)-\bm{\mathfrak N}(s))\|_{\mathbb H}^2\,ds+C_\varepsilon\int_0^t
\|\bm{\mathfrak N}^n(s)-\bm{\mathfrak N}(s)\|_{\mathbb H}^2\,ds\notag\\
&\qquad+2C^2\sup_{s\in[0,t]}|W^n(s)-W(s)|^2\int_0^t
\Bigl[\|\bm{\mathfrak N}(s)\|_{\mathbb H^3}^2
+\|\bm{\mathfrak N}(s)\|_{\mathbb H^1}^2
+\|\bm{\mathfrak N}(s)\|_{\mathbb H^1}^4
+\|\bm{\mathfrak N}(s)\|_{\mathbb H^1}^6\Bigr]\,ds.
\end{align}
Integrating \eqref{decmp} over \([0,t]\), using \(\bm{\mathfrak N}^n(0)=\bm{\mathfrak N}(0)\),
and collecting the estimates above, we choose \(\varepsilon=\frac{\beta_2}{4}\) in the
\(\beta_4\)- and \(\beta_5\)-terms and \(\varepsilon=\frac{\beta_1}{4}\) in the \(\bm{\mathrm F}\)-term.
The terms involving \(\|\Delta(\bm{\mathfrak N}^n-\bm{\mathfrak N})\|_{\mathbb H}^2\) and
\(\|\nabla(\bm{\mathfrak N}^n-\bm{\mathfrak N})\|_{\mathbb H}^2\) on the right-hand side
can then be absorbed into the left-hand side, and we obtain
\begin{equation}\label{eq:L2est}
\begin{aligned}
&\frac12\|\bm{\mathfrak N}^n(t)-\bm{\mathfrak N}(t)\|_{\mathbb H}^2
+\frac{\beta_1}{2}\int_0^t\|\nabla(\bm{\mathfrak N}^n-\bm{\mathfrak N})\|_{\mathbb H}^2\,ds
+\frac{\beta_2}{2}\int_0^t\|\Delta(\bm{\mathfrak N}^n-\bm{\mathfrak N})\|_{\mathbb H}^2\,ds\\
&\quad\le C\int_0^t\psi_n(s)\,\|\bm{\mathfrak N}^n(s)-\bm{\mathfrak N}(s)\|_{\mathbb H}^2\,ds
+2C^2\,\Phi(T)\,\|W^n-W\|_{C([0,T])}^2,
\end{aligned}
\end{equation}
where
\begin{align*}
\psi_n(s)&:=1+\|\bm{\mathfrak N}^n(s)\|_{\mathbb H^1}^2+\|\bm{\mathfrak N}(s)\|_{\mathbb H^1}^2
+\|\bm{\mathfrak N}^n(s)\|_{\mathbb L^\infty}^4+\|\bm{\mathfrak N}(s)\|_{\mathbb L^\infty}^4
+\|\bm{\mathfrak N}(s)\|_{\mathbb H^2}^2,\\
\Phi(T)&:=\int_0^T\Bigl[\|\bm{\mathfrak N}(s)\|_{\mathbb H^3}^2+\|\bm{\mathfrak N}(s)\|_{\mathbb H^1}^2
+\|\bm{\mathfrak N}(s)\|_{\mathbb H^1}^4+\|\bm{\mathfrak N}(s)\|_{\mathbb H^1}^6\Bigr]ds.
\end{align*}

Taking the \(\mathbb H\)-inner product with \(-\Delta(\bm{\mathfrak N}^n-\bm{\mathfrak N})\) with \eqref{eq:diff}, we obtain
\begin{equation}\label{eq:H1id}
\begin{aligned}
&\frac12\frac{d}{dt}\|\nabla(\bm{\mathfrak N}^n-\bm{\mathfrak N})\|_{\mathbb H}^2
+\beta_1\|\Delta(\bm{\mathfrak N}^n-\bm{\mathfrak N})\|_{\mathbb H}^2+\beta_2\|\nabla\Delta(\bm{\mathfrak N}^n-\bm{\mathfrak N})\|_{\mathbb H}^2\\
&=-\beta_3\big((1-|\bm{\mathfrak N}^n|^2)\bm{\mathfrak N}^n-(1-|\bm{\mathfrak N}|^2)\bm{\mathfrak N},
\Delta(\bm{\mathfrak N}^n-\bm{\mathfrak N})\big)_{\mathbb H}+\beta_4\big(\bm{\mathfrak N}^n\times\Delta\bm{\mathfrak N}^n-\bm{\mathfrak N}\times\Delta\bm{\mathfrak N},
\Delta(\bm{\mathfrak N}^n-\bm{\mathfrak N})\big)_{\mathbb H}\\
&\quad+\beta_5\big(\nabla\big(|\bm{\mathfrak N}^n|^2\bm{\mathfrak N}^n-|\bm{\mathfrak N}|^2\bm{\mathfrak N}\big),\nabla\Delta(\bm{\mathfrak N}^n-\bm{\mathfrak N})\big)_{\mathbb H}-\nu\big(\nabla(\bm{\mathfrak N}^n-\bm{\mathfrak N}),
\Delta(\bm{\mathfrak N}^n-\bm{\mathfrak N})\big)_{\mathbb H}\\
&\quad-\big(\bm{\mathfrak N}^n\times(\nu\nabla\bm{\mathfrak N}^n)
-\bm{\mathfrak N}\times(\nu\nabla\bm{\mathfrak N}),
\Delta(\bm{\mathfrak N}^n-\bm{\mathfrak N})\big)_{\mathbb H}+\big(\bm{\mathrm F}(\bm{\mathfrak N}^n,W^n)
-\bm{\mathrm F}(\bm{\mathfrak N},W),
-\Delta(\bm{\mathfrak N}^n-\bm{\mathfrak N})\big)_{\mathbb H}.
\end{aligned}
\end{equation}
Proceeding as in the first part, we now estimate the terms on the right-hand side of \eqref{eq:H1id}. For the \(\beta_3\)-term, using Hölder's inequality together with the Sobolev embedding \(\mathbb H^1\hookrightarrow\mathbb L^\infty\), we obtain
\begin{align*}
&\bigl|\beta_3\bigl((1-|\bm{\mathfrak N}^n|^2)\bm{\mathfrak N}^n-(1-|\bm{\mathfrak N}|^2)\bm{\mathfrak N},
\Delta(\bm{\mathfrak N}^n-\bm{\mathfrak N})\bigr)_{\mathbb H}\bigr|\\
&\quad\le C\bigl(1+\|\bm{\mathfrak N}^n\|_{\mathbb H^1}^2+\|\bm{\mathfrak N}\|_{\mathbb H^1}^2\bigr)
\|\bm{\mathfrak N}^n-\bm{\mathfrak N}\|_{\mathbb H}
\|\Delta(\bm{\mathfrak N}^n-\bm{\mathfrak N})\|_{\mathbb H}.
\end{align*}
By Young's inequality, the following term can be estimated as follows
\begin{equation}
\begin{aligned}{\label{h3no}}
&\Bigl|-\beta_3\bigl((1-|\bm{\mathfrak N}^n|^2)\bm{\mathfrak N}^n-(1-|\bm{\mathfrak N}|^2)\bm{\mathfrak N},\Delta(\bm{\mathfrak N}^n-\bm{\mathfrak N})\bigr)_{\mathbb H}\\
&\qquad-\nu\bigl(\nabla(\bm{\mathfrak N}^n-\bm{\mathfrak N}),\Delta(\bm{\mathfrak N}^n-\bm{\mathfrak N})\bigr)_{\mathbb H}
-\bigl(\bm{\mathfrak N}^n\times(\nu\nabla\bm{\mathfrak N}^n)-\bm{\mathfrak N}\times(\nu\nabla\bm{\mathfrak N}),\Delta(\bm{\mathfrak N}^n-\bm{\mathfrak N})\bigr)_{\mathbb H}\Bigr|\\
&\quad\le\frac{\beta_2}{8}\|\nabla\Delta(\bm{\mathfrak N}^n-\bm{\mathfrak N})\|_{\mathbb H}^2
+C\bigl(1+\|\bm{\mathfrak N}^n\|_{\mathbb H^1}^4+\|\bm{\mathfrak N}\|_{\mathbb H^1}^4\bigr)
\|\bm{\mathfrak N}^n-\bm{\mathfrak N}\|_{\mathbb H^1}^2.
\end{aligned}
\end{equation}
For the \(\beta_4\)-term, we obtain
\begin{align*}
&\bigl|\beta_4\bigl(\bm{\mathfrak N}^n\times\Delta\bm{\mathfrak N}^n-\bm{\mathfrak N}\times\Delta\bm{\mathfrak N},
\Delta(\bm{\mathfrak N}^n-\bm{\mathfrak N})\bigr)_{\mathbb H}\bigr|\\
&\le\frac{\beta_1}{8}\|\Delta(\bm{\mathfrak N}^n-\bm{\mathfrak N})\|_{\mathbb H}^2
+C\bigl(1+\|\bm{\mathfrak N}^n\|_{\mathbb H^1}^4+\|\bm{\mathfrak N}\|_{\mathbb H^1}^4\bigr)
\|\bm{\mathfrak N}^n-\bm{\mathfrak N}\|_{\mathbb H^1}^2.
\end{align*}

For the \(\beta_5\)-term, we similarly obtain
\begin{align*}
&\bigl|\beta_5\bigl(\nabla(|\bm{\mathfrak N}^n|^2\bm{\mathfrak N}^n-|\bm{\mathfrak N}|^2\bm{\mathfrak N}),
\nabla\Delta(\bm{\mathfrak N}^n-\bm{\mathfrak N})\bigr)_{\mathbb H}\bigr|\\
&\quad\le C\beta_5\bigl(\|\bm{\mathfrak N}^n\|_{\mathbb H^1}^2+\|\bm{\mathfrak N}\|_{\mathbb H^1}^2\bigr)
\bigl(\|\bm{\mathfrak N}^n\|_{\mathbb H^2}^2+\|\bm{\mathfrak N}\|_{\mathbb H^2}^2\bigr)
\|\bm{\mathfrak N}^n-\bm{\mathfrak N}\|_{\mathbb H^1}^2\\
&\qquad+\frac{\beta_2}{8}\|\nabla\Delta(\bm{\mathfrak N}^n-\bm{\mathfrak N})\|_{\mathbb H}^2.
\end{align*}

Using the decomposition
\begin{align*}
\bm{\mathrm F}(\bm{\mathfrak N}^n,W^n)-\bm{\mathrm F}(\bm{\mathfrak N},W)
=\bigl[\bm{\mathrm F}(\bm{\mathfrak N}^n,W^n)-\bm{\mathrm F}(\bm{\mathfrak N},W^n)\bigr]
+\bigl[\bm{\mathrm F}(\bm{\mathfrak N},W^n)-\bm{\mathrm F}(\bm{\mathfrak N},W)\bigr],
\end{align*}
and applying Lemmas~\ref{lem:Fm-Delta} and~\ref{lem:FW-Delta} with $\varepsilon/2$
in place of $\varepsilon$, we obtain the following: for every $\varepsilon>0$ there
exists a constant $C_\varepsilon>0$, such that for every
$t\in[0,T]$,
\begin{align}
&\left|
\int_0^t
\bigl(\bm{\mathrm F}(\bm{\mathfrak N}^n,W^n)-\bm{\mathrm F}(\bm{\mathfrak N},W),
-\Delta(\bm{\mathfrak N}^n-\bm{\mathfrak N})\bigr)_{\mathbb H}\,ds
\right|
\notag\\
&\quad\le
\varepsilon\int_0^t\|\nabla\Delta(\bm{\mathfrak N}^n-\bm{\mathfrak N})\|_{\mathbb H}^2\,ds
+C_\varepsilon\int_0^t\|\bm{\mathfrak N}^n-\bm{\mathfrak N}\|_{\mathbb H^1}^2\,ds
\notag\\
&\qquad
+C_\varepsilon\|W^n-W\|_{C([0,T])}^2
\int_0^T\Bigl(
\|\bm{\mathfrak N}\|_{\mathbb H^3}^2
+\|\bm{\mathfrak N}\|_{\mathbb H^1}^2
+\|\bm{\mathfrak N}\|_{\mathbb H^1}^4
+\|\bm{\mathfrak N}\|_{\mathbb H^1}^6
\Bigr)\,ds.
\label{eq:F-difference-Delta-estimate}
\end{align}
From the estimates \eqref{h3no}--\eqref{eq:F-difference-Delta-estimate}, integrating \eqref{eq:H1id} over \([0,t]\), using \(\bm{\mathfrak N}^n(0)=\bm{\mathfrak N}(0)\), collecting the above estimates, and applying \eqref{eq:F-difference-Delta-estimate} with \(\varepsilon=\beta_2/4\), we obtain, for every \(t\in[0,T]\),
\begin{equation}\label{eq:H1est}
\begin{aligned}
&\frac12\|\nabla(\bm{\mathfrak N}^n-\bm{\mathfrak N})(t)\|_{\mathbb H}^2
+\frac{7\beta_1}{8}\int_0^t\|\Delta(\bm{\mathfrak N}^n-\bm{\mathfrak N})\|_{\mathbb H}^2\,ds
+\frac{\beta_2}{2}\int_0^t
\|\nabla\Delta(\bm{\mathfrak N}^n-\bm{\mathfrak N})\|_{\mathbb H}^2\,ds\\
&\quad\le \int_0^t\varphi_n(s)\,
\|\bm{\mathfrak N}^n(s)-\bm{\mathfrak N}(s)\|_{\mathbb H^1}^2\,ds
+C\,\Theta(T)\,\|W^n-W\|_{C([0,T])}^2,
\end{aligned}
\end{equation}
where \(\varphi_n\in L^1(0,T)\) is given by
\begin{align*}
\varphi_n(s)&:=C\Bigl(1+\|\bm{\mathfrak N}^n(s)\|_{\mathbb H^1}^4
+\|\bm{\mathfrak N}(s)\|_{\mathbb H^1}^4
+\|\bm{\mathfrak N}^n(s)\|_{\mathbb H^2}^2\\
&\qquad\quad
+\bigl(\|\bm{\mathfrak N}^n(s)\|_{\mathbb H^1}^2+\|\bm{\mathfrak N}(s)\|_{\mathbb H^1}^2\bigr)
\bigl(\|\bm{\mathfrak N}^n(s)\|_{\mathbb H^2}^2+\|\bm{\mathfrak N}(s)\|_{\mathbb H^2}^2\bigr)\Bigr),
\end{align*}
and
\begin{align*}
\Theta(T)&:=\int_0^T\Bigl(
\|\bm{\mathfrak N}\|_{\mathbb H^3}^2
+\|\bm{\mathfrak N}\|_{\mathbb H^1}^2
+\|\bm{\mathfrak N}\|_{\mathbb H^1}^4
+\|\bm{\mathfrak N}\|_{\mathbb H^1}^6
\Bigr)\,ds<\infty.
\end{align*}

Adding \eqref{eq:L2est} to \eqref{eq:H1est}, we obtain a bound for the full \(\mathbb H^1\)-norm \(\|\bm{\mathfrak N}^n-\bm{\mathfrak N}\|_{\mathbb H^1}^2\). Applying Gronwall's inequality to this combined estimate, and then inserting the resulting bound back into the right-hand side of the combined inequality, we deduce that
\begin{equation*}
\sup_{t\in[0,T]}
\|\bm{\mathfrak N}^n(t)-\bm{\mathfrak N}(t)\|_{\mathbb H^1}^2
+\int_0^T
\|\bm{\mathfrak N}^n(s)-\bm{\mathfrak N}(s)\|_{\mathbb H^3}^2\,ds
\le C\|W^n-W\|_{C([0,T])}^2.
\end{equation*}
Since \(W^n\) converges to \(W\) in \(C(0,T;\mathbb R)\), from the above estimate we conclude that
\[
\bm{\mathfrak N}^n\longrightarrow\bm{\mathfrak N}
\quad\text{in}\quad
C(0,T;\mathbb H^1)\cap L^2(0,T;\mathbb H^3).
\] This completes the proof of the desired strong convergence.
\end{proof}

Our aim in this section, which is also the main result of this work, is to show that the solution \(\bm {\mathfrak u}\) of \eqref{eq:SLLBar} depends continuously on the driving process \(W\). The following theorem makes this statement precise.

\begin{theorem}\label{thm:WZ}
Let $\{W^n\}_{n\in\mathbb N}$ be a sequence of processes with continuously differentiable paths and $W^n(0)=0$, such that
\begin{equation*}
W^n(\omega)\longrightarrow W(\omega)\quad\text{in }C([0,T];\mathbb R)
\qquad\text{for }\mathbb P\text{-a.e. }\omega\in{\Omega} .
\end{equation*}
For each $n$, let $\bm{\mathfrak u}^n$ be the solution of \eqref{eq:SLLBar-n} corresponding to $W^n$, and let $\bm{\mathfrak u}$ be the solution of \eqref{eq:SLLBar}. Then, for $\mathbb P$-a.e.\ $\omega\in{\Omega}$,
\begin{equation*}
\bm{\mathfrak u}^n\longrightarrow\bm{\mathfrak u}\quad\text{in }
C(0,T;\mathbb H^1)\cap L^2(0,T;\mathbb H^3).
\end{equation*}
\end{theorem}

\begin{lemma}
Let $\bm{\mathfrak N}$ be a solution of \eqref{meq}. Then $\bm{\mathfrak u}$, obtained from $\bm{\mathfrak N}$ through the transformation \eqref{trans}, is a solution to problem \eqref{eq:SLLBar}.
\end{lemma}
The proof follows the same arguments as those of \cite[Lemma~7.1]{soham}, and hence is omitted.

\begin{lemma}\label{lem:exp}
Let \(\bm g\in \mathbb W^{4,\infty}(\ms D;\mathbb R^3)\) with \(|\bm g|=1\). Then there exists a constant \(C>0\), depending only on \(\|\bm g\|_{\mathbb W^{4,\infty}}\), such that for all \(t_1,t_2\in\mathbb R\) and all \(\bm v_1,\bm v_2\in\mathbb H^1\),
\begin{equation}\label{eq:exp-H1}
\|e^{t_1\mathcal G}\bm v_1-e^{t_2\mathcal G}\bm v_2\|_{\mathbb H^1}^2
\le C|t_1-t_2|^2\|\bm v_1\|_{\mathbb H^1}^2
+C\|\bm v_1-\bm v_2\|_{\mathbb H^1}^2,
\end{equation}
and for all \(\bm v_1,\bm v_2\in\mathbb H^3\),
\begin{equation}\label{eq:exp-H3}
\|e^{t_1\mathcal G}\bm v_1-e^{t_2\mathcal G}\bm v_2\|_{\mathbb H^3}^2
\le C|t_1-t_2|^2\|\bm v_1\|_{\mathbb H^3}^2
+C\|\bm v_1-\bm v_2\|_{\mathbb H^3}^2.
\end{equation}
\end{lemma}

\begin{proof}[Proof of Theorem \ref{thm:WZ}]
 Let \(\bm{\mathfrak N}^n\) and \(\bm{\mathfrak N}\) be the solutions of the transformed equation corresponding to \(W^n\) and \(W\), respectively, both with initial data \(\bm{\mathfrak N}^n(0)=\bm{\mathfrak N}(0)\). By the transformation, we have
\begin{equation*}
\bm{\mathfrak u}^n(t)=e^{W^n(t)\mathcal G}\bm{\mathfrak N}^n(t),
\qquad
\bm{\mathfrak u}(t)=e^{W(t)\mathcal G}\bm{\mathfrak N}(t),
\qquad t\in[0,T].
\end{equation*}
Hence
\begin{equation*}
\bm{\mathfrak u}^n(t)-\bm{\mathfrak u}(t)
=e^{W^n(t)\mathcal G}\bigl(\bm{\mathfrak N}^n(t)-\bm{\mathfrak N}(t)\bigr)
+\bigl(e^{W^n(t)\mathcal G}-e^{W(t)\mathcal G}\bigr)\bm{\mathfrak N}(t).
\end{equation*}
Since \(W^n\to W\) in \(C([0,T];\mathbb R)\), we have \(\sup_{n\in\mathbb N}\|W^n\|_{C([0,T])}<\infty\). By Lemma~\ref{lem:exp}, for every \(t\in[0,T]\), we have
\begin{align}
\|\bm{\mathfrak u}^n(t)-\bm{\mathfrak u}(t)\|_{\mathbb H^1}^2
&\le C|W^n(t)-W(t)|^2\|\bm{\mathfrak N}^n(t)\|_{\mathbb H^1}^2
+C\|\bm{\mathfrak N}^n(t)-\bm{\mathfrak N}(t)\|_{\mathbb H^1}^2,
\label{h1d}\\
\|\bm{\mathfrak u}^n(t)-\bm{\mathfrak u}(t)\|_{\mathbb H^3}^2
&\le C|W^n(t)-W(t)|^2\|\bm{\mathfrak N}^n(t)\|_{\mathbb H^3}^2
+C\|\bm{\mathfrak N}^n(t)-\bm{\mathfrak N}(t)\|_{\mathbb H^3}^2.
\label{h3d}
\end{align}

Taking the supremum over \(t\in[0,T]\) in \eqref{h1d}, we obtain
\begin{equation*}
\begin{aligned}
&\sup_{t\in[0,T]}
\|\bm{\mathfrak u}^n(t)-\bm{\mathfrak u}(t)\|_{\mathbb H^1}\\
&\le C\|W^n-W\|_{C([0,T])}
\|\bm{\mathfrak N}^n\|_{C(0,T;\mathbb H^1)}
+C\sup_{t\in[0,T]}
\|\bm{\mathfrak N}^n(t)-\bm{\mathfrak N}(t)\|_{\mathbb H^1}.
\end{aligned}
\end{equation*}
Similarly, integrating \eqref{h3d} over \((0,T)\), we obtain
\begin{equation*}
\begin{aligned}
&\int_0^T
\|\bm{\mathfrak u}^n(t)-\bm{\mathfrak u}(t)\|_{\mathbb H^3}^2\,dt\\
&\le C\|W^n-W\|_{C([0,T])}^2
\int_0^T\|\bm{\mathfrak N}^n(t)\|_{\mathbb H^3}^2\,dt+C\int_0^T
\|\bm{\mathfrak N}^n(t)-\bm{\mathfrak N}(t)\|_{\mathbb H^3}^2\,dt.
\end{aligned}
\end{equation*}
By Theorem~\ref{thm:robustness-for-m}, the terms involving the differences \(\bm{\mathfrak N}^n-\bm{\mathfrak N}\) on the right-hand sides tend to zero as \(n\to\infty\). Moreover, since
\[
\bm{\mathfrak N}^n\in C(0,T;\mathbb H^1)\cap L^2(0,T;\mathbb H^3)
\]
and \(\|W^n-W\|_{C([0,T])}\to0\), the remaining terms also tend to zero. Therefore,
\begin{equation*}
\bm{\mathfrak u}^n\longrightarrow\bm{\mathfrak u}
\quad\text{in }C(0,T;\mathbb H^1)\cap L^2(0,T;\mathbb H^3),
\end{equation*}
which completes the proof.
\end{proof}

\section{Support theorem}\label{sec:support}

Support theorems describe the support of the law of a stochastic process in terms of the solutions of the corresponding skeleton equations. Such results are well established in the theory of stochastic differential equations; see, for instance, \cite{RenWangWu2025,MaZhu2019,ZhangZhang2026,KinraMohan2022} and the references therein. In this section, we establish a support theorem for the stochastic LLBar equation. We first recall the notion of support, introduce the relevant function spaces, and then state the main result.

\begin{definition}\label{def:support}
Let \(\Lambda\) be a measure on a metric space \(E\). The support of \(\Lambda\) is
\[
\operatorname{supp}\Lambda
=
\{x\in E:\Lambda(B(x,r))>0\ \text{for every }r>0\},
\]
where \(B(x,r):=\{y\in E:d(x,y)<r\}\).
\end{definition}

\subsection{Main results}\label{subsec:main-results}

Recall the stochastic LLBar equation \eqref{eq:SLLBar}:
\begin{equation}\label{eq:SLLBAR}
\begin{aligned}
d\bm{\mathfrak u}
&=
\Big[\beta_1\Delta\bm{\mathfrak u}
-\beta_2\Delta^2\bm{\mathfrak u}
+\beta_3(1-|\bm{\mathfrak u}|^2)\bm{\mathfrak u}
-\beta_4\,\bm{\mathfrak u}\times\Delta\bm{\mathfrak u}\\
&\qquad
+\beta_5\Delta\big(|\bm{\mathfrak u}|^2\bm{\mathfrak u}\big)
+\nu\nabla\bm{\mathfrak u}
+\bm{\mathfrak u}\times(\nu\nabla\bm{\mathfrak u})\Big]dt
+(\bm{\mathfrak u}\times\bm g)\circ dW,\\
\bm{\mathfrak u}(0)&=\bm{\mathfrak u}_0\in\mathbb H^1.
\end{aligned}
\end{equation}
For notational convenience, we define the drift operator
\begin{equation}\label{eq:drift}
\begin{aligned}
\mathcal A(\bm{\mathfrak u})
&:=
\beta_1\Delta\bm{\mathfrak u}
-\beta_2\Delta^2\bm{\mathfrak u}
+\beta_3(1-|\bm{\mathfrak u}|^2)\bm{\mathfrak u}
-\beta_4\,\bm{\mathfrak u}\times\Delta\bm{\mathfrak u}\\
&\qquad
+\beta_5\Delta\big(|\bm{\mathfrak u}|^2\bm{\mathfrak u}\big)
+\nu\nabla\bm{\mathfrak u}
+\bm{\mathfrak u}\times(\nu\nabla\bm{\mathfrak u}).
\end{aligned}
\end{equation}

Let
\begin{equation*}
\mathcal X:=C([0,T];\mathbb H^1)\cap L^2(0,T;\mathbb H^3).
\end{equation*}
Clearly, \(\mathcal X\) is a separable Banach space. We also introduce the spaces
\[
C_0:=\{w\in C([0,T];\mathbb R):w(0)=0\},
\qquad
\mathcal H:=\{h\in H^1(0,T;\mathbb R):h(0)=0\}.
\]
For \(h\in\mathcal H\), consider the skeleton equation
\begin{equation}\label{eq:skeleton}
\partial_t\bm{\mathfrak u}^h
=
\mathcal A(\bm{\mathfrak u}^h)+\dot h\,(\bm{\mathfrak u}^h\times\bm g),
\qquad
\bm{\mathfrak u}^h(0)=\bm{\mathfrak u}_0.
\end{equation}
Since \(h\in H^1(0,T)\), \eqref{eq:skeleton} is well posed. We omit the proof, as it follows from the Faedo--Galerkin method, as in the proof of Theorem~\ref{thm:existence_uniqueness}. Set
\[
\mathscr L:=\{\bm{\mathfrak u}^h:h\in\mathcal H\}.
\]
This set will play a central role in the support theorem given below.

For \(w\in C_0\), let \(\bm{\mathfrak N}^w\in\mathcal X\) be the unique weak solution of \eqref{meq} with \(W\) replaced by \(w\) (Theorem~\ref{thm:existence_uniqueness}), and define the solution map
\begin{equation}\label{eq:S-def}
\mathcal S:C_0\to\mathcal X,
\qquad
\mathcal S(w)(t):=e^{w(t)\mathcal G}\bm{\mathfrak N}^w(t).
\end{equation}
Moreover, for every \(h\in\mathcal H\),
\begin{equation}\label{eq:S(h)}
\bm{\mathfrak u}^h=\mathcal S(h).
\end{equation}
Indeed, if \(\bm{\mathfrak N}^h:=e^{-h\mathcal G}\bm{\mathfrak u}^h\), then \(\bm{\mathfrak N}^h\) solves \eqref{meq} with \(w=h\), and hence \(\bm{\mathfrak u}^h=e^{h\mathcal G}\bm{\mathfrak N}^h=\mathcal S(h)\).
\begin{theorem}\label{thm:support}
Let \(\bm{\mathfrak u}(\cdot)\) be the solution of \eqref{eq:SLLBAR} with initial datum \(\bm{\mathfrak u}_0\). Then
\begin{equation*}
\operatorname{supp}\bigl(\mathbb P\circ\bm{\mathfrak u}^{-1}\bigr)
=
\overline{\mathscr L}^{\,\mathcal X},
\end{equation*}
where \(\overline{\mathscr L}^{\,\mathcal X}\) denotes the closure of \(\mathscr L\) in \(\mathcal X\), and \(\operatorname{supp}(\mathbb P\circ\bm{\mathfrak u}^{-1})\) denotes the support of the law of \(\bm{\mathfrak u}\).
\end{theorem}
For the proof of Theorem~\ref{thm:support}, we need the following lemma, which tells us about the continuity of the map \(\mathcal S\).

\begin{lemma}\label{lem:S-cont}
The map $\mathcal S:C_0\to\mathcal X$, $\mathcal S(w)(t)=e^{w(t)\mathcal G}\bm{\mathfrak N}^w(t)$,
is continuous.
\end{lemma}
\begin{proof}
Let $w\in C_0$. By Theorem~\ref{thm:existence_uniqueness}, the transformed equation driven by $w$ has a unique solution $\bm{\mathfrak N}^w\in\mathcal X$. By Lemma~\ref{lem:E_properties},
\begin{align}{\label{sw}}
\mathcal S(w)(t)=\bm{\mathfrak N}^w(t)+\sin w(t)\,\mathcal G\bm{\mathfrak N}^w(t)
+\bigl(1-\cos w(t)\bigr)\,\mathcal G^2\bm{\mathfrak N}^w(t).
\end{align}
Using $\bm g\in\mathbb W^{4,\infty}$ and the boundedness of $\mathcal G$ on $\mathbb H^1$ and $\mathbb H^3$, we obtain $\mathcal S(w)\in\mathcal X$.

Let $w^n\to w$ in $C_0$. For $t\in[0,T]$, we have
\[
\mathcal S(w^n)(t)-\mathcal S(w)(t)
=e^{w^n(t)\mathcal G}\bigl(\bm{\mathfrak N}^{w^n}(t)-\bm{\mathfrak N}^w(t)\bigr)
+\bigl(e^{w^n(t)\mathcal G}-e^{w(t)\mathcal G}\bigr)\bm{\mathfrak N}^w(t).
\]
Hence, for \(j=1,3\), we infer
\begin{equation}\label{eq:Sc-pointwise}
\|\mathcal S(w^n)(t)-\mathcal S(w)(t)\|_{\mathbb H^j}
\le C\|\bm{\mathfrak N}^{w^n}(t)-\bm{\mathfrak N}^w(t)\|_{\mathbb H^j}
+C\|w^n-w\|_{C([0,T])}\|\bm{\mathfrak N}^w(t)\|_{\mathbb H^j}.
\end{equation}
Consequently, we obtain
\[
\|\mathcal S(w^n)-\mathcal S(w)\|_{\mathcal X}
\le C\|\bm{\mathfrak N}^{w^n}-\bm{\mathfrak N}^w\|_{\mathcal X}
+C\|w^n-w\|_{C([0,T])}\|\bm{\mathfrak N}^w\|_{\mathcal X}.
\]
By Theorem~\ref{thm:robustness-for-m},
$\bm{\mathfrak N}^{w^n}\to\bm{\mathfrak N}^w$ in $\mathcal X$. Since
$\|w^n-w\|_{C([0,T])}\to0$ and $\|\bm{\mathfrak N}^w\|_{\mathcal X}<\infty$, it follows that
$\mathcal S(w^n)\to\mathcal S(w)$ in $\mathcal X$. This concludes the lemma.
\end{proof}

\begin{proof}[Proof of Theorem~\ref{thm:support}]
Let \(W^n\) be continuously differentiable approximations of \(W\) such that
\begin{align}\label{eq:Wn-approx}
W^n\to W \qquad\text{in }C([0,T];\mathbb R),\quad \mathbb P\text{-a.s.}
\end{align}
Let \(\bm{\mathfrak u}^n\) denote the solution of \eqref{eq:SLLBar-n} driven by \(W^n\), that is,
\begin{align}\label{eq:un}
\partial_t\bm{\mathfrak u}^n
=
\mathcal A(\bm{\mathfrak u}^n)+(\bm{\mathfrak u}^n\times\bm g)\dot W^n,
\qquad
\bm{\mathfrak u}^n(0)=\bm{\mathfrak u}_0.
\end{align}
By the Wong--Zakai approximation theorem, Theorem~\ref{thm:WZ},
\begin{align}\label{eq:WZ-conv}
\bm{\mathfrak u}^n\to\bm{\mathfrak u}
\qquad\text{in }\mathcal X,\quad \mathbb P\text{-a.s.}
\end{align}
On the other hand, by Lemma~\ref{lem:S-cont} and the continuity of \(\mathcal S\),
\begin{align}\label{eq:un-S}
\bm{\mathfrak u}^n=\mathcal S(W^n)\to\mathcal S(W)
\qquad\text{in }\mathcal X,\quad \mathbb P\text{-a.s.}
\end{align}
Comparing \eqref{eq:WZ-conv} and \eqref{eq:un-S}, we obtain \(
\bm{\mathfrak u}=\mathcal S(W)\, \mathbb P\text{-a.s.}.\)
The Wiener measure \(\mu:=\mathbb P\circ W^{-1}\) on \(C_0\) has full support,
\begin{align}\label{eq:suppW}
\operatorname{supp}\mu=C_0,
\end{align}
and \(\kappa:=\mu\circ\mathcal S^{-1}=\mathbb P\circ\bm{\mathfrak u}^{-1}\) is the law of \(\bm{\mathfrak u}\). We claim that
\begin{align}\label{eq:supp-push}
\operatorname{supp}\kappa=\overline{\mathcal S(C_0)}^{\,\mathcal X}.
\end{align}
To this end, let \(y\in\operatorname{supp}\kappa\). If \(y\notin\overline{\mathcal S(C_0)}^{\,\mathcal X}\), there exists an open neighbourhood \(V\) of \(y\) with \(V\cap\mathcal S(C_0)=\varnothing\). Then \(\mathcal S^{-1}(V)=\varnothing\), hence
\begin{align*}
\kappa(V)=\mu\bigl(\mathcal S^{-1}(V)\bigr)=0,
\end{align*}
contradicting \(y\in\operatorname{supp}\kappa\). Thus \(\operatorname{supp}\kappa\subseteq\overline{\mathcal S(C_0)}^{\,\mathcal X}\).

Conversely, let \(y\in\overline{\mathcal S(C_0)}^{\,\mathcal X}\) and let \(V\) be an open neighbourhood of \(y\). By the definition of the closure, there exists \(w\in C_0\) with \(\mathcal S(w)\in V\). Since \(\mathcal S\) is continuous, \(\mathcal S^{-1}(V)\) is an open neighbourhood of \(w\) in \(C_0\). By \eqref{eq:suppW},
\begin{align*}
\mu\bigl(\mathcal S^{-1}(V)\bigr)>0,
\end{align*}
hence \(\kappa(V)>0\). Since \(V\) is an arbitrary neighbourhood of \(y\), it follows that \(y\in\operatorname{supp}\kappa\). Therefore \eqref{eq:supp-push} holds.

Finally, \(\mathcal H\) is dense in \(C_0\) and \(\mathcal S\) is continuous, so
\begin{align}\label{eq:supp2}
\overline{\mathcal S(C_0)}^{\,\mathcal X}
=
\overline{\mathcal S(\mathcal H)}^{\,\mathcal X}.
\end{align}
By \eqref{eq:S(h)}, \(\mathcal S(\mathcal H)=\mathscr L\). Combining \eqref{eq:supp-push} and \eqref{eq:supp2} yields
\begin{align}\label{eq:supp-final}
\operatorname{supp}\bigl(\mathbb P\circ\bm{\mathfrak u}^{-1}\bigr)
=
\overline{\mathscr L}^{\,\mathcal X},
\end{align}
which proves the theorem.
\end{proof}
\section*{Data Availability}
No data were generated or analysed during this study.

\section*{Competing Interests}
The authors declare that they have no competing interests.

\bibliographystyle{myabbrv}
\bibliography{mybib}

\end{document}